\documentclass[11pt,reqno]{amsart}
\usepackage[a4paper,textwidth=6.1in,textheight=9in,centering]{geometry}
\usepackage{amssymb,microtype}
\usepackage[hidelinks]{hyperref}
\hypersetup{pdftitle={Mean vertical dissipation and uniform attractors for the damped planar Navier\textendash Stokes equations},
  pdfauthor={Zefu Feng}}
\newtheorem{theorem}{Theorem}[section]
\newtheorem{lemma}[theorem]{Lemma}
\numberwithin{equation}{section}
\newcommand{\R}{\mathbb R}
\allowdisplaybreaks[1]
\begin{document}
\title[Mean vertical dissipation and uniform attractors]{Mean vertical dissipation and uniform attractors\\
for the damped planar Navier--Stokes equations}
\author{Zefu Feng}
\address{School of Mathematical Sciences, Chongqing Normal University, Chongqing, China}
\email{zefufeng@mails.ccnu.edu.cn}
\begin{abstract}
We study the mean vertical dissipation of kinetic energy and enstrophy
for the damped Navier--Stokes equations on \(\R^2\) with fixed horizontal
viscosity. The vertical viscosity \(\varepsilon\) tends to zero and the averaging time
tends to infinity independently.
Vanishing along a decreasing sequence \(\mu_j\downarrow0\) implies
vanishing in the full joint limit for every translation-bounded
\(L^1_tH^1_x\) force if and only if
\(q_*=\limsup_{j\to\infty}\mu_j/\mu_{j+1}<\infty\).
The upper limits are uniform over initial times, the weak translation
hull and bounded sets of initial velocities. For \(q_*<\infty\), the
full upper limit is at most
\((\sqrt{q_*}+1/\sqrt{q_*})/2\) times the upper limit along \(\{\mu_j\}\),
with optimal constant. We determine the sharp lower bound for the
sampled upper limit at each prescribed full upper limit under a
mean-square bound on the high vertical frequencies of the curl of
the force. Maximizing over the dilated sequences \(\{\lambda\mu_j\}\),
\(1\le\lambda\le q_*\), recovers the full upper limit.
The proof uses a comparison with a passive scalar transported by the
velocity at zero vertical viscosity.
For a single smooth force, arbitrarily small in
\(L^\infty(\R;H^1(\R^2))\), the mean dissipation of the solution with
zero initial velocity has a positive joint upper limit although both
iterated limits vanish.
We also construct two forces differing only in spatial Fourier phase.
For zero initial velocity at time zero, their Stokes solutions have
equal vertical dissipation at every later time and every \(0<\varepsilon\le1\).
The joint upper limit is zero for one Navier--Stokes solution and
positive for the other. Under a spatial approximation condition
on the force, compact uniform attractors exist in \(H^1\) and are upper
semicontinuous at zero vertical viscosity.
\end{abstract}
\maketitle

{\small
\par
}

\section{Introduction and main results}

We consider the damped Navier--Stokes equations on \(\R^2\) with fixed
damping coefficient \(\alpha>0\) and horizontal viscosity \(\eta>0\).
Let \(H=\{v\in H^1(\R^2;\R^2):\nabla\cdot v=0\}\), equipped with the
inhomogeneous \(H^1\) norm. Given \(0\le\varepsilon\le1\),
\(s\in\R\), \(u_{\rm in}\in H\) and \(g\in L^1_{\rm loc}(\R;H)\),
we consider the Cauchy problem
\begin{equation}\label{eq:ns}
\begin{cases}
 \partial_tu+(u\cdot\nabla)u+\nabla\pi+\alpha u
       =\eta\partial_1^2u+\varepsilon\partial_2^2u+g,
        & t>s,\ x\in\R^2,\\
 \nabla\cdot u=0, & t>s,\ x\in\R^2,\\
 u(s,x)=u_{\rm in}(x), & x\in\R^2.
\end{cases}
\end{equation}
We normalize the pressure by \(\pi(t)=\pi[u(t)]\), where, for \(v\in H\),
\[
 \pi[v]\in L^2(\R^2),\qquad
 -\Delta\pi[v]=\sum_{i,j=1}^2\partial_i\partial_j(v_i v_j).
\]
For a body force \(g+\nabla\phi\) the pressure is \(\pi[u]+\phi\)
up to a function of time. All pressure estimates concern \(\pi[u]\).
The hypotheses on the force and the translation hulls below refer
to its solenoidal component \(g\). For spatial fields we use
\(\|\cdot\|_p=\|\cdot\|_{L^p(\R^2)}\) and
\(\operatorname{curl}v=\partial_1v_2-\partial_2v_1\).
We write \(u(t)=U_{\varepsilon,g}(t,s)u_{\rm in}\) for \(t\ge s\). The vertical
dissipation of kinetic energy and enstrophy is
\(D_\varepsilon(u)=\varepsilon\|\partial_2u\|_{H^1}^2\) for
\(\varepsilon>0\). At \(\varepsilon=0\) we set \(D_0(u)=0\) and
interpret \(\sqrt{\varepsilon}\,\partial_2u\) as zero.

Cao and Guo \cite{CG} studied the vanishing vertical viscosity limit in
a horizontally periodic channel with a no-slip lower wall
and a slip upper wall. For sufficiently regular data they proved strong
\(L^p\) convergence of the velocity, \(2\le p<\infty\), on finite time
intervals. In the isotropic inviscid limit, Ciampa, Crippa and Spirito
\cite{CCS} obtained strong convergence of the vorticity on finite time
intervals.

For a time-independent force, Constantin and Ramos \cite{CR} proved
that the long-time mean enstrophy dissipation of the damped equations
on \(\R^2\) vanishes as the isotropic viscosity tends to zero.
Wagner \cite{Wagner} extended this result to \(p\)-enstrophy,
\(1<p<\infty\), for probability distributions of initial data with
finite \(p\)-enstrophy moment. The forces may depend on viscosity,
are bounded in \(L^2\), and have curls bounded in \(L^1\) and precompact
in \(L^{\max\{2,p\}}(\R^2)\). In both works, the long-time upper limit
is taken before the isotropic inviscid limit.

Here the horizontal viscosity remains positive and the force depends
on time. The finite-time assertion of Theorem~\ref{th:mean} gives
vanishing integrated vertical dissipation on each fixed interval.
We study the uniform joint limit \eqref{eq:mean}, in which
\(\varepsilon\downarrow0\) and \(T\to\infty\) independently.
Theorem~\ref{th:primitive}\textup{(ii)} constructs a single smooth force,
arbitrarily small in \(L^\infty_tH^1_x\), for which the solution with
zero initial velocity satisfies both iterated limits
\eqref{eq:iterated-zero}. Its mean vertical enstrophy dissipation has
a strictly positive lower bound along a sequence
\(\varepsilon_n\downarrow0\), \(T_n\to\infty\), as in \eqref{eq:positive}.
Theorem~\ref{th:mean}\textup{(iv)--(v)} characterizes the viscosity
sequences sufficient for \eqref{eq:mean}. The sharp factor in
\eqref{eq:sampling-defect} is independent of the force. If the high
vertical frequencies of \(\operatorname{curl}f\) satisfy
\eqref{eq:tail-budget}, we determine the least possible sampled
dissipation for each value of the full upper limit.

At \(\varepsilon=0\), the viscous term controls only horizontal
derivatives. In three dimensions, Chemin, Desjardins, Gallagher and
Grenier \cite{CDGG} obtained existence estimates in anisotropic Sobolev
spaces, and Ji, Wu and Yang \cite{JWY} proved optimal decay estimates
for small data. In two dimensions, Liang, Zhang and Zhu \cite{LZZ} proved
global well-posedness for the unforced deterministic equation on
\(\R^2\) and \(\mathbb T^2\) when the solenoidal initial velocity and
its vertical derivative belong to \(L^2\). Zhou and Wu \cite{ZW}
established the \(H^1\) energy equality and uniqueness on \(\R^2\)
with viscosity in one direction. On \(\mathbb T\times\R\),
Dong, Wu, Xu and Zhu \cite{DWXZ} proved that,
for small \(H^2\) data, the difference between the velocity and its
horizontal average decays exponentially in \(H^1\).

For isotropic viscosity and a steady force on \(\R^2\), Ilyin, Patni
and Zelik \cite{IPZ} bounded the dimension of the global attractor for
the damped equations. Ilyin and Chepyzhov \cite{IC} proved upper
semicontinuity in \(H^1\) with respect to the attractor of the damped
Euler equations as the viscosity tends to zero. For the nonautonomous
damped equations on the plane, Zhao and Li \cite{ZL} proved existence
of a uniform attractor and estimated its Hausdorff and fractal
dimensions. On bounded planar domains, Lu, Wu and Zhong
\cite{LWZ} obtained a strong uniform attractor for the Navier--Stokes
equations with a normal external force. On \(\R^2\), spatial
translations can prevent compactness in \(H^1\).
Our compactness argument uses the energy equation method for
nonautonomous systems \cite{MRW}. Passage to zero vertical viscosity
in the enstrophy balance requires convergence of the forcing work.
Under \eqref{eq:attractor-local}, Lemma~\ref{lem:work} proves this
convergence in the weighted \(H^1\) energy identity.

For the long-time estimates we fix a reference force
\(f\in L^1_{\rm loc}(\R;H)\). Unless stated otherwise, its time
translates are bounded and uniformly integrable on unit intervals,
\begin{equation}\label{eq:ui}
\begin{gathered}
 K:=\sup_{a\in\R}\int_a^{a+1}\|f(r)\|_H\,dr<\infty,\\
 \lim_{\delta\downarrow0}\sup_{a\in\R}
 \sup_{\substack{J\subset[a,a+1]\\ |J|\le\delta}}
 \int_J\|f(r)\|_H\,dr=0 .
\end{gathered}
\end{equation}
Here \(J\) ranges over measurable subsets of \([a,a+1]\).
For \(K<\infty\), put \(R_f=1+K/(1-e^{-\alpha})\). The ball of radius
\(R_f\) in \(H\) absorbs each bounded set by \eqref{eq:bound}.
The weak translation hull
\(\Sigma_f\) is the closure of \(\{f(\cdot+h):h\in\R\}\) in the topology
of weak convergence in \(L^1(I;H)\) on each bounded interval \(I\).
We say that a force \(q\) admits uniform finite-dimensional approximation
on unit time intervals if
\begin{equation}\label{eq:spatial}
 \forall d>0\ \exists K_d:\qquad
 \sup_{a\in\R}\int_a^{a+1}\inf_{z\in K_d}\|q(r)-z\|_H\,dr<d,
\end{equation}
where \(K_d\) is a closed ball centered at zero in a finite-dimensional
subspace of \(H\). Zelik \cite{Zelik} used spatial approximation to prove
strong uniform attraction for dissipative equations with non-translation-compact
forces. Xiong, Kostianko, Sun and Zelik \cite{XKSZ} used smoothed
finite-dimensional projections of the force to estimate the entropy of
uniform attractors. In Theorem~\ref{th:primitive}\textup{(i)},
\eqref{eq:spatial} is imposed on \(q\) in the decomposition
\eqref{eq:attractor-local} of the horizontally truncated force.
The condition in Theorem~\ref{th:mean}\textup{(i)} is imposed on the
high vertical frequencies of the vorticity forcing
\(\operatorname{curl} f\).

Unqualified spatial norms are taken on \(\R^2\).
We write \(\|h\|_{L^2_{\rm uloc}}=\sup_{y\in\R^2}\|h\|_{L^2(y+[0,1]^2)}\)
and use \(L^p_tX\) for the Bochner space with values in \(X\) on the
specified time interval. The space \(C_0(\R;X)\) consists of continuous
\(X\)-valued functions tending to zero in norm as \(|t|\to\infty\).
We write \(C_0=C_0(\R^2)\) for the space of continuous functions
vanishing at spatial infinity, equipped with the supremum norm.
Denote by
\(\mathcal K_{\varepsilon,g}\) the set of bounded complete trajectories,
that is, functions \(u\in C_b(\R;H)\) such that
\(u(t)=U_{\varepsilon,g}(t,s)u(s)\) for every \(s\le t\).

Let \(P_R^{\rm h}\) and \(P_N^{\rm v}\) denote the Fourier projections onto
\(\{|\xi_1|\le R\}\) and \(\{|\xi_2|\le N\}\), respectively. For a
family of nonnegative time functions \((h_j)_{j\ge J}\), write
\[
 M_1(h)=\sup_{j\ge J,\,b\in\R}\int_b^{b+1}h_j(r)\,dr,\qquad
 M_\infty(h)=\limsup_{T\to\infty}\sup_{j\ge J,\,b\in\R}
       \frac1T\int_b^{b+T}h_j(r)\,dr .
\]
For a single function take a constant family. In either case
\(M_\infty(h)\le M_1(h)\). For integers \(j\ge0\), let \(\Delta_j^{\rm v}=P_{2^{j+1}}^{\rm v}-P_{2^j}^{\rm v}\).
Let \(\Gamma(t)=(4\pi)^{-1/2}\exp(-t^2/4)\),
\(\Gamma_h(t)=h^{-1}\Gamma(t/h)\), and define
\begin{equation}\label{eq:filtered}
 H_j(f)=\Gamma_{2^{-j}}*_t(1-\partial_1^2)^{-1/2}
                       \Delta_j^{\rm v}\operatorname{curl}f .
\end{equation}
The multiplier \((1-\partial_1^2)^{-1/2}\) regularizes the horizontal
variable, and the time convolution acts on the \(j\)-th vertical
frequency band at scale \(2^{-j}\). We use \(\widehat\varphi(\zeta)=\int_{\R}
e^{-it\zeta}\varphi(t)\,dt\) for the temporal Fourier transform.
The proof of Theorem~\ref{th:mean}\textup{(i)} uses \(H_j(f)\) on the
bands \(2^j\asymp\varepsilon^{-1/2}\), where the vertical diffusion
rate \(\varepsilon|\xi_2|^2\) is of order one.
Parts \textup{(i)--(iii)} of Theorem~\ref{th:mean} give sufficient
conditions on the force for vanishing mean dissipation. Parts
\textup{(iv)--(vi)} give viscosity sampling criteria and sharp
comparison inequalities.

\begin{theorem}[Criteria for vanishing mean vertical dissipation]\label{th:mean}
Let \(I=[s,b]\) and suppose that \(g_n\to g\) in \(L^1(I;H)\),
\(u_{\rm in}^n\to u_{\rm in}\) in \(H\) and
\(\varepsilon_n\to\bar\varepsilon\) in \([0,1]\). Write
\(u_n=U_{\varepsilon_n,g_n}(\cdot,s)u_{\rm in}^n\) and
\(u=U_{\bar\varepsilon,g}(\cdot,s)u_{\rm in}\). Then \(u_n\to u\) in
\(C(I;H)\) and
\[
 (\sqrt\eta\,\partial_1 u_n,\sqrt{\varepsilon_n}\,\partial_2 u_n)
 \longrightarrow
 (\sqrt\eta\,\partial_1 u,\sqrt{\bar\varepsilon}\,\partial_2 u)
 \quad\text{in }L^2(I;H\times H).
\]
In addition,
\begin{equation}\label{eq:pressure-strong}
\begin{aligned}
 \pi[u_n]&\longrightarrow\pi[u]
 &&\text{in } C(I;H^1\cap C_0)\cap L^2(I;H^2),\\
 \partial_tu_n-g_n&\longrightarrow\partial_tu-g
 &&\text{in } L^2(I;L^2).
\end{aligned}
\end{equation}
In particular, \(\int_s^b D_{\varepsilon_n}(u_n(r))\,dr\to0\)
when \(\bar\varepsilon=0\).

The conclusions in parts \textup{(i)--(vi)} concern the reference force
\(f\) and its weak translation hull \(\Sigma_f\).

\textup{(i)} \emph{Vertical frequency bands.}
Choose \(M=M_1\) or \(M=M_\infty\). Assume
\begin{equation}\label{eq:shell}
 \lim_{J\to\infty}M\bigl((\|H_j(f)\|_2)_{j\ge J}\bigr)=0 .
\end{equation}
For either choice of \(M\) and every nonempty bounded \(B\subset H\),
\begin{equation}\label{eq:mean}
 \lim_{\substack{\varepsilon\downarrow0\\T\to\infty}}
 \sup_{\substack{g\in\Sigma_f,\ s\in\R\\ u_{\rm in}\in B}}
 \frac1T\int_s^{s+T}D_\varepsilon(U_{\varepsilon,g}(r,s)u_{\rm in})\,dr=0 .
\end{equation}
For \(M=M_1\), one also has, for each \(\ell>0\),
\begin{equation}\label{eq:late}
 \lim_{\substack{\varepsilon\downarrow0\\a\to\infty}}
 \sup_{\substack{g\in\Sigma_f,\ s\in\R\\ u_{\rm in}\in B}}
 \int_{s+a}^{s+a+\ell}D_\varepsilon(U_{\varepsilon,g}(r,s)u_{\rm in})\,dr=0 .
\end{equation}
For bounded complete trajectories, \(M=M_1\) also gives, for every \(\ell>0\),
\begin{equation}\label{eq:complete-limit}
 \lim_{\varepsilon\downarrow0}\ 
 \sup_{\substack{b\in\R,\ g\in\Sigma_f\\u\in\mathcal K_{\varepsilon,g}}}
        \int_b^{b+\ell}D_\varepsilon(u(r))\,dr=0 .
\end{equation}
There are smooth forces satisfying \eqref{eq:shell} with \(M=M_\infty\)
and the positive lower bound \eqref{eq:sparse-unit} on late unit intervals.
For each
prescribed \(\varepsilon_*\in[0,1]\), there is a smooth
\hyperlink{ex:translating}{translating force} satisfying
\eqref{eq:shell} with \(M=M_1\) for which no compact uniform attractor
exists at \(\varepsilon_*\).

\textup{(ii)} \emph{Time primitives on vertical bands.}
Fix \(M\in\{M_1,M_\infty\}\).
For every \(R,d>0\), assume there are \(J_0\) and scalar fields
\(r_j,G_j\) supported in spatial Fourier variables on
\(\{|\xi_1|\le R,\ 2^j<|\xi_2|\le2^{j+1}\}\), \(j\ge J_0\), with
\begin{equation}\label{eq:localprimitive}
\begin{gathered}
 P_R^{\rm h}\Delta_j^{\rm v}\operatorname{curl}f=r_j+\partial_t G_j,\\
 M\bigl((\|r_j\|_2+\|G_j\|_2^2+
               \|\partial_2G_j\|_{L^2_{\rm uloc}}^2)_{j\ge J_0}\bigr)<d .
\end{gathered}
\end{equation}
The identity holds in distributions, with
\(r_j\in L^1_{\rm loc}(\R;L^2)\) and \(G_j\in L^2_{\rm loc}(\R;L^2)\).
Then \eqref{eq:mean} holds. If \(M=M_1\), then \eqref{eq:late} and
\eqref{eq:complete-limit} hold as well.

\textup{(iii)} \emph{Decay of the forcing at large times.}
For every nonempty bounded \(B\subset H\) and every \(\ell>0\), the
limits \eqref{eq:mean}, \eqref{eq:late} and \eqref{eq:complete-limit} hold if
\(\operatorname{curl}f=q_\omega+\partial_tG\) in distributions, with
\(q_\omega\in L^1_{\rm loc}L^2\), \(G\in L^2_{\rm loc}H^1\), such that
\begin{equation}\label{eq:kinetic}
\begin{gathered}
 M_1(\|\partial_2G\|_2^2)<\infty,\\
 \lim_{|b|\to\infty}\int_b^{b+1}
   (\|f\|_2+\|q_\omega\|_2+\|G\|_2^2+\|\partial_1G\|_2^2)\,dr=0 .
\end{gathered}
\end{equation}
There are smooth forces satisfying \eqref{eq:kinetic} for which even
the \(M_\infty\) condition in \eqref{eq:shell} fails. There are also smooth
forces satisfying \eqref{eq:localprimitive} with \(M_1\) for which both
\eqref{eq:kinetic} and \eqref{eq:shell} with \(M_\infty\) fail.

\textup{(iv)} \emph{Sampling along a viscosity sequence.}
Assume only \(K<\infty\).
Choose a countable rational vector space of real solenoidal Schwartz
fields dense in the solenoidal subspace of \(H^3\). Let \(\mathcal P_N\)
be the time polynomials on \([0,N]\) with coefficients in this space
and \(\|v(0)\|_H\le R_f\). For a trial velocity \(v\), define
\begin{align}
 \mathcal N_\varepsilon v&=\partial_t v+(v\cdot\nabla)v+\nabla\pi[v]
             +\alpha v-\eta\partial_1^2v-\varepsilon\partial_2^2v,\notag\\
 J_{\varepsilon,N}(v)&=\left(N^{-1}\int_0^N D_\varepsilon(v(t))\,dt\right)^{1/2}.
 \label{eq:trial-observable}
\end{align}
For any prescribed strictly decreasing sequence \(\mu_j\downarrow0\)
in \((0,1]\) with \(\sup_j\mu_j/\mu_{j+1}<\infty\), the joint limit
\eqref{eq:mean} holds for all nonempty bounded \(B\subset H\) if and
only if the following condition holds. For each \(d>0\) there are a
dyadic integer \(N=2^p\), \(p\in\mathbb N_0\), and \(j_0\) such that, for every
\(j\ge j_0\), \(l\in\mathbb Z\), and \(v\in\mathcal P_N\),
\begin{equation}\label{eq:force-characterization}
 \begin{gathered}
 J_{\mu_j,N}(v)\le d+
      \frac{C_{\alpha,\eta}}{\sqrt N}\|\operatorname{curl}r\|_{L^1_tL^2_x}
       +\frac{e^{C_{\alpha,\eta}NR_f^2}}{\sqrt{N\mu_j}}\|r\|_{L^1_tL^2_x},\\
 r(t)=f(lN+t)-\mathcal N_{\mu_j}v(t),\qquad 0\le t\le N .
 \end{gathered}
\end{equation}
The constant \(C_{\alpha,\eta}\) depends only on \(\alpha,\eta\).
In particular one may take \(\mu_j=2^{-j}\).

For \(E\subset(0,1]\) with \(0\in\overline E\), set
\[
 \mathfrak D_E(f)=
 \limsup_{\substack{\varepsilon\downarrow0,\ \varepsilon\in E\\T\to\infty}}
 \ \sup_{\substack{g\in\Sigma_f,\ s\in\R\\ \|u_{\rm in}\|_H\le R_f}}
 \frac1T\int_s^{s+T}D_\varepsilon(U_{\varepsilon,g}(r,s)u_{\rm in})\,dr .
\]
The two parameters in this upper limit vary independently.
If \(E=\{\mu_j:j\ge1\}\) and
\(q_*=\limsup_j\mu_j/\mu_{j+1}<\infty\), then
\begin{equation}\label{eq:sampling-defect}
 \mathfrak D_E(f)\le\mathfrak D_{(0,1]}(f)
 \le \frac{\sqrt{q_*}+1/\sqrt{q_*}}{2}\,\mathfrak D_E(f).
\end{equation}
For each such sequence the upper factor in \eqref{eq:sampling-defect}
is optimal, even among smooth
forces with arbitrarily small \(L^\infty(\R;H)\) norm. In particular
the two upper limits coincide if \(q_*=1\).
If the ratios \(\mu_j/\mu_{j+1}\) are unbounded, for every \(r_0>0\) there exists a smooth
force with \(\sup_t\|f(t)\|_H\le r_0\) and \(\mathfrak D_E(f)=0\), while
the joint upper limit over all viscosities is strictly positive even
for \(g=f,\ s=0,\ u_{\rm in}=0\).

For any \(E\subset(0,1]\) accumulating at zero, \(\mathfrak D_E(f)\)
can be recovered from a linear scalar equation. For \(g\in\Sigma_f\),
\(s\in\R\) and \(u_{\rm in}\in H\), let \(u_0(t)=U_{0,g}(t,s)u_{\rm in}\)
and solve
\[
 \partial_t\vartheta_\varepsilon+u_0\cdot\nabla\vartheta_\varepsilon
 +\alpha\vartheta_\varepsilon-\eta\partial_1^2\vartheta_\varepsilon
 -\varepsilon\partial_2^2\vartheta_\varepsilon=\operatorname{curl}g,
 \qquad \vartheta_\varepsilon(s)=0 .
\]
Then
\begin{equation}\label{eq:passive-defect}
 \mathfrak D_E(f)=
 \limsup_{\substack{\varepsilon\downarrow0,\ \varepsilon\in E\\T\to\infty}}
 \ \sup_{\substack{g\in\Sigma_f,\ s\in\R\\\|u_{\rm in}\|_H\le R_f}}
 \frac{\varepsilon}{T}\int_s^{s+T}
             \|\partial_2\vartheta_\varepsilon(t)\|_2^2\,dt .
\end{equation}
The scalar \(z_\varepsilon\) in \eqref{eq:frozen-error} has the same
drift \(u_0\) and source \(\operatorname{curl}g\) as \(\vartheta_\varepsilon\),
with \(z_\varepsilon(s)=\operatorname{curl}u_{\rm in}\).
The \(L^2\) energy inequality for their difference gives
\[
 \left(\frac{\varepsilon}{T}\int_s^{s+T}
 \|\partial_2(z_\varepsilon-\vartheta_\varepsilon)\|_2^2\,dt\right)^{1/2}
 \le \frac{\|\operatorname{curl}u_{\rm in}\|_2}{\sqrt{2T}} .
\]

\textup{(v)} \emph{Dependence on the viscosity scale.}
Assume only \(K<\infty\), as in part \textup{(iv)}.
For \(E\subset(0,1]\) accumulating at zero define
\(d_{E,f}(\lambda)=\mathfrak D_{(\lambda E)\cap(0,1]}(f)\) for \(\lambda>0\).
Either \(d_{E,f}\equiv0\), or \(d_{E,f}>0\) and
\(x\mapsto\sqrt{x}/d_{E,f}(\sqrt{x})\) is concave on \((0,\infty)\).
If \(E=\{\mu_j\}\) with \(\mu_j\downarrow0\) and
\(q_*=\limsup_j\mu_j/\mu_{j+1}<\infty\), then
\begin{equation}\label{eq:phase-recovery}
             \mathfrak D_{(0,1]}(f)=\max_{1\le\lambda\le q_*}d_{E,f}(\lambda).
\end{equation}
For the dyadic sequence the maximum is taken over \(1\le\lambda\le2\).

Let \(\mathcal L_E\) consist of the local limits of the closed sets
\(\overline{\{\log(\mu/\delta_n):\mu\in E\}}\) along sequences
\(\delta_n\in E\) tending to zero.
Here local convergence of closed sets means uniform convergence of their
distance functions on compact intervals. Fix \(E\), and let \(f\) range
over all forces with \(K<\infty\). The uniform closure of the resulting
functions \(d_{E,f}\) on \((0,\infty)\) consists of zero and the bounded
continuous functions \(p>0\) satisfying the following condition.
For each \(v>0\) there exist
\(A\in\mathcal L_E\) and \(a,b>0\) such that
\begin{equation}\label{eq:grid-contact}
 p(v)=\frac{v}{a+bv^2},\qquad
 \frac{e^t\lambda}{a+b(e^t\lambda)^2}\le p(\lambda)
 \quad(t\in A,\ \lambda>0).
\end{equation}

For the exact range of profiles under a mean-square constraint, fix
\(M>0\) and assume
\begin{equation}\label{eq:tail-budget}
 \lim_{R\to\infty}M_\infty\!\left(
 \big\|(1-(\eta/\alpha)\partial_1^2)^{-1/2}
 (1-P_R^{\rm v})\operatorname{curl}f\big\|_2^2\right)\le M^2 .
\end{equation}
Put \(c=2\alpha/M^2\). For forces with \(K<\infty\) satisfying
\eqref{eq:tail-budget}, the nonzero profiles \(d_{E,f}\) are exactly
\[
 \frac{p}{1+cp},\qquad
 p>0\text{ continuous satisfying \eqref{eq:grid-contact}},\qquad
 \|p\|_\infty\le 1/c .
\]
Every such profile is attained by a smooth force with
\(\sup_t\|f(t)\|_H\le M\). In particular, for \(D=\mathfrak D_{(0,1]}(f)\)
and \(E=\{\mu_j\}\) with \(q_*<\infty\),
\begin{equation}\label{eq:sharp-mean}
 0\le D\le\frac{M^2}{4\alpha},\qquad
 \mathfrak D_E(f)\ge
 \frac{D}{cD+(1-cD)\cosh(\tfrac12\log q_*)}.
\end{equation}
For every \(D\) in this interval the lower bound is attained.
If the left-hand side of \eqref{eq:tail-budget} vanishes, then \(D=0\).

On \(E=\{q_*^{-j}:j\ge1\}\), \(q_*>1\), condition \eqref{eq:grid-contact}
reduces to concavity of \(x\mapsto\sqrt{x}/p(\sqrt{x})\) and the identity
\(p(q_*\lambda)=p(\lambda)\). For a strictly decreasing sequence
\(\mu_j\downarrow0\), concavity alone describes the positive profiles
in the uniform closure if and only if
\[
 \limsup_{j\to\infty}
 \min\{\mu_{j-1}/\mu_j,\ \mu_j/\mu_{j+1}\}=\infty .
\]

\textup{(vi)} \emph{Averages over viscosity.}
Assume \(K<\infty\). Let \(\rho\) be a probability measure supported in
\([-L,L]\), \(0\le L<\infty\), and let
\(E=\{\mu_j:j\ge1\}\) with \(\mu_j\downarrow0\). Define
\[
 \mathfrak A_{E,\rho}(f)=\limsup_{\substack{j\to\infty\\T\to\infty}}
 \sup_{\substack{g\in\Sigma_f,\,s\in\R\\\|u_{\rm in}\|_H\le R_f}}
 \int_{-L}^L \frac1T\int_s^{s+T}
 D_{\mu_je^t}\bigl(U_{\mu_je^t,g}(r,s)u_{\rm in}\bigr)\,dr\,d\rho(t).
\]
The same \(g,s,u_{\rm in}\) are used at every viscosity in the integral.
The definition uses only indices \(j\) with \(e^L\mu_j\le1\).
For \(0\le\beta\le1/2\), put
\[
 F_{\rho,\beta}(z)=\int_{-L}^L\frac{d\rho(t)}
 {\beta+(1-\beta)\cosh(t-z)},\qquad
 c_{E,\rho}(\beta)=\liminf_{\xi\to-\infty}
                  \sup_j F_{\rho,\beta}(\xi-\log\mu_j).
\]
With \(D=\mathfrak D_{(0,1]}(f)\) we have
\begin{equation}\label{eq:averaged-sampling}
  D\,c_{E,\rho}(\beta)\le\mathfrak A_{E,\rho}(f)\le D,
 \qquad
 \begin{cases}
  \beta=0 &\text{if only }K<\infty\text{ is assumed},\\
  \beta=2\alpha D/M^2 &\text{under \eqref{eq:tail-budget}} .
 \end{cases}
\end{equation}
The constant \(c_{E,\rho}(0)\) is optimal. Under \eqref{eq:tail-budget}
equality in the lower bound is attained for every
\(D\in[0,M^2/(4\alpha)]\). For \(q_*=\infty\) one has
\(c_{E,\rho}(\beta)=0\), and a smooth force can have
\(\mathfrak A_{E,\rho}(f)=0<D\).
For \(q_*<\infty\) one has \(c_{E,\rho}(\beta)>0\).
In particular, for \(\rho=\delta_0\) or
\(\rho=(2L)^{-1}{\bf1}_{[-L,L]}\,dt\), \(L>0\),
\[
 c_{E,\rho}(\beta)=F_{\rho,\beta}(\tfrac12\log q_*).
\]
Indeed, \(F_{\rho,\beta}\) is even and decreasing on \([0,\infty)\)
in both cases, and the greatest distance to the endpoints of a gap
in \(\log E\) occurs at its midpoint. For \(\rho=\delta_0\) this gives
\eqref{eq:sampling-defect} and \eqref{eq:sharp-mean}.
For the uniform average with \(q_*=1\),
\(c_{E,\rho}(0)=\arctan(\sinh L)/L\).
\end{theorem}

For the dyadic sequence \(2^{-j}\), \eqref{eq:sampling-defect} bounds
the full upper limit by \(3/(2\sqrt2)\) times the dyadic upper limit,
with sharp constant. Formula~\eqref{eq:phase-recovery} recovers the
full upper limit as the maximum over the sequences
\(\lambda2^{-j}\), \(1\le\lambda\le2\).
When \eqref{eq:tail-budget} holds and \(D>0\), the dyadic lower bound
in \eqref{eq:sharp-mean} is strictly greater than \(2\sqrt2\,D/3\).

The drift in the vorticity equation depends on the vertical viscosity.
We compare \(\operatorname{curl}u_\varepsilon\) with a passive scalar
\(z_\varepsilon\) transported by \(u_0\), using the same diffusion,
source and initial vorticity as in the equation at viscosity
\(\varepsilon\). On each interval \(I\) of fixed integer length \(N\),
estimate \eqref{eq:frozen-error} gives
\(\|\sqrt\varepsilon\,\partial_2(z_\varepsilon-
\operatorname{curl}u_\varepsilon)\|_{L^2(I\times\R^2)}
\le C_N\varepsilon^{1/24}\), uniformly over the forcing hull and
initial velocities in the absorbing ball. In the comparison of two
viscosities, the damping and horizontal diffusion in the adjoint
scalar equation yield the correction \(2\alpha D/M^2\) in
\eqref{eq:sharp-mean}.

For the pressure, \eqref{eq:pressure-average} gives an \(O(\varepsilon)\)
bound on the mean of \(\varepsilon\|\partial_2\pi[u]\|_{H^1}^2\)
whenever \(K<\infty\). The identity \(\Delta\pi[u]=2\det\nabla u\)
allows us to use only the mixed derivative \(\partial_1\partial_2u\)
controlled by horizontal viscosity. The order is sharp even for
a steady force and zero initial velocity.

The comparison with a prescribed smooth solenoidal field in
\eqref{eq:full-residual} is a relative energy estimate, cf.~\cite{Lasarzik}.
The factor \(\varepsilon^{-1/2}\) multiplying the \(L^1_tL^2_x\) norm
of the momentum residual in \eqref{eq:full-residual} is sharp on a
unit interval for velocities with the same initial datum, as the
\hyperlink{ex:fixed-datum}{zero-data example in Section~\ref*{sec:examples}} shows.

The frequency condition \eqref{eq:shell} follows, for \(M=M_\infty\), from
finite-dimensional approximation in the long-time mean,
\begin{equation}\label{eq:meanforce}
 \inf_{\substack{V\subset H\\ \dim V<\infty}}M_\infty(\|(1-P_V)f\|_H)=0 ,
\end{equation}
where \(P_V\) denotes the \(H\)-orthogonal projection onto the subspace \(V\).
For fixed \(V\), the operator norm of
\(\Delta_j^{\rm v}\operatorname{curl}:V\to L^2\) tends to zero as
\(j\to\infty\). Since \(\|\Gamma_{2^{-j}}\|_{L^1(\R)}=1\), decomposing
\(f=P_Vf+(1-P_V)f\) in \eqref{eq:filtered} gives, for \(M=M_1,M_\infty\),
\[
 M\bigl((\|H_j(f)\|_2)_{j\ge J}\bigr)
 \le \sup_{j\ge J}\|\Delta_j^{\rm v}\operatorname{curl}\|_{V\to L^2}
       M(\|f\|_H)+M(\|(1-P_V)f\|_H).
\]
Taking \(J\to\infty\) and then the infimum over \(V\) proves
\eqref{eq:shell} with \(M_\infty\) under \eqref{eq:meanforce}, and with
\(M_1\) under \eqref{eq:spatial}. The
\hyperlink{ex:translating}{translating force in Section~\ref*{sec:examples}}
satisfies \eqref{eq:shell} with \(M=M_1\) and has a noncompact forward orbit.

For the algebraic dissipation bounds in \eqref{eq:rates}, let
\(m_\delta(D_2)\) have symbol
\(\min\{1,\delta(1+\xi_2^2)^{1/2}\}\), \(0<\delta\le1\), and set
\[
 \Omega_f(\delta)=M_1\bigl(\|m_\delta(D_2)\operatorname{curl}f\|_2\bigr),
 \qquad 0<\delta\le1 .
\]

For \(h=f,\operatorname{curl}f\) define the uniform long-time
root mean square of its unit-interval integrals by
\[
 \mathfrak{m}_2(h)=\lim_{N\to\infty}
 \left[\sup_b\frac1N\sum_{i=0}^{N-1}
 \left(\int_{b+i}^{b+i+1}\|h(r)\|_2\,dr\right)^2\right]^{1/2}.
\]
The supremum of the unnormalized sum is subadditive in \(N\), which
ensures existence of the limit. Set \(A_0=\mathfrak{m}_2(f)\) and
\(A_\omega=\mathfrak{m}_2(\operatorname{curl}f)\).

\begin{theorem}[Rate of vertical dissipation]\label{th:rate}
Let \(B\subset H\) be nonempty and bounded. Assume \(K<\infty\) and
\(\Omega_f(\delta)\le A\delta^\sigma\) for some \(A\ge0\), \(0<\sigma\le1\)
and all \(0<\delta\le1\). There exist constants
\(c_{\alpha,\eta},C_{\alpha,\eta}>0\) such that one may take
\(\kappa=c_{\alpha,\eta}K^2\) or any \(\kappa>0\) satisfying
\begin{equation}\label{eq:mean-growth}
 \kappa>C_{\alpha,\eta}\min\left\{A_0A_\omega,\
   \bigl(\min\{A_0,A_\omega\}A_\omega\bigr)^{2/3},\
   A_\omega\sqrt{\log(2+A_\omega)}\right\}.
\end{equation}
For \(0<\beta\le\sigma\) with \(\beta\kappa<\alpha\), the solution
\(u=U_{\varepsilon,g}(\cdot,s)u_{\rm in}\) obeys
\begin{equation}\label{eq:rates}
\begin{aligned}
 \int_{s+a}^{s+a+1}D_\varepsilon(u)\,dr
       &\le C_B(e^{-2\alpha a}+\varepsilon^\beta), &&a\ge0,\\
 \frac1T\int_s^{s+T}D_\varepsilon(u)\,dr
       &\le C_B(T^{-1}+\varepsilon^\beta), &&T\ge1 .
\end{aligned}
\end{equation}
The bounds are uniform for \(u_{\rm in}\in B\), \(g\in\Sigma_f\), \(s\in\R\)
and \(0<\varepsilon\le1\). The constant \(C_B\) may depend on
\(B,f,A,\alpha,\eta,\sigma,\kappa,\beta\).
If \(\sigma\kappa<\alpha\), one may take \(\beta=\sigma\).
If \(\sigma\kappa>\alpha\), both estimates extend to the endpoint
\(\beta=\alpha/\kappa\).
At \(\sigma\kappa=\alpha\), replace \(\varepsilon^\beta\) in both
lines of \eqref{eq:rates} by
\(\varepsilon^\sigma(1+|\log\varepsilon|)^2\).
For \(0<\sigma<1\) with \(\sigma\kappa<\alpha\), the stronger
assumption \(\Omega_f(\delta)=o(\delta^\sigma)\) gives
\(o(\varepsilon^\sigma)\) in place of \(\varepsilon^\sigma\)
in \eqref{eq:rates}, with \(\beta=\sigma\).
If \(A_0 A_\omega=0\), \eqref{eq:rates} holds with
\(\beta=\sigma\) for every finite \(K\).

For the second line of \eqref{eq:rates} and its logarithmic endpoint,
the assumption \(\Omega_f(\delta)\le A\delta^\sigma\) may be replaced by
\begin{equation}\label{eq:mean-modulus}
 \sup_{b\in\R}\sum_{i=0}^{N-1}
 \left(\int_{b+i}^{b+i+1}\|m_\delta(D_2)\operatorname{curl}f(r)\|_2\,dr\right)^2
 \le A^2(1+N\delta^{2\sigma})\quad (N\in\mathbb N,\ 0<\delta\le1).
\end{equation}
For each \(0<\sigma\le1\) a fixed smooth force with arbitrarily small
\(K\) and \(\Omega_f(\delta)=O(\delta^\sigma)\) gives a lower bound
\(c\varepsilon_n^\sigma\), \(c>0\), for both left-hand sides of
\eqref{eq:rates} along sequences \(\varepsilon_n\downarrow0\),
\(a_n\to\infty\) and \(T_n\to\infty\) satisfying
\(e^{-2\alpha a_n}+T_n^{-1}=o(\varepsilon_n^\sigma)\).
Here \(g=f,\ s=0,\ u_{\rm in}=0\). At \(\sigma=1\) a second smooth
force satisfies \eqref{eq:mean-modulus} and has a positive lower
bound for the dissipation on a sequence of late unit intervals.
For the same zero initial datum, the time mean is bounded below by
\(c/T_n\) along a sequence with \(\varepsilon_nT_n\to0\), and by
\(c\varepsilon_n\) along another with \(\varepsilon_n T_n\to\infty\),
in both cases with \(\varepsilon_n\downarrow0,\ T_n\to\infty\).
\end{theorem}

Translation boundedness \(K<\infty\) suffices for the passage to
\(\Sigma_f\) in Theorem~\ref{th:rate}. The unit-interval bound uses
\(\Omega_f(\delta)\le A\delta^\sigma\), and the time-mean bound also
holds under \eqref{eq:mean-modulus}. In particular,
\(M_1(\|(1-\partial_2^2)^{\sigma/2}\operatorname{curl}f\|_2)<\infty\)
implies \(\Omega_f(\delta)\le C\delta^\sigma\), since
\(\min(1,y)\le y^\sigma\) for \(y\ge0\).

A compact uniform attractor \(\mathcal A_\varepsilon\subset H\)
is the minimal compact set such that, for every nonempty bounded \(B\subset H\),
\[
 \sup_{g\in\Sigma_f,\,s\in\R}
    \operatorname{dist}_H(U_{\varepsilon,g}(s+t,s)B,\mathcal A_\varepsilon)
       \longrightarrow0\qquad(t\to\infty),
 \quad
 \operatorname{dist}_H(C,D)=\sup_{v\in C}\inf_{w\in D}\|v-w\|_H .
\]
Here \(\operatorname{dist}_H\) is the one-sided Hausdorff semidistance.
Upper semicontinuity at \(\bar\varepsilon\) means
\(\operatorname{dist}_H(\mathcal A_\varepsilon,\mathcal A_{\bar\varepsilon})\to0\)
as \(\varepsilon\to\bar\varepsilon\) within the parameter interval.
Theorem~\ref{th:sharp}\textup{(ii)} gives the spatial regularity
threshold for the time primitive in the following condition.
For every \(R,d>0\),
there are solenoidal \(q,F\), with \(q\) satisfying \eqref{eq:spatial}, such that
\begin{equation}\label{eq:primitive}
 P_R^{\rm h}f=q+\partial_t F,\qquad \|F\|_{L^\infty H^2}\le d .
\end{equation}

\begin{theorem}[Uniform attractors and compactness of forcing averages]\label{th:primitive}
\textup{(i)} \emph{Compactness up to zero vertical viscosity.}
Suppose that for each \(R,d>0\) there exist solenoidal
\(q\in L^1_{\rm loc}(\R;H)\) satisfying \eqref{eq:spatial} and
\(F\in L^\infty(\R;H)\), with \(\widehat F\) supported in
\(\{|\xi_1|\le R\}\) in the spatial variables, such that
\begin{equation}\label{eq:attractor-local}
\begin{gathered}
 P_R^{\rm h} f=q+\partial_tF,\\
 \|F\|_{L^\infty H}+
 M_1(\|\partial_2\operatorname{curl}F\|_{L^2_{\rm uloc}}^2)^{1/2}<d .
\end{gathered}
\end{equation}
If \(s_n\to-\infty\), \(g_n\to g\) in \(\Sigma_f\),
\(\varepsilon_n\to\bar\varepsilon\in[0,1]\) and \(u_{\rm in}^n\) is bounded in \(H\),
then a subsequence of \(u_n=U_{\varepsilon_n,g_n}(\cdot,s_n)u_{\rm in}^n\)
converges to a bounded complete trajectory \(u\) for
\((\bar\varepsilon,g)\). Along this subsequence, on each compact time
interval \(I\),
\begin{equation}\label{eq:strong}
\begin{aligned}
 u_n&\longrightarrow u &&\text{in }C(I;H),\\
 (\sqrt\eta\,\partial_1u_n,\sqrt{\varepsilon_n}\,\partial_2u_n)
 &\longrightarrow(\sqrt\eta\,\partial_1u,\sqrt{\bar\varepsilon}\,\partial_2u)
 &&\text{in }L^2(I;H\times H).
\end{aligned}
\end{equation}
Along the same subsequence \eqref{eq:pressure-strong} holds on \(I\).
The uniform attractor \(\mathcal A_\varepsilon\) exists for every
\(\varepsilon\in[0,1]\). Both \(\mathcal A_\varepsilon\) in \(H\) and
\[
 \{(v,\pi[v]):v\in\mathcal A_\varepsilon\}
      \quad\text{in } H\times(H^1\cap C_0)
\]
are compact and upper semicontinuous at every
\(\bar\varepsilon\in[0,1]\).
The set of triples \((\varepsilon,g,u)\) with \(u\in\mathcal K_{\varepsilon,g}\)
is compact in \([0,1]\times\Sigma_f\times C_{\rm loc}(\R;H)\).
Write \(\mathcal K_{\varepsilon,g}(t)=\{u(t):u\in\mathcal K_{\varepsilon,g}\}\).
Then \(\mathcal A_\varepsilon=\bigcup_{g\in\Sigma_f}\mathcal K_{\varepsilon,g}(0)\).
For each \(g\in\Sigma_f\), the family
\(\{\mathcal K_{\varepsilon,g}(t)\}_{t\in\R}\) is the pullback attractor
of \(U_{\varepsilon,g}\) for bounded subsets of \(H\). For \(g_n\to g\)
in \(\Sigma_f\) and \(\varepsilon_n\to\bar\varepsilon\),
\[
 \operatorname{dist}_H\bigl(\mathcal K_{\varepsilon_n,g_n}(0),
                      \mathcal K_{\bar\varepsilon,g}(0)\bigr)\longrightarrow0 .
\]
If \(f\) is time independent, \(\mathcal A_\varepsilon\) is the global
attractor of the autonomous semigroup.
The dissipation limits \eqref{eq:mean}, \eqref{eq:late} and
\eqref{eq:complete-limit} hold.
There are smooth bounded forces
satisfying \eqref{eq:primitive} that fail both \eqref{eq:spatial}
and \eqref{eq:meanforce}. Condition \eqref{eq:attractor-local} also allows smooth
forces that fail \eqref{eq:primitive}.

\textup{(ii)} \emph{Time integrals of the force.}
Assume both conditions in \eqref{eq:ui}. For each fixed
\(0<\varepsilon\le1\) a compact uniform attractor in \(H\) exists
if and only if, for every \(\tau>0\),
\begin{equation}\label{eq:compact-averages}
 \left\{\int_a^{a+\tau} f(r)\,dr:a\in\R\right\}
       \text{ is relatively compact in }H^{-1}(\R^2).
\end{equation}
Equivalently, the exponentially averaged force
\[
 E_f(t)=\int_{-\infty}^t e^{-(t-r)} f(r)\,dr
\]
satisfies the spatial tightness condition
\begin{equation}\label{eq:historytight}
 \lim_{R\to\infty}\sup_{t\in\R}
       \int_{|x|>R}|E_f(t,x)|^2\,dx=0 .
\end{equation}
Condition \eqref{eq:historytight} is equivalent to the same limit with
\(E_f(t)\) replaced by the
single finite average \(\int_{t-1}^t e^{-(t-r)}f(r)\,dr\).
In \eqref{eq:compact-averages} it is enough to test two lengths
with irrational ratio. Relative compactness for a single prescribed
length need not imply \eqref{eq:compact-averages} for all lengths.
Under \eqref{eq:compact-averages}, on every closed subinterval of
\((0,1]\) the convergences \eqref{eq:strong} and
\eqref{eq:pressure-strong} hold, as do the upper semicontinuity
assertions in part \textup{(i)} for \(\mathcal A_\varepsilon\), its
pressure graph and the sections \(\mathcal K_{\varepsilon,g}(0)\).
At \(\varepsilon=0\), existence of a compact uniform attractor still
implies \eqref{eq:compact-averages}.

For every \(r_0>0\) there is a smooth solenoidal \(f\), vanishing on
\((-\infty,0]\), that satisfies \eqref{eq:compact-averages},
\(\sup_t\|f(t)\|_H\le r_0\), and
\(f\in L^1(\R;H^\sigma)\cap C_0(\R;H^\sigma)\) for \(0\le\sigma<1\).
Its translates are relatively compact in
\(C_{\rm loc}(\R;H^\sigma)\) for every \(0\le\sigma<1\). For
\(u_\varepsilon(t)=U_{\varepsilon,f}(t,0)0\), \(t\ge0\), one has
\(u_\varepsilon(t)\to0\) in \(H\) as \(t\to\infty\) for each fixed
\(0<\varepsilon\le1\), and
\begin{equation}\label{eq:iterated-zero}
 \lim_{T\to\infty}\lim_{\varepsilon\downarrow0}
 \frac1T\int_0^T D_\varepsilon(u_\varepsilon(r))\,dr
 =
 \lim_{\varepsilon\downarrow0}\lim_{T\to\infty}
 \frac1T\int_0^T D_\varepsilon(u_\varepsilon(r))\,dr=0 .
\end{equation}
For the same \(f\), the mean vertical enstrophy dissipation has a
strictly positive lower bound along a sequence
\(\varepsilon_n\downarrow0,\ T_n\to\infty\), as in \eqref{eq:positive}.
Extend \(u_0\) by zero on \((-\infty,0)\). The pullback attractor of
\(U_{0,f}\) has section \(\{u_0(t)\}\) at each \(t\in\R\).
No compact subset of \(H\) attracts the forward orbit \(u_0([0,\infty))\).

\textup{(iii)} \emph{Stokes averages at positive vertical viscosity.}
Fix \(0<\varepsilon\le1\) and assume only
\(K=M_1(\|f\|_H)<\infty\). Set
\(T_\varepsilon(r)=\exp(r[\eta\partial_1^2+\varepsilon\partial_2^2-\alpha])\).
For any prescribed \(\tau>0\), a compact uniform attractor in \(H\)
exists if and only if
\begin{equation}\label{eq:stokes-window}
 \left\{\int_0^\tau T_\varepsilon(r)f(t-r)\,dr:t\in\R\right\}
                  \quad\text{is relatively compact in }H .
\end{equation}
If \eqref{eq:stokes-window} holds at one positive viscosity, it holds
at every \(0<\varepsilon\le1\). The resulting attractors are upper
semicontinuous on \((0,1]\).
\end{theorem}

In particular, suppose that the force \(f\) itself satisfies
\eqref{eq:spatial}. For each measurable \(J\subset[a,a+1]\),
\[
 \int_J\|f(r)\|_H\,dr\le d+|J|\max_{z\in K_d}\|z\|_H .
\]
Thus \eqref{eq:ui} holds. Taking \(V=\operatorname{span}K_d\) in
\eqref{eq:meanforce} and covering \([a,a+T]\) by \(\lceil T\rceil\)
unit intervals gives \eqref{eq:meanforce}. For \eqref{eq:attractor-local}
take \(q=P_R^{\rm h}f\) and \(F=0\). The contraction \(P_R^{\rm h}\) maps
\(K_d\) into a ball in the finite-dimensional space \(P_R^{\rm h}V\).
Theorem~\ref{th:primitive}\textup{(i)} therefore gives both compact
uniform attraction and \eqref{eq:mean}--\eqref{eq:complete-limit} under
\eqref{eq:spatial}.

\begin{theorem}[Sharpness and the effect of transport]\label{th:sharp}
\textup{(i)} \emph{Time convolution kernels.}
Let \(\varphi\in L^1(\R)\) be real with \(\int_\R\varphi=1\), put
\(\varphi_h(t)=h^{-1}\varphi(t/h)\), and let \(\ell_j>0\). Replace
\(\Gamma_{2^{-j}}\) in \eqref{eq:filtered} by \(\varphi_{\ell_j}\).
Set \(L=\limsup_{j\to\infty}2^j\ell_j\). For \(M=M_1\) or \(M=M_\infty\),
the modified condition \eqref{eq:shell} implies \eqref{eq:mean}
for every force satisfying \eqref{eq:ui} if and only if
\begin{equation}\label{eq:kernel-threshold}
 L=0\qquad\text{or}\qquad
 0<L<\infty\ \text{ and }\ \widehat\varphi(\zeta)\ne0\quad(\zeta\in\R).
\end{equation}
Under \eqref{eq:kernel-threshold}, the modified condition with \(M=M_1\)
also gives \eqref{eq:late} and \eqref{eq:complete-limit}. If
\eqref{eq:kernel-threshold} fails, there exists a smooth bounded force
satisfying the modified unit-interval condition for which \eqref{eq:mean}
fails with \(s=0\) and \(u_{\rm in}=0\). At \(\ell_j=2^{-j}\) the Gaussian is
therefore admissible, whereas \(\varphi=\tfrac12\mathbf{1}_{[-1,1]}\) admits
a counterexample. Both kernels are admissible when \(2^j\ell_j\to0\). At the critical scale,
imposing \eqref{eq:shell} for two rectangular kernels whose widths
have irrational ratio implies \eqref{eq:mean}.

\textup{(ii)} \emph{Spatial regularity of the time primitive.}
For each \(r_0>0\) there is a smooth solenoidal force \(f\) such that
\begin{equation}\label{eq:small}
 \sup_t\|f(t)\|_H\le r_0,\qquad
 f\in L^1(\R;H^\sigma)\cap C_0(\R;H^\sigma)
 \quad(0\le\sigma<1).
\end{equation}
For every \(0\le\sigma<2\), this force satisfies \eqref{eq:primitive} with
\(H^\sigma\) in place of \(H^2\). For \(u_\varepsilon=U_{\varepsilon,f}(\cdot,0)0\)
there exist \(\varepsilon_n\downarrow0\) and \(T_n\to\infty\) with
\begin{equation}\label{eq:positive}
 \liminf_{n\to\infty}\frac{\varepsilon_n}{T_n}\int_0^{T_n}
            \|\partial_2\operatorname{curl}u_{\varepsilon_n}(r)\|_2^2\,dr>0 .
\end{equation}
For this force the two iterated limits in \eqref{eq:iterated-zero} also vanish.

More generally, let \(m:[0,\infty)\to[1,\infty)\) be nondecreasing,
with \(m(r)\le C(1+r)^J\) for some \(C,J>0\), and set
\(\|z\|_{H_m}=\|m(|\xi|)\widehat z(\xi)\|_{L^2_\xi}\).
Condition \eqref{eq:primitive} with \(H_m\) in place of \(H^2\)
implies \eqref{eq:mean} for every force satisfying \eqref{eq:ui}
if and only if
\begin{equation}\label{eq:radial-weight}
   \liminf_{r\to\infty}\frac{m(r)}{1+r^2}>0 .
\end{equation}
If \eqref{eq:radial-weight} fails, the force in \eqref{eq:small}
can be chosen to satisfy the primitive condition in \(H_m\) and in
every \(H^\sigma\), \(0\le\sigma<2\), while \eqref{eq:positive} and both zero
iterated limits hold for initial time and datum zero. In
\eqref{eq:attractor-local}, replacing
\(\|\partial_2\operatorname{curl}F\|_{L^2_{\rm uloc}}\) by
\(\|\partial_2\operatorname{curl}F\|_{H^{-\delta}_{\rm uloc}}\),
for any \(\delta>0\), allows the positive lower bound \eqref{eq:positive}.

\textup{(iii)} \emph{Dependence on nonlinear transport.}
For every \(r_0>0\) there are a smooth force \(f\)
and a smooth time-independent solenoidal field \(h\) with
\(\|f\|_{L^\infty H}+\|h\|_H\le r_0\). Each separately satisfies
\eqref{eq:mean}, \eqref{eq:late} and \eqref{eq:complete-limit}.
For \(f+h\) the lower bound \eqref{eq:positive} holds from \(s=0\)
and \(u_{\rm in}=0\).

For the same \(f+h\) there is a scalar unitary spatial Fourier
multiplier \(\mathcal U\) preserving real fields such that
\(\mathcal U(f+h)\) satisfies \eqref{eq:attractor-local}.
For any two bounded spatial Fourier multipliers \(A,B\) with the same
target space and all \(s,t\in\R\),
\begin{equation}\label{eq:equal-spectra}
 \big(A(f(t)+h),B(f(s)+h)\big)_{L^2}
 =\big(A\mathcal U(f(t)+h),B\mathcal U(f(s)+h)\big)_{L^2}.
\end{equation}
The solutions of the linear damped Stokes equation forced by \(f+h\)
and by \(\mathcal U(f+h)\), both issued from zero at the same time,
have equal vertical dissipation at every later time for \(0<\varepsilon\le1\).
For any prescribed \(M>0\) the spatial Fourier transforms of the two
forces can also be chosen to agree on \(\{|\xi_2|\le M\}\) at every time.
\end{theorem}

By Theorem~\ref{th:primitive}\textup{(i)}, the transformed force
\(\mathcal U(f+h)\) in Theorem~\ref{th:sharp}\textup{(iii)} satisfies
\eqref{eq:mean}. The lower bound \eqref{eq:positive} holds for \(f+h\),
and the corresponding Stokes solutions have identical vertical
dissipation for every \(0<\varepsilon\le1\).

Section~\ref{sec:energy} gives the pressure estimates, establishes the
energy and enstrophy balances and proves convergence of the forcing work.
Section~\ref{sec:proofs} proves the dissipation estimates and the
attractor criteria in Theorems~\ref{th:mean}--\ref{th:primitive}.
Section~\ref{sec:examples} proves sharpness of the sampling and rate
estimates, constructs the force in Theorem~\ref{th:primitive}\textup{(ii)},
and proves Theorem~\ref{th:sharp}.

\section{Energy estimates and convergence of the forcing work}\label{sec:energy}

\emph{Recovery of the pressure.}
Let \(\mathbb P\) be the Leray projection with symbol
\(\mathrm{Id}-\xi\otimes\xi/|\xi|^2\) for \(\xi\ne0\). Since \(H^1\hookrightarrow L^4\),
Plancherel's theorem gives a unique \(L^2\) pressure, with
\[
 \widehat{\pi[v]}(\xi)=-\sum_{i,j=1}^2
 \frac{\xi_i\xi_j}{|\xi|^2}\widehat{v_i v_j}(\xi),\qquad
 \|\pi[v]\|_2\le\|v\|_4^2 .
\]
In particular,
\[
 (v\cdot\nabla)v+\nabla\pi[v]=\mathbb P\operatorname{div}(v\otimes v).
\]
Since \(g\) is solenoidal, \eqref{eq:ns} is equivalent in distributions
to the solenoidal evolution
\begin{equation}\label{eq:projected}
 \partial_tu+\mathbb P\operatorname{div}(u\otimes u)+\alpha u
 =\eta\partial_1^2u+\varepsilon\partial_2^2u+g,\qquad u(s)=u_{\rm in}.
\end{equation}

We claim that for \(v,w\in H\),
\begin{equation}\label{eq:pressure-lip}
 \|\pi[v]-\pi[w]\|_{H^1}+\|\pi[v]-\pi[w]\|_\infty
 \le C(\|v\|_H+\|w\|_H)\|v-w\|_H .
\end{equation}
Write \(\mathcal B(v,w)\) for the symmetric bilinear form obtained by replacing
\(v_i v_j\) by \(v_i w_j\) in the pressure formula. Let \(v^{(j)},w^{(k)}\)
be the Fourier projections of \(v,w\) onto
\(2^j\le|\xi|<2^{j+1}\) and \(2^k\le|\xi|<2^{k+1}\), respectively,
with \(j,k\in\mathbb Z\). For \(j\le k\) and \(\xi=\zeta+\theta\) in the
convolution integral, \(\theta\cdot\widehat w^{(k)}(\theta)=0\) gives
\[
 \frac{|\xi\cdot\widehat w^{(k)}(\theta)|}{|\xi|}
 \le C2^{j-k}|\widehat w^{(k)}(\theta)|.
\]
Indeed, \(|\xi|\ge 2^{k-1}\) for \(k\ge j+2\), and otherwise
\(2^{j-k}\ge1/2\). Young's convolution inequality,
\(\|\widehat v^{(j)}\|_1\le C2^j\|v^{(j)}\|_2\) and \(|\xi|\le 2^{k+2}\) yield
\[
 \|\widehat{\mathcal B(v^{(j)},w^{(k)})}\|_1+\|\nabla \mathcal B(v^{(j)},w^{(k)})\|_2
 \le C2^{j-k}(2^j\|v^{(j)}\|_2)(2^k\|w^{(k)}\|_2).
\]
Symmetry and summation against the \(\ell^1\) kernel \(2^{-|j-k|}\)
bound the sum by \(C\|\nabla v\|_2\|\nabla w\|_2\). The partial sums
converge in \(L^2\) by \(\|\mathcal B(v,w)\|_2\le\|v\|_4\|w\|_4\).
Fourier inversion thus gives \(\mathcal B(v,w)\in C_0\), and
\(\pi[v]-\pi[w]=\mathcal B(v+w,v-w)\) proves \eqref{eq:pressure-lip}.

In two dimensions incompressibility gives
\[
 \Delta\pi[v]=2\det\nabla v
 =2(\partial_1v_1\,\partial_2v_2-\partial_2v_1\,\partial_1v_2).
\]
For scalar \(a,b\in H^1\) with \(\partial_1\partial_2 a,\partial_1\partial_2 b\in L^2\),
one-dimensional Sobolev inequalities give
\begin{equation}\label{eq:pressure-product}
\begin{aligned}
 \|\partial_1a\,\partial_2 b\|_2^2
 &\le\|\partial_1a\|_{L^2_{x_1}L^\infty_{x_2}}^2
      \|\partial_2b\|_{L^\infty_{x_1}L^2_{x_2}}^2\\
 &\le 4\|\partial_1a\|_2\|\partial_2b\|_2
       \|\partial_1\partial_2a\|_2\|\partial_1\partial_2b\|_2 .
\end{aligned}
\end{equation}
Consequently, for \(v\in H\) with \(\partial_1\partial_2v\in L^2\),
\begin{equation}\label{eq:pressure-hessian}
 \|\nabla^2\pi[v]\|_2=\|\Delta\pi[v]\|_2
 \le C\|\nabla v\|_2\|\partial_1\partial_2v\|_2 .
\end{equation}
Only the horizontal dissipation is needed to integrate the square of
this bound in time.

\emph{Energy identities and uniqueness.}
For solenoidal \(u,v\in H\), Plancherel's identity gives
\((u,v)_H=(u,v)_{L^2}+(\operatorname{curl}u,\operatorname{curl}v)_{L^2}\).
Let \(u=U_{\varepsilon,g}(\cdot,s)u_{\rm in}\) with \(g\in L^1_{\rm loc}(\R;H)\).
For \(t\ge s\) the damped \(H^1\) estimate reads
\begin{equation}\label{eq:bound}
 \|u(t)\|_H
 \le e^{-\alpha(t-s)}\|u_{\rm in}\|_H+
             \int_s^t e^{-\alpha(t-r)}\|g(r)\|_H\,dr .
\end{equation}
On each interval \([a,b]\subset[s,\infty)\) the weighted energy identity is
\begin{equation}\label{eq:energy}
\begin{aligned}
 \|u(b)\|_H^2+2\int_a^b e^{-2\alpha(b-r)}
       \bigl(\eta\|\partial_1u\|_H^2+D_\varepsilon(u)\bigr)\,dr
 &=e^{-2\alpha(b-a)}\|u(a)\|_H^2\\
 &\quad+2\int_a^b e^{-2\alpha(b-r)}(g,u)_H\,dr .
\end{aligned}
\end{equation}
Let \(\Pi_N\) be the Fourier projection onto \(\{|\xi|\le N\}\).
In the Fourier truncation of \eqref{eq:projected} the convection term is
\(\Pi_N\mathbb P((u_N\cdot\nabla)u_N)\), the force is \(\Pi_Ng\) and
\(u_N(s)=\Pi_Nu_{\rm in}\). With \(\omega_N=\operatorname{curl}u_N\),
incompressibility gives
\[
 \int_{\R^2}u_N\cdot\nabla |u_N|^2\,dx
 =\int_{\R^2}u_N\cdot\nabla\omega_N^2\,dx=0 .
\]
Testing with \(u_N\) and \(\omega_N\) yields \eqref{eq:energy}
for \((u_N,\Pi_Ng)\). For \(d>0\) the differential inequality implies
\[
 \left(\frac{d}{dt}+\alpha\right)(\|u_N\|_H^2+d^2)^{1/2}
 \le \|\Pi_Ng\|_H+\alpha d .
\]
Integration and passage to \(d\downarrow0\) give \eqref{eq:bound}
and extend \(u_N\) to \([s,\infty)\).
On each bounded interval \(I\subset[s,\infty)\), the projected equation gives
\(\|\partial_tu_N-\Pi_Ng\|_{H^{-1}}\le C(\|u_N\|_H+\|u_N\|_H^2)\).
Local Rellich compactness, interpolation between \(H^1\) and \(H^{-1}\)
and absolute continuity of the integral of \(\|g\|_H\) give
\(u_N\to u\) in \(C(I;L^2_{\rm loc})\) along a subsequence.
The tensors \(u_N\otimes u_N\) are bounded in \(L^2(I\times\R^2)\)
and converge locally in \(L^1\) to \(u\otimes u\). Hence they converge
weakly in \(L^2(I\times\R^2)\). For each smooth compactly supported
test field \(\phi\),
\(\nabla\Pi_N\mathbb P\phi\to\nabla\mathbb P\phi\) in \(L^2(I\times\R^2)\).
Passing to the limit in the truncation of \eqref{eq:projected} gives \eqref{eq:ns} with
pressure \(\pi[u]\). The limit is weakly continuous in \(H\)
and satisfies \(\sqrt{\eta}\,\partial_1u,\sqrt{\varepsilon}\,\partial_2u
\in L^2(I;H)\) by \eqref{eq:energy} for \(u_N\).

Set \(\omega=\operatorname{curl}u\) and denote spatial mollification
at radius \(h\) by a subscript \(h\). We use the renormalization
argument of DiPerna and Lions \cite{DL} for the transport term.
The commutator in the mollified curl equation satisfies
\[
 \|u\cdot\nabla\omega_h-(u\cdot\nabla\omega)_h\|_1
 \le C\|\nabla u\|_2\sup_{|y|\le h}\|\omega(\cdot-y)-\omega\|_2 .
\]
Indeed, the term containing \(\omega(x)\) in the commutator integral
vanishes by \(\nabla\cdot u=0\), so that the integrand contains the
difference \(\omega(x-y)-\omega(x)\). Translation continuity
in \(L^2\) and dominated convergence give convergence of the commutator
to zero in \(L^1(I\times\R^2)\). Choose smooth convex
\(\beta_m\) with \(\beta_m(0)=\beta'_m(0)=0\), \(0\le\beta_m''\le1\),
\(\beta_m''=1\) on \([-m,m]\) and \(\beta_m''=0\) outside \([-2m,2m]\).
Test by \(\beta'_m(\omega_h)\) with a spatial cutoff of radius \(R\).
The cutoff errors are \(O_{m,h}(R^{-1})\) since
\(|\beta_m(z)|\le2m|z|\) and \(|\beta'_m(z)|\le |z|\).
First let \(R\to\infty\), then \(h\downarrow0\).
Since \(\|\beta_m'\|_\infty\le 2m\), the commutator pairing tends to zero.
Spatial mollification converges strongly in \(L^2(I\times\R^2)\)
for both \(\sqrt{\eta}\,\partial_1\omega\) and
\(\sqrt{\varepsilon}\,\partial_2\omega\).
Letting \(m\to\infty\) by dominated convergence gives
\[
 \tfrac12[\|\omega\|_2^2]_a^b+
 \int_a^b\bigl(\alpha\|\omega\|_2^2+
             \eta\|\partial_1\omega\|_2^2+
             \|\sqrt{\varepsilon}\,\partial_2\omega\|_2^2\bigr)\,dr
     =\int_a^b(\operatorname{curl}g,\omega)_{L^2}\,dr .
\]
At \(r=a,b\), the mollified trace \(\omega_h(r)\) converges to
\(\omega(r)\) in \(L^2\). The kinetic energy balance follows by testing
the velocity equation with \(\Pi_Nu\) and sending \(N\to\infty\), since
\(\langle\nabla\pi[u],\Pi_Nu\rangle=0\) and
\(u\in L^\infty_t H^1_x\subset L^\infty_t L^4_x\).
Adding the kinetic energy and enstrophy balances and multiplying the
differential identity by \(e^{2\alpha t}\) gives \eqref{eq:energy}
for \(0\le\varepsilon\le1\). Weak continuity and continuity of
\(\|u(\cdot)\|_H\) then give \(u\in C([s,\infty);H)\).
For two solutions with the same viscosity and force put \(w=u-v\).
One-dimensional Sobolev interpolation in \(x_1,x_2\), using
\(\partial_2w_2=-\partial_1w_1\), gives
\begin{align}
 |((w\cdot\nabla)v,w)_{L^2}|
 &\le C(\|\nabla v\|_2\|\partial_1\partial_2v\|_2)^{1/2}
                  \|w\|_2^{3/2}\|\partial_1w\|_2^{1/2}\notag\\
 &\le \tfrac{\eta}{2}\|\partial_1w\|_2^2+
 C_\eta(\|\nabla v\|_2\|\partial_1\partial_2v\|_2)^{2/3}\|w\|_2^2 .
 \label{eq:anisotropic-difference}
\end{align}
For the first product \(w_1\partial_1v\) put \(w_1\) in
\(L^2_{x_2}L^\infty_{x_1}\) and \(\partial_1v\) in
\(L^\infty_{x_2}L^2_{x_1}\). For \(w_2\partial_2v\), use
\(w_2\in L^2_{x_1}L^\infty_{x_2}\) and
\(\partial_2v\in L^\infty_{x_1}L^2_{x_2}\).
Since \(\nabla v\in L^\infty(I;L^2)\) and
\(\partial_1\partial_2v\in L^2(I;L^2)\), the coefficient of
\(\|w\|_2^2\) in \eqref{eq:anisotropic-difference} belongs to \(L^1(I)\).
Testing the difference equation by \(w\) and applying Gronwall's
inequality yields \(w(t)=0\) for all \(t\ge s\) whenever \(w(s)=0\).

\emph{The forcing hull and weak convergence of solutions.}
For a bounded interval \(I\), a measurable \(J\subset I\), and a
finite-dimensional subspace \(V\subset H\), the functionals
\[
 g\longmapsto\int_J\|g(r)\|_H\,dr,\qquad
 g\longmapsto\int_J\|(1-P_V)g(r)\|_H\,dr
\]
are convex and continuous on \(L^1(I;H)\), hence weakly lower
semicontinuous. Every \(g\in\Sigma_f\) therefore satisfies
\eqref{eq:ui} with the same bounds as \(f\). For every \(T>0\),
\[
 \sup_{g\in\Sigma_f,\,a\in\R}\int_a^{a+T}\|(1-P_V)g(r)\|_H\,dr
 =\sup_{a\in\R}\int_a^{a+T}\|(1-P_V)f(r)\|_H\,dr .
\]
In particular the approximation in \eqref{eq:meanforce} is uniform over the hull.
Uniform integrability on \(I\) and reflexivity of \(H\) give relative
weak compactness of the time translates in \(L^1(I;H)\) by the
vector-valued Dunford--Pettis criterion. On their weak closure the weak topology
is metrizable, since the Banach space \(L^1(I;H)\) is separable and
has a countable family of separating linear functionals. Restriction
to the increasing intervals \([-m,m]\) therefore gives compactness
and metrizability of \(\Sigma_f\). Translation in time preserves
\(\Sigma_f\), and
\begin{equation}\label{eq:cov}
 U_{\varepsilon,g}(t+h,s+h)=U_{\varepsilon,g(\cdot+h)}(t,s).
\end{equation}

On every bounded interval \(I\), \eqref{eq:bound}--\eqref{eq:energy}
give uniform bounds for \(u\) in \(L^\infty(I;H)\) and for the
viscosity-weighted derivatives in \(L^2(I;H)\), for bounded initial
data and forces in the hull. In particular, by Fourier
Cauchy--Schwarz with weight \((1+\xi_1^2)(1+\xi_2^2)\),
\begin{equation}\label{eq:mixed-embedding}
 \|u\|_{L^\infty_x}\le C\bigl(\|u\|_H+\|\partial_1\partial_2u\|_2\bigr),
 \qquad \|u\|_{L^2(I;L^\infty_x)}\le C_I .
\end{equation}
Equation \eqref{eq:projected} gives \(\|\partial_tu-g\|_{L^2(I;L^2)}\le C_I\), since
\(\|u\cdot\nabla u\|_2\le\|u\|_\infty\|\nabla u\|_2\) and
\(\|\varepsilon\partial_2^2u\|_2\le
\|\sqrt{\varepsilon}\,\partial_2u\|_H\) for \(0\le\varepsilon\le1\).
Consequently, for \(r\le t\) in \(I\),
\begin{equation}\label{eq:mod}
 \|u(t)-u(r)\|_2\le C_I(t-r)^{1/2}+\int_r^t\|g(\tau)\|_H\,d\tau .
\end{equation}
The constants in \eqref{eq:mixed-embedding} and \eqref{eq:mod} may
depend on the interval length and the bound for the initial data.
They are uniform in \(g\in\Sigma_f\), \(0\le\varepsilon\le1\), and the
location of \(I\) within the solution interval.
In particular, for \(T\ge1\), \(s\in\R\), \(g\in\Sigma_f\) and
\(u_{\rm in}\in B\subset H\) bounded, \eqref{eq:pressure-lip},
\eqref{eq:pressure-hessian} and \eqref{eq:energy} give
\begin{equation}\label{eq:pressure-average}
 \frac{\varepsilon}{T}\int_s^{s+T}\|\partial_2\pi[u]\|_{H^1}^2\,dt
 \le C_B\varepsilon\left(1+\frac1T\int_s^{s+T}
                      \|\partial_1 u\|_H^2\,dt\right)\le C_B\varepsilon .
\end{equation}
Summing the unit-interval bounds proves the last inequality for every
\(f\) with \(K<\infty\).

On \(I=[a,b]\), suppose that \(g_n\rightharpoonup g\) in \(L^1(I;H)\),
\(\varepsilon_n\to\bar\varepsilon\) in \([0,1]\) and \(z_n\rightharpoonup z\)
in \(H\). Set \(u_n=U_{\varepsilon_n,g_n}(\cdot,a)z_n\) and
\(u=U_{\bar\varepsilon,g}(\cdot,a)z\). Uniform integrability of the weakly
convergent forces, \eqref{eq:mod} and Rellich compactness on spatial
balls give relative compactness of \((u_n)\) in \(C(I;L^2_{\rm loc})\).
For each limit point the tensor products converge weakly in
\(L^2(I\times\R^2)\) by the same local convergence and \(L^4_x\)
bound as in the Fourier truncation. Passing to the limit in
\eqref{eq:projected} and using uniqueness by \eqref{eq:anisotropic-difference}
identifies every limit point with \(u\), so the full sequence converges
in \(C(I;L^2_{\rm loc})\). The bounds \eqref{eq:bound} and
\eqref{eq:energy} and distributional convergence then imply
\begin{equation}\label{eq:weak-traces}
\begin{aligned}
 u_n(t_n)&\rightharpoonup u(t) \quad\text{in }H
                  &&(t_n\to t,\ t_n,t\in I),\\
 (\sqrt\eta\,\partial_1u_n,\sqrt{\varepsilon_n}\,\partial_2u_n)
   &\rightharpoonup(\sqrt\eta\,\partial_1u,\sqrt{\bar\varepsilon}\,\partial_2u)
                  &&\text{in }L^2(I;H\times H).
\end{aligned}
\end{equation}
In particular, for every finite-dimensional \(V\subset H\),
\begin{equation}\label{eq:proj}
 \sup_{t\in I}\|P_V(u_n(t)-u(t))\|_H\to0 .
\end{equation}
Indeed, along a subsequence of maximizing times \(t_n\to t\),
\eqref{eq:weak-traces} and continuity of \(u\) give
\(u_n(t_n)-u(t_n)\rightharpoonup0\) in \(H\). The finite-rank
projection \(P_V\) maps weakly convergent sequences to norm-convergent ones.

We record a consequence for the pressure and the time derivative.
If the velocity and the two weighted derivatives converge strongly as in
\eqref{eq:strong}, then \eqref{eq:pressure-strong} holds.
Indeed, set \(w_n=u_n-u\). By \eqref{eq:pressure-lip} and
\eqref{eq:pressure-product}, expanding the difference of determinants gives
\[
\begin{aligned}
 \|\pi[u_n]-\pi[u]\|_{C(I;H^1\cap C_0)}
 &\le C_I\|w_n\|_{C(I;H)},\\
 \|\nabla^2(\pi[u_n]-\pi[u])\|_{L^2_tL^2_x}^2
 &\le C_I\|w_n\|_{C(I;H)}
           \|\partial_1\partial_2 w_n\|_{L^2_tL^2_x}.
\end{aligned}
\]
By \eqref{eq:mixed-embedding}, \(\|w_n\|_{L^2_tL^\infty_x}\to0\), whence
\[
 \|(u_n\cdot\nabla)u_n-(u\cdot\nabla)u\|_{L^2_tL^2_x}
 \le C_I\big(\|w_n\|_{L^2_tL^\infty_x}+\|w_n\|_{C(I;H)}\big)\to0 .
\]
Since \(\varepsilon_n\partial_2^2u_n
=\sqrt{\varepsilon_n}\,\partial_2(\sqrt{\varepsilon_n}\,\partial_2u_n)\),
both viscous terms converge in \(L^2_tL^2_x\). Subtraction in
\eqref{eq:ns} proves the second convergence in \eqref{eq:pressure-strong}.

For \(v=(v_1,v_2)\in H\) with \(\partial_1\partial_2v\in L^2\) and
\(h\in L^2_{\rm uloc}\), the vertical transport term will be estimated by
\begin{equation}\label{eq:localmult}
 \|v_2 h\|_2\le C(\|v\|_H+\|\partial_1\partial_2 v\|_2)
                     \|h\|_{L^2_{\rm uloc}} .
\end{equation}
The spatial inequality in \eqref{eq:mixed-embedding} holds
componentwise by the same Fourier estimate. Apply it to \(v_2\)
multiplied by smooth cutoffs equal to one on \(m+[0,1]^2\) and
supported in \(m+[-1,2]^2\), \(m\in\mathbb Z^2\).
Finite overlap of the enlarged squares yields
\[
 \sum_{m\in\mathbb Z^2}\|v_2\|_{L^\infty(m+[0,1]^2)}^2
       \le C(\|v\|_H^2+\|\partial_1\partial_2v\|_2^2).
\]
Multiplication by \(\|h\|_{L^2_{\rm uloc}}^2\) gives \eqref{eq:localmult}.

Condition \eqref{eq:primitive} implies \eqref{eq:attractor-local}.
Project \(q,F\) by \(P_R^{\rm h}\) and use
\(\|\partial_2\operatorname{curl}P_R^{\rm h}F\|_{L^2_{\rm uloc}}
\le C\|F\|_{H^2}\). The tolerance in \eqref{eq:primitive} is arbitrary.

\begin{lemma}[Convergence of the forcing work]\label{lem:work}
Assume \eqref{eq:attractor-local} and fix \(I=[a,b]\).
Let \(g_n,g\in\Sigma_f\) with \(g_n\rightharpoonup g\) in \(L^1(I;H)\),
\(\varepsilon_n\to\bar\varepsilon\) in \([0,1]\), and
\(z_n\rightharpoonup z\) in \(H\). Put
\(u_n=U_{\varepsilon_n,g_n}(\cdot,a)z_n\) and
\(u=U_{\bar\varepsilon,g}(\cdot,a)z\). For \(t_n\to t\) in \(I\),
\[
 \int_a^{t_n} e^{2\alpha r}(g_n(r),u_n(r))_H\,dr
 \longrightarrow \int_a^t e^{2\alpha r}(g(r),u(r))_H\,dr.
\]
\end{lemma}

\begin{proof}
We transfer the decomposition in \eqref{eq:attractor-local} to each
force in the hull. Fix \(R,d>0\). For each measurable subset
\(J\) of a unit interval, \eqref{eq:spatial} gives
\(\int_J\|q\|_H\le d'+|J|\sup_{z\in K_{d'}}\|z\|_H\) for every \(d'>0\).
Along time translates of \(f\) converging to a given \(g_n\in\Sigma_f\),
extract weak limits of the translates of \(q\) in local \(L^1_tH\),
weak-* limits of the translates of \(F\) in \(L^\infty_tH\), and weak
limits of the translates of \(\partial_2\operatorname{curl}F\) in \(L^2\)
on bounded space-time cylinders. Distributional convergence preserves
the decomposition and the Fourier support in \(|\xi_1|\le R\).
In the \(L^2_{\rm uloc}\) norm one may take the supremum over rational
translates of \([0,1]^2\). For finitely many such squares, the
time integral of the maximum of their squared \(L^2\) norms is convex
and continuous on \(L^2\) of the corresponding cylinder. Weak lower
semicontinuity followed by monotone convergence gives the bound in
\eqref{eq:attractor-local} for \(\partial_2\operatorname{curl}F_n\),
where \(F_n\) is the limit of the translates of \(F\).
The balls \(K_{d'}\) are convex, so weak lower semicontinuity of
\(q\mapsto\int_c^{c+1}\inf_{z\in K_{d'}}\|q(r)-z\|_H\,dr\)
gives the same approximation bound for every weak limit of translates of \(q\).
Thus, writing \(q_n\) for the limit of the translates of \(q\), we have
\(P_R^{\rm h}g_n=q_n+\partial_t F_n\). Since \(g_n,q_n\in L^1(I;H)\),
\(F_n\in W^{1,1}(I;H)\) and \(\|F_n(t)\|_H\le d\) for every \(t\in I\).

We estimate the pairing of \(g_n\) with \(v_n=u_n-u\), beginning with
the high horizontal frequencies. For \(A>0\), split the time integral over
\(\{\|g_n(r)\|_H\le A\}\) and its complement. The estimate
\(\|(1-P_R^{\rm h})v_n\|_H\le R^{-1}\|\partial_1v_n\|_H\)
and \eqref{eq:bound}--\eqref{eq:energy} give
\[
 \left|\int_a^{t_n} e^{2\alpha r}((1-P_R^{\rm h})g_n,v_n)_H\,dr\right|
 \le C_I A R^{-1}
   +C_I\int_{\{\|g_n\|_H>A\}\cap I}\|g_n(r)\|_H\,dr .
\]
Since \(|I\cap\{\|g_n\|_H>A\}|\le A^{-1}\|g_n\|_{L^1(I;H)}\),
\eqref{eq:ui} makes the last integral tend to zero uniformly in \(n\)
as \(A\to\infty\).
For the high vertical frequencies, fix \(\Lambda\ge1\) and let \(S_n\)
be the multiplier
\(\psi_{\rm v}(\xi_2/N_n)\), where \(\psi_{\rm v}\) is real and even, smooth,
equal to one on \([-1,1]\) and supported in \([-2,2]\), and set
\(N_n=\Lambda/\sqrt{\max(\varepsilon_n,\bar\varepsilon)}\) when the maximum is positive.
When \(\varepsilon_n=\bar\varepsilon=0\), take \(N_n=\infty\) and
\(S_n=1\). For the term paired with \(u_n\),
\(\|(1-S_n)u_n\|_H\le C N_n^{-1}\|\partial_2u_n\|_H\) whenever
\(N_n<\infty\) and \(\varepsilon_n>0\). For large \(n\) with \(\varepsilon_n>0\), the factor
\(N_n^{-1}/\sqrt{\varepsilon_n}\) is at most \(2/\Lambda\).
If \(\bar\varepsilon>0\), one likewise has
\(N_n^{-1}/\sqrt{\bar\varepsilon}\le 2/\Lambda\) for large \(n\).
If \(\bar\varepsilon=0\), \(S_n\) converges strongly to the identity
on \(H\), uniformly on the compact set \(u(I)\). Splitting the
time integral at the same threshold \(A\) gives
\[
 \left|\int_a^{t_n} e^{2\alpha r}((1-S_n)P_R^{\rm h}g_n,v_n)_H\,dr\right|
 \le C_I A/\Lambda+
 C_I\int_{I\cap\{\|g_n\|_H>A\}}\|g_n\|_H\,dr+o(1).
\]
Here \(o(1)\to0\) as \(n\to\infty\) for fixed \(A,R,\Lambda\).
For the finite-dimensional approximation of \(q_n\), let \(S_*\)
be the multiplier with symbol
\(\psi_{\rm v}(\sqrt{\bar\varepsilon}\,\xi_2/\Lambda)\).
Dominated convergence in Fourier space gives \(S_n\to S_*\) strongly
on \(H\), uniformly on each compact ball \(K_{d'}\) in \eqref{eq:spatial}.
Since \(K_{d'}\) lies in a finite-dimensional subspace, \eqref{eq:proj}
applies with \(V=\operatorname{span}(S_*K_{d'})\). The bound
\(\sup_n\int_I\inf_{z\in K_{d'}}\|q_n(r)-z\|_H\,dr\le\lceil b-a\rceil d'\)
then yields
\(\limsup_n|\int_a^{t_n} e^{2\alpha r}(S_n q_n,v_n)_H\,dr|\le C_I d'\).
Let \(d'\downarrow0\).

For the time-derivative term, set \(Z_n=S_nF_n\).
Uniform \(L^1\) bounds for the vertical convolution
kernels and Minkowski's inequality give
\(\|Z_n\|_{L^\infty H}
+M_1(\|\partial_2\operatorname{curl}Z_n\|_{L^2_{\rm uloc}}^2)^{1/2}\le Cd\).
For each of the triples \((v,\nu,h)=(u_n,\varepsilon_n,g_n)\) and
\((v,\nu,h)=(u,\bar\varepsilon,g)\), the Fourier support of \(Z_n\) gives
\[
 \|\partial_1Z_n\|_H\le CRd,\qquad
 \sqrt{\nu}\|\partial_2Z_n\|_H\le C\Lambda d
 \quad(\nu>0).
\]
Test the velocity and vorticity equations with \(Z_n\) and
\(\operatorname{curl}Z_n\), respectively. Integration by parts in time
gives the following identity, with the vertical diffusion term set to
zero when \(\nu=0\),
\begin{align*}
 &\int_a^{t_n} e^{2\alpha r}(\partial_r Z_n,v)_H\,dr
 = [e^{2\alpha r}(Z_n,v)_H]_a^{t_n}
 -\int_a^{t_n} e^{2\alpha r}(Z_n,h+\alpha v)_H\,dr\\
 &\quad+\int_a^{t_n} e^{2\alpha r}
 \bigl(\eta(\partial_1Z_n,\partial_1v)_H+
 (\sqrt\nu\,\partial_2Z_n,\sqrt\nu\,\partial_2v)_H\bigr)\,dr\\
 &\quad+\int_a^{t_n} e^{2\alpha r}
 \bigl((Z_n,v\cdot\nabla v)_{L^2}
 -(v\cdot\nabla\operatorname{curl}Z_n,\operatorname{curl}v)_{L^2}\bigr)\,dr .
\end{align*}
The endpoint, damping and forcing terms are bounded by \(C_I d\) since
\(\|Z_n\|_{L^\infty H}\le Cd\) and \(\|h\|_{L^1(I;H)}\le C_I\).
The diffusion terms are bounded by \(C_I(R+\Lambda)d\) by
\eqref{eq:energy} and the derivative estimates for \(Z_n\).
For the velocity transport term use \(\|Z_n\|_2\|v\|_\infty\|\nabla v\|_2\).
For the vorticity transport term, \eqref{eq:localmult} gives
\begin{align*}
 &\left|(v\cdot\nabla\operatorname{curl}Z_n,\operatorname{curl}v)_{L^2}\right|\\
 &\quad\le C\|\operatorname{curl}v\|_2
 \left(Rd\|v\|_\infty+
 (\|v\|_H+\|\partial_1\partial_2v\|_2)
       \|\partial_2\operatorname{curl}Z_n\|_{L^2_{\rm uloc}}\right).
\end{align*}
Cauchy--Schwarz in time and \eqref{eq:mixed-embedding} bound the
integrated transport terms by \(C_I(1+R)d\). For finite \(N_n\),
bounded Fourier support and time regularization justify using
\(Z_n\in W^{1,1}(I;H)\) in the weak equations. When \(S_n=1\), insert
the cutoff \(\psi_{\rm v}(\xi_2/N)\) in \(F_n\). Since
\(\varepsilon_n=\bar\varepsilon=0\), the horizontal diffusion and
transport bounds are uniform in \(N\),
and the cutoff converges strongly on \(\partial_tF_n\) in \(L^1(I;H)\).
Consequently,
\(\big|\int_a^{t_n} e^{2\alpha r}(\partial_rZ_n,v)_H\,dr\big|
\le C_I(1+R+\Lambda)d\) in both cases.
In the decomposition
\[
 g_n=(1-P_R^{\rm h})g_n+(1-S_n)P_R^{\rm h}g_n+S_nq_n+\partial_t Z_n ,
\]
let \(n\to\infty\), then \(d\downarrow0\), then \(R,\Lambda\to\infty\)
and finally \(A\to\infty\). The estimates for these four terms give
\(\int_a^{t_n} e^{2\alpha r}(g_n,u_n-u)_H\,dr\to0\).
Finally, weak convergence against
\({\bf1}_{[a,t]}e^{2\alpha r}u\in L^\infty(I;H)\) and \eqref{eq:ui}
on the interval between \(t_n\) and \(t\) give
\(\int_a^{t_n}e^{2\alpha r}(g_n,u)_H\,dr\to
\int_a^te^{2\alpha r}(g,u)_H\,dr\).
\end{proof}

\section{Dissipation bounds and uniform attraction}\label{sec:proofs}

We first estimate the vertical derivative of the scalar evolution in
\eqref{eq:pass}. The resulting bounds are used in
Theorems~\ref{th:mean} and \ref{th:rate}.
Fix \(g\in\Sigma_f\), \(0<\varepsilon\le1\), and a solution
\(u=U_{\varepsilon,g}(\cdot,s)u_{\rm in}\). For \(s\le r\le t\),
let \(S(t,r)\) denote the solution operator on \(L^2(\R^2)\) for
\begin{equation}\label{eq:pass}
 z_t+u\cdot\nabla z+\alpha z=\eta\partial_1^2z+\varepsilon\partial_2^2z .
\end{equation}
Write \(\omega=\operatorname{curl}u\). For \(s\le p\le t\), the
vorticity equation and Plancherel's identity give
\begin{equation}\label{eq:curlrep}
\begin{aligned}
 \omega(t)&=S(t,p)\omega(p)+\int_p^t S(t,r)\operatorname{curl}g(r)\,dr,\\
 D_\varepsilon(u)&=\varepsilon\|\partial_2u\|_2^2+
                         \varepsilon\|\partial_2\omega\|_2^2,\qquad
 \varepsilon\|\partial_2u\|_2^2\le\varepsilon\|u\|_H^2 .
\end{aligned}
\end{equation}
Here \(\nabla\cdot u=0\) gives
\(\|\nabla\partial_2u\|_2=\|\partial_2\omega\|_2\).
To justify \eqref{eq:curlrep} for fixed \(\varepsilon>0\), approximate \(u\)
by smooth divergence-free spatial mollifications. These converge to \(u\) in
\(L^2_{\rm loc}(dt;L^\infty_x)\), by \eqref{eq:mixed-embedding} and dominated convergence. The scalar \(L^2\) energy
estimate for the difference of two equations uses
\(\|(u-\widetilde u)z\|_{L^2_tL^2_x}
 \le\|u-\widetilde u\|_{L^2_tL^\infty_x}\|z\|_{L^\infty_tL^2_x}\)
in divergence form. Density of smooth data, followed by integration
against \(L^1_t L^2_x\) sources, gives \eqref{eq:curlrep} for the energy
solution.

\begin{lemma}[Vertical derivative estimates]\label{lem:scalar}
Let \(B\subset H\) be bounded, \(u_{\rm in}\in B\), and \(I=[b,b+1]\) with \(s\le b\).
For \(s\le r\le b+1\) and \(\phi\in L^2\), the norm
\(\|\sqrt\varepsilon\,\partial_2 S(\cdot,r)\phi\|_{L^2(I\cap[r,\infty);L^2)}\)
is bounded by \(C e^{-\alpha(b-r)_+}\|\phi\|_2\). If \(\partial_2\phi\in L^2\),
it is also bounded by
\begin{equation}\label{eq:prop}
 C_B\sqrt\varepsilon\,e^{(\kappa-\alpha)(b-r)_+}
       (\|\phi\|_2+\|\partial_2\phi\|_2),\qquad
       \kappa=c_{\alpha,\eta}K^2 .
\end{equation}
Estimate \eqref{eq:prop} also holds for every \(\kappa\) satisfying
\eqref{eq:mean-growth}.
\end{lemma}

\begin{proof}
For \(w(t)=e^{\alpha(t-r)}S(t,r)\phi\),
\begin{equation}\label{eq:scalarenergy}
 \|w(t)\|_2^2+2\int_r^t(\eta\|\partial_1w\|_2^2+
                 \varepsilon\|\partial_2w\|_2^2)\,d\tau=\|\phi\|_2^2 .
\end{equation}
Restrict the integral to \(I\cap[r,\infty)\) for the first bound.
Put \(w_i=\partial_iw\). The one-dimensional Sobolev inequality in
each coordinate and Fubini's theorem give
\[
 \int |h v z|\le 2\|h\|_2
      (\|v\|_2\|\partial_1v\|_2\|z\|_2\|\partial_2z\|_2)^{1/2}.
\]
With \(h=\partial_2u_1,\ v=w_2,\ z=w_1\), and
\(\partial_2u_2=-\partial_1u_1\), this gives
\begin{align*}
 \left|\int\partial_2u_1\,w_1w_2\right|
 &\le 2\|\nabla u\|_2(\|w_1\|_2\|w_2\|_2)^{1/2}\|\partial_1w_2\|_2,\\
 \left|\int\partial_2u_2\,w_2^2\right|
 &\le 2\|u_1\|_\infty\|w_2\|_2\|\partial_1w_2\|_2 .
\end{align*}
Differentiate the equation for \(w=e^{\alpha(t-r)}S(t,r)\phi\)
obtained from \eqref{eq:pass} in \(x_2\), test by \(w_2\) and use
Young's inequality to obtain
\begin{equation}\label{eq:vertgrad}
 \frac{d}{dt}\|w_2\|_2^2\le C_\eta(\|u\|_\infty^2+\|\nabla u\|_2^2)\|w_2\|_2^2+
                     C_\eta\|\nabla u\|_2^2\|w_1\|_2^2 .
\end{equation}
The unweighted form of \eqref{eq:energy} and \eqref{eq:bound} imply, for
\(s\le p\le t\),
\begin{equation}\label{eq:drift}
 \int_p^t(\|u\|_\infty^2+\|\nabla u\|_2^2)\,dr
   \le C_B+C_{\alpha,\eta}K^2(t-p).
\end{equation}
In fact, \eqref{eq:bound} gives
\[
 \|u(r)\|_H\le e^{-\alpha(r-s)}\sup_{v\in B}\|v\|_H+
                         K/(1-e^{-\alpha}).
\]
In the energy balance
\(\eta\int_p^t\|\partial_1u\|_H^2
 \le \|u(p)\|_H^2/2+\int_p^t\|g\|_H\|u\|_H\),
split the last integral into unit intervals. The exponentially
decaying term gives a geometric sum and the constant term contributes
at most \(C_\alpha K^2(1+t-p)\). Integrating \eqref{eq:mixed-embedding} proves \eqref{eq:drift}.
By \eqref{eq:bound} and \eqref{eq:scalarenergy},
\(\sup_{\tau\ge s}\|\nabla u(\tau)\|_2\le C_B\) and
\(\int_r^t\|w_1(\tau)\|_2^2\,d\tau\le(2\eta)^{-1}\|\phi\|_2^2\).
Gronwall's inequality in \eqref{eq:vertgrad} yields
\(\|w_2(t)\|_2\le C_B e^{\kappa(t-r)}
(\|\phi\|_2+\|\partial_2\phi\|_2)\).
This proves \eqref{eq:prop}. Regularization of the drift and data
preserves the preceding bounds, so weak lower semicontinuity gives
the same estimate for the energy solution.

\emph{Dependence on the forcing.}
Apply the kinetic energy balance to \((z,h)=(u,g)\) and the
enstrophy balance to \((z,h)=(\omega,\operatorname{curl}g)\).
Take \(a>A_0\) in the first case and \(a>A_\omega\) in the second.
For \(s\le p\le t\) we claim that
\begin{equation}\label{eq:impulse-energy}
 \int_p^t\big(\|z\|_2^2+\eta\|\partial_1z\|_2^2\big)\,dr
       \le C_{B,f,a}+C_\alpha a^2(t-p).
\end{equation}
By the definition of \(\mathfrak m_2\) preceding Theorem~\ref{th:rate},
one can choose \(N\in\mathbb N\) so that, for every time translate
\(g\) of \(f\), the corresponding \(h\) satisfies
\[
 \sup_{b\in\R}\sum_{i=0}^{N-1}
   \left(\int_{b+i}^{b+i+1}\|h(r)\|_2\,dr\right)^2\le Na^2 .
\]
Weak lower semicontinuity
on each interval \([b,b+N]\) extends the bound to all \(g\in\Sigma_f\). With
\(d_i=\int_{p+i}^{p+i+1}\|h\|_2\), the scalar norm inequality gives
\[
 \sup_{p+i\le r\le p+i+1}\|z(r)\|_2
 \le e^{-\alpha i}\|z(p)\|_2+d_i+
          \sum_{j<i,\,j\ge0}e^{-\alpha(i-j-1)}d_j .
\]
For \(p<t\), sum the squares of these suprema over
\(0\le i<\lceil t-p\rceil\). The sums in the next two estimates use
this index range. By Young's convolution inequality in
\(\ell^2\), their sum is at most \(C_\alpha(\|z(p)\|_2^2+\sum_i d_i^2)\).
In the energy balance the forcing work is bounded by
\(\int_p^t\|z\|_2\|h\|_2\,dr\le\sum_i d_i\sup_{[p+i,p+i+1]}\|z\|_2\).
Group the indices into blocks of \(N\) consecutive indices.
The sum of \(d_i^2\) is at most \(Na^2\) on each complete block and at most
\(NK^2\) on the final incomplete block, proving \eqref{eq:impulse-energy}.

In the proof of \eqref{eq:vertgrad}, Young's inequality bounds
\(\big|\int(\partial_2u_1)w_1w_2\big|\), for any \(\gamma>0\), by
\[
 \tfrac\eta4\|\partial_1 w_2\|_2^2+
 \gamma\|w_2\|_2^2+C_{\eta,\gamma}\|\nabla u\|_2^4\|w_1\|_2^2 .
\]
The last term has bounded integral by \eqref{eq:scalarenergy} and the
uniform \(H\) bound \eqref{eq:bound}. It remains to estimate
\(\int(\partial_1u_1)w_2^2\), since \(\partial_2u_2=-\partial_1u_1\).
In each of the next three estimates we absorb
\(\eta\|\partial_1w_2\|_2^2/4\) into the horizontal dissipation.

First, horizontal integration by parts gives the coefficient \(C_\eta\|u_1\|_\infty^2\).
Integration of \(\partial_1\partial_2 |u_1|^2\) over a quadrant yields
\[
 \|u_1\|_\infty^2\le2\big(\|u\|_2\|\partial_1\partial_2u\|_2+
                                \|\partial_1u\|_2\|\partial_2u\|_2\big).
\]
Here \(\|\partial_1\partial_2u\|_2\le\|\partial_1\omega\|_2\) and
\(\|\partial_2u\|_2\le\|\omega\|_2\). Cauchy--Schwarz and
\eqref{eq:impulse-energy} bound the uniform long-time upper mean of the
coefficient by \(C_{\alpha,\eta}A_0A_\omega\).

Second, the one-dimensional Sobolev inequalities give
\[
 \left|\int(\partial_1u_1) w_2^2\right|
 \le C(\|\partial_1u_1\|_2\|\partial_2\partial_1u_1\|_2)^{1/2}
                \|w_2\|_2^{3/2}\|\partial_1 w_2\|_2^{1/2}.
\]
Here we use the vertical Sobolev inequality for
\(\|\partial_1u_1(\cdot,x_2)\|_{L^2_{x_1}}\) and interpolate
\(L^4_{x_1}\) between \(L^2_{x_1}\) and \(H^1_{x_1}\) for \(w_2\).
Young's inequality gives the following coefficient of \(\|w_2\|_2^2\),
\[
 C_\eta(\|\partial_1u_1\|_2\|\partial_2\partial_1u_1\|_2)^{2/3}
 \le C_\eta
    \big(\min\{\|\partial_1u\|_2,\|\omega\|_2\}
             \|\partial_1\omega\|_2\big)^{2/3}.
\]
H\"older's inequality and \eqref{eq:impulse-energy} therefore bound
the uniform long-time upper mean by the second term of the minimum in
\eqref{eq:mean-growth}, multiplied by \(C_{\alpha,\eta}\).

Third, for \(H_0\ge2\), the Biot--Savart multiplier of \(u_1\) and
\(\int_\R y^2/(x^2+y^2)^2\,dy=\pi/(2|x|)\) give
\[
 \|P^{\rm h}_{H_0}\partial_1u_1\|_\infty\le C(\|\omega\|_2+
          \sqrt{\log H_0}\|\partial_1\omega\|_2),\qquad
 \|(1-P^{\rm h}_{H_0})u_1\|_\infty\le C H_0^{-1}\|\partial_1\omega\|_2.
\]
For the first inequality use Fourier Cauchy--Schwarz on
\(|\xi_1|\le1\) and on \(1<|\xi_1|\le H_0\) separately.
Apply horizontal integration by parts to the high frequencies only.
With \(H_0=\sqrt{4+A_\omega}\), \eqref{eq:impulse-energy} bounds the
upper mean of \(\|P^{\rm h}_{H_0}\partial_1u_1\|_\infty+
 C_\eta\|(1-P^{\rm h}_{H_0})u_1\|_\infty^2\) by
\(C_{\alpha,\eta}A_\omega\sqrt{\log(2+A_\omega)}\).

By \eqref{eq:impulse-energy}, all three bounds for the transport
coefficient are uniform in \(p\ge s\), \(g\in\Sigma_f\),
\(0<\varepsilon\le1\) and \(u_{\rm in}\in B\). For a \(\kappa\) as in
\eqref{eq:mean-growth}, choose \(\gamma\) small and \(a\) in each
application of \eqref{eq:impulse-energy} sufficiently close to the
corresponding limit. The integral of the resulting coefficient in the
inequality for \(\|w_2\|_2^2\) is then at most
\(C_{B,f,\kappa}+2\kappa(t-p)\), enlarging the constant on bounded
intervals. Gronwall's inequality yields \eqref{eq:prop} for every
\(\kappa\) satisfying \eqref{eq:mean-growth}.
\end{proof}

\begin{proof}[Proof of Theorem~\ref{th:mean}]
\emph{Finite-time convergence.}
On \(I=[s,b]\), \eqref{eq:weak-traces} gives
\((g(r),u_n(r)-u(r))_H\to0\) for almost every \(r\). By
\eqref{eq:bound} and dominated convergence,
\[
\begin{aligned}
 &\sup_{t\in I}\left|\int_s^t e^{2\alpha r}
       \big[(g_n,u_n)_H-(g,u)_H\big]\,dr\right|\\
 &\qquad\le C_I\|g_n-g\|_{L^1(I;H)}
          +\int_s^b e^{2\alpha r}|(g,u_n-u)_H|\,dr\longrightarrow0 .
\end{aligned}
\]
By \eqref{eq:weak-traces}, the triples
\[
 \big(e^{\alpha b}u_n(b),\
  \sqrt{2\eta}\,e^{\alpha r}\partial_1u_n,\
  \sqrt{2\varepsilon_n}\,e^{\alpha r}\partial_2u_n\big)
\]
converge weakly in \(H\times L^2(I;H)^2\) to
\((e^{\alpha b}u(b),\sqrt{2\eta}\,e^{\alpha r}\partial_1u,
\sqrt{2\bar\varepsilon}\,e^{\alpha r}\partial_2u)\).
By \eqref{eq:energy} at \(b\), the squared
norms are \(e^{2\alpha s}\|u_{\rm in}^n\|_H^2+
2\int_s^b e^{2\alpha r}(g_n,u_n)_H\,dr\) and converge to the squared
norm of the limit. The triples thus converge strongly, and the
squared \(H\)-norms of the weighted derivatives converge in \(L^1(I)\).
Applying \eqref{eq:energy} on \([s,t]\) now yields
\(\sup_{t\in I}|\|u_n(t)\|_H^2-\|u(t)\|_H^2|\to0\).
For every \(t_n\to t\), this and \eqref{eq:weak-traces} give
\(u_n(t_n)\to u(t)\) in \(H\), proving convergence in \(C(I;H)\).
The argument following \eqref{eq:proj} gives \eqref{eq:pressure-strong}.

\emph{Parts \textup{(i)} and \textup{(ii)}. Estimates on vertical frequency bands.}
We first express \eqref{eq:shell} in terms of time primitives on
a single frequency band. Condition \eqref{eq:shell} is equivalent to the existence, for every \(R,d>0\), of an integer \(J_0\) and decompositions for \(j\ge J_0\),
\begin{equation}\label{eq:corner}
 P_R^{\rm h}\Delta_j^{\rm v}\operatorname{curl}f=r_j+\partial_t G_j,\qquad
 M\bigl((\|r_j\|_2+\|G_j\|_{H^1}^2)_{j\ge J_0}\bigr)<d .
\end{equation}
Here \(r_j\in L^1_{\rm loc}(\R;L^2)\), \(G_j\in L^2_{\rm loc}(\R;H^1)\).
Applying \(P_R^{\rm h}\Delta_j^{\rm v}\) to \(r_j,G_j\) preserves
\eqref{eq:corner} and gives the Fourier support in \eqref{eq:localprimitive}.
For nonnegative kernels of uniformly bounded \(L^1\) norm, convolution
of each time function by its own kernel preserves the defining bound
in \(M\) up to the common norm, by Fubini's theorem on each interval of fixed length. In \eqref{eq:filtered} the
part with \(|\xi_1|>R\) contributes at most \(K(1+R^2)^{-1/2}\).
For \(P_R^{\rm h}H_j(f)\), insert the decomposition
\eqref{eq:corner}. Since
\(\|\Gamma'_{2^{-j}}\|_1=2^j\|\Gamma'\|_1\) and
\(2^j\|G_j\|_2\le\|G_j\|_{H^1}\), this term is bounded by
\(C(d+\sqrt d)\) by Cauchy--Schwarz in time. This proves \eqref{eq:shell}.

Conversely, let \(h_j=P_R^{\rm h}\Delta_j^{\rm v}\operatorname{curl}f\).
Write \(h_j^{\,b}=h_j\mathbf 1_{\{\|f\|_H\le A\}}\) and
\(h_j^{\,e}=h_j-h_j^{\,b}\).
Choose \(\psi\) with smooth compactly supported Fourier transform
and \(\widehat\psi(0)=1\). Put \(\psi_\tau(t)=\tau^{-1}\psi(t/\tau)\).
For \(M_0\ge1\) let \(\tau=(M_0 2^j)^{-1}\). Set
\begin{align*}
 r_j&=\psi_\tau*h_j+h_j^{\,e}-\psi_\tau*h_j^{\,e},\\
 G_j(t)&=\int_\R\psi_\tau(v)\int_{t-v}^{t}h_j^{\,b}(r)\,dr\,dv .
\end{align*}
Then \(h_j=r_j+\partial_tG_j\). The frequency support gives
\(\|G_j\|_{L^\infty H^1}\le C A(1+R+2^j)\tau\).
The terms \(h_j^{\,e}-\psi_\tau*h_j^{\,e}\) in \(r_j\) contribute at most
\(C M_1(\mathbf{1}_{\{\|f\|_H>A\}}\|f\|_H)\), tending to zero by
\eqref{eq:ui}. The convolution \(\psi_\tau*h_j\) is obtained from \(H_j(f)\) by
applying \(P_R^{\rm h}(1-\partial_1^2)^{1/2}\) and a time convolution with
multiplier \(\widehat\psi(2^{-j}\zeta/M_0)e^{(2^{-j}\zeta)^2}\).
Its kernel has \(L^1\) norm independent of \(j\), by dilation of a
fixed Schwartz function. Choose \(A\), then \(M_0\), and then \(J_0\)
using \eqref{eq:shell}. This proves \eqref{eq:corner}.

We first prove part \textup{(i)} for time translates of \(f\),
using \eqref{eq:corner}. Fix \(L\in\mathbb N\)
and \(b\ge s+L+1\). Write \(I=[b,b+1]\), \(J=[b-L-1,b+1]\).
Choose \(0<\delta<1<\Lambda\) and integers \(k,l\) such that
\[
 2^k\le\delta/\sqrt\varepsilon<2^{k+1},\qquad
 2^{l-1}<\Lambda/\sqrt\varepsilon\le2^l .
\]
Then \(l-k\le 2+\log_2(\Lambda/\delta)\), independently of
\(\varepsilon\). For \(\varepsilon\) small, \(k\ge J_0\).
Translate the decompositions in \eqref{eq:corner} by the same time
shift as \(g\) and set \(G=\sum_{k\le j<l}G_j\), \(q_\omega=\sum_{k\le j<l}r_j\)
for those translates. Since \(\partial_tG\in L^1(J;L^2)\), choose
\(p\in[b-L-1,b-L]\) with \(\|G(p)\|_2^2\le\int_J\|G\|_2^2\),
using its continuous \(L^2\) representative.
Use \eqref{eq:curlrep} on \([p,b+1]\).
The initial vorticity contributes \(C_Be^{-\alpha L}\) to
\(\|\sqrt\varepsilon\,\partial_2\omega\|_{L^2(I;L^2)}\).
By \eqref{eq:prop}, \(P_R^{\rm h}P_{2^k}^{\rm v}\operatorname{curl}g\) contributes
at most \(C_{B,L}(\sqrt\varepsilon+\delta)\).

For the frequencies \(|\xi_1|>R\), and separately for
\(|\xi_1|\le R,\ |\xi_2|>2^l\), split time at \(\|g(r)\|_H>A\).
On this set \eqref{eq:scalarenergy} bounds the contributions by
\(C\tau_L(A)\), where
\(\tau_L(A)=\sup_h\int_h^{h+L+2}\mathbf{1}_{\{\|f\|_H>A\}}\|f\|_H\to0\).
On the complementary set the two source pairings with their scalar
solutions \(z\) satisfy, respectively,
\[
 |((1-P_R^{\rm h})\operatorname{curl}g,z)|\le(A/R)\|\partial_1z\|_2,\qquad
 |(P_R^{\rm h}(1-P_{2^l}^{\rm v})\operatorname{curl}g,z)|
        \le (A/\Lambda)\sqrt\varepsilon\|\partial_2z\|_2 .
\]
Absorption in the scalar energy inequality gives contributions at most
\(C_L A/R\) and \(C_L A/\Lambda\). The middle bands contribute
\(C\int_J\|q_\omega\|_2\) from \(q_\omega\).
For the zero-initial solution \(z\) forced by \(\partial_tG\),
\(v=z-G\) has initial value \(-G(p)\) and source
\(-\alpha G-u\cdot\nabla G+\eta\partial_1^2G+\varepsilon\partial_2^2G\).
Testing by \(v\) on \([p,b+1]\), integrating by parts in the last two
terms, and using the following inequality with time norms on \([p,b+1]\),
\(\|u\cdot\nabla G\|_{L^1_tL^2_x}
 \le\|u\|_{L^2_tL^\infty_x}\|\nabla G\|_{L^2_tL^2_x}\) yields
\[
 \sup_{p\le t\le b+1}\|v(t)\|_2^2+
 \varepsilon\int_p^{b+1}\|\partial_2v\|_2^2
 \le C_{B,L}\left(\|G(p)\|_2^2+\int_J\|G\|_{H^1}^2\right).
\]
The last integral also bounds \(\varepsilon\int_I\|\partial_2G\|_2^2\).
Squaring the sum of the estimates, using \(\int_I D_\varepsilon\le C_B\)
from \eqref{eq:energy} and \(\min(1,y^2)\le y\) for \(y=\int_J\|q_\omega\|_2\),
we obtain
\begin{align}
 \int_I D_\varepsilon(u)
 &\le C_B e^{-2\alpha L}+C_{B,L}\bigl[
 \varepsilon+\delta^2+\tau_L(A)^2+A^2/R^2+A^2/\Lambda^2\bigr]\notag\\
 &\quad+C_{B,L}(1+l-k)\sum_{j=k}^{l-1}
                \int_J(\|r_j\|_2+\|G_j\|_{H^1}^2).\label{eq:cornerdef}
\end{align}
For part \textup{(ii)}, assume \eqref{eq:localprimitive} and retain
the frequency decomposition used in \eqref{eq:cornerdef}. On these bands,
\[
 \|\partial_1G_j\|_2\le R\|G_j\|_2,\qquad
 \sqrt\varepsilon\|\partial_2G_j\|_2\le 2\Lambda\|G_j\|_2 .
\]
In the test by \(z-G\), bound \(u_1\partial_1G\) by
\(\|u\|_\infty\|\partial_1G\|_2\) and apply \eqref{eq:localmult}
to \(u_2\partial_2G\). Cauchy--Schwarz in time and
\(\|\sum_{j=k}^{l-1}h_j\|^2\le(l-k)\sum_{j=k}^{l-1}\|h_j\|^2\)
give \eqref{eq:cornerdef} with
\(\|G_j\|_{H^1}^2\) replaced by
\(\|G_j\|_2^2+\|\partial_2G_j\|_{L^2_{\rm uloc}}^2\).
Only the coefficient of the sum over \(k\le j<l\) may depend on \(R,\Lambda\), both fixed
before \(d\) is chosen. Condition \eqref{eq:corner} implies
\eqref{eq:localprimitive} by spectral projection onto the stated band and the
inequality \(\|h\|_{L^2_{\rm uloc}}\le\|h\|_2\).

For \(M=M_1\), each integral over \(J\) in \eqref{eq:cornerdef}
is at most \((L+2)d\).
For \(M_\infty\) sum over consecutive unit intervals contained in
\([s+L+1,s+T]\). The enlarged intervals \(J\) have multiplicity
at most \(L+3\) and lie in \([s,s+T]\). Omitted intervals contribute
at most \(C_B(L+2)/T\) to the mean. In \eqref{eq:corner} the supremum
over \(j\ge J_0\) precedes the large-\(T\) limit, so the same bound
applies when \(k,l\) depend on \(\varepsilon\).
First choose \(L,A\), then \(R,\delta,\Lambda\), and finally \(d\)
and \(J_0\). With \(M=M_\infty\), divide the sum of
\eqref{eq:cornerdef} by \(T\) and let \((\varepsilon,T)\to(0,\infty)\)
to obtain \eqref{eq:mean} for translates. With \(M=M_1\), the same
bound holds on every unit interval starting after \(s+L+1\).
Covering an interval of length \(\ell\) by \(\lceil\ell\rceil\)
unit intervals gives \eqref{eq:late}.

Fix \(\varepsilon,s,u_{\rm in}\) and an integration interval. The weak
convergence in \eqref{eq:weak-traces} and lower semicontinuity bound the
dissipation for each \(g\in\Sigma_f\) by the lower limit along a
sequence of time translates of \(f\). This proves
\eqref{eq:mean} and \eqref{eq:late} on the hull.
For bounded complete trajectories, \eqref{eq:bound} with \(s\to-\infty\)
gives \(\sup_t\|u(t)\|_H\le K/(1-e^{-\alpha})\). Use
\eqref{eq:late} from time \(b-a\) and let \(a\to\infty\).
\emph{Part \textup{(iii)}. Decay of the forcing at large times.}
Take \(q_\omega,G\) from the decomposition
\(\operatorname{curl} f=q_\omega+\partial_tG\) in \eqref{eq:kinetic}.
By \eqref{eq:weak-traces} and lower semicontinuity of the dissipation
it suffices to work with the original force, varying
the initial and observation times. Let \(\varepsilon_n\downarrow0\) and
\(b_n-s_n\to\infty\), and fix \(L\). Set \(J_n=[b_n-L-1,b_n+1]\).
If \(b_n\) stays bounded, \(J_n\) lies in a compact interval \(J_*\).
There \(\|(1-P_N^{\rm v})\operatorname{curl}f\|_{L^1(J_*;L^2)}\to0\)
by dominated convergence. In \eqref{eq:curlrep} the lower frequencies
contribute at most \(C_{B,L}(1+N)\sqrt{\varepsilon_n}\) by
\eqref{eq:prop}. The initial term contributes \(C_Be^{-\alpha L}\).
On a subsequence with \(|b_n|\to\infty\), the kinetic energy bound gives
\[
 \sup_{r\in J_n}\|u_n(r)\|_2\longrightarrow0,\qquad
 \|u_n(r)\|_2\le e^{-\alpha(r-s_n)}\|u_{\rm in}^n\|_2+
              \int_{s_n}^r e^{-\alpha(r-h)}\|f(h)\|_2\,dh .
\]
In the forcing integral, the portion before \(r-m\) is bounded by
\(C K e^{-\alpha m}\). For each fixed integer \(m\), the last \(m\)
unit-interval integrals vanish as \(|b_n|\to\infty\) by \eqref{eq:kinetic}.
Cauchy--Schwarz in Fourier space with weight
\([(1+\xi_1^2)(1+\xi_2^2)]^{3/4}\), followed by interpolation, gives
\[
 \|u\|_\infty\le C\|u\|_2^{1/4}
      (\|u\|_H+\|\partial_1\partial_2u\|_2)^{3/4} .
\]
Hence \(\|u_n\|_{L^2(J_n;L^\infty)}\to0\) by the uniform energy bound.
Choose \(p_n\in[b_n-L-1,b_n-L]\) by averaging so that
\(\|G(p_n)\|_2^2\le\int_{J_n}\|G\|_2^2\). In the test by \(v=z-G\)
keep the horizontal and vertical diffusion terms separate. The squared
contribution of the source \(\partial_tG\) to the vertical dissipation
norm is bounded by \(C_L\) times
\[
 \|G(p_n)\|_2^2+\|G\|_{L^2(J_n;L^2)}^2
 +\|u_n\|_{L^2(J_n;L^\infty)}^2\|\nabla G\|_{L^2(J_n;L^2)}^2
 +\int_{J_n}(\eta\|\partial_1G\|_2^2+\varepsilon_n\|\partial_2G\|_2^2).
\]
For fixed \(L\), condition \eqref{eq:kinetic} gives
\(\int_{J_n}(\|q_\omega\|_2+\|G\|_2^2+\|\partial_1 G\|_2^2)\to0\)
and \(\sup_n\int_{J_n}\|\partial_2G\|_2^2<\infty\). The two terms
involving \(\partial_2G\) therefore vanish with
\(\|u_n\|_{L^2(J_n;L^\infty)}^2+\varepsilon_n\).
Sending \(L\to\infty\) proves \eqref{eq:late}. Summing over unit
intervals proves \eqref{eq:mean}, since \eqref{eq:energy} bounds the
contribution from the finite initial segment uniformly.
The \hyperlink{ex:kinetic}{oscillatory time primitive} and the
\hyperlink{ex:localprimitive}{spatially dispersed source} in
Section~\ref{sec:examples} establish the two separation assertions
in part \textup{(iii)}.

\emph{Part \textup{(iv)}. Recovery of the dissipation on a finite interval.}
Fix \(N\in\mathbb N\), \(0<\varepsilon\le1\), and \(s\in\R\).
Write \(u_x(t)=U_{\varepsilon,f}(s+t,s)x\) for \(0\le t\le N\).
Until \eqref{eq:finite-window-sup}, all time norms are taken on \([0,N]\).
For \(\|x\|_H\le R_f\), \eqref{eq:bound} and the unweighted form of
\eqref{eq:energy} give
\[
 \sup_{0\le t\le N}\|u_x(t)\|_H\le2R_f,\qquad
 \eta\int_0^N\|\partial_1\partial_2u_x\|_2^2\,dt
                  \le R_f^2/2+2NKR_f .
\]
Let \(v\) be smooth and solenoidal with \(v(0)=x\),
\(w=u_x-v\), and \(r=f(s+\cdot)-\mathcal N_\varepsilon v\).
Pair the velocity difference equation with \(w\). Since \(\nabla\cdot v=0\), \(((v\cdot\nabla)w,w)_{L^2}=0\).
Estimate \(((w\cdot\nabla)u_x,w)_{L^2}\) by \eqref{eq:anisotropic-difference}.
The coefficient of \(\|w\|_2^2\) has integral at most
\[
 C_\eta\int_0^N(\|\nabla u_x\|_2\|\partial_1\partial_2u_x\|_2)^{2/3}
 \le C_\eta(2R_f)^{2/3}N^{2/3}
       \left(\frac{R_f^2/2+2NKR_f}{\eta}\right)^{1/3}.
\]
Gronwall's inequality followed by integration of the difference
energy inequality yields
\begin{equation}\label{eq:force-distance}
 \|w\|_{L^\infty_tL^2}+\|\partial_1w\|_{L^2_tL^2}
      +\sqrt\varepsilon\|\partial_2w\|_{L^2_tL^2}
 \le e^{C_{\alpha,\eta}NR_f^2}\|r\|_{L^1_tL^2}.
\end{equation}
In the curl equation for \(\zeta=\operatorname{curl}w\), transport
by \(v\) again cancels. Write \(\omega=\operatorname{curl}u_x\).
Integration by parts in \(w\cdot\nabla\omega\) uses the products
\(w_1\omega,w_2\omega\). The one-dimensional Sobolev inequalities give
\begin{equation}\label{eq:direction-product}
 \|yz\|_2^2\le 4\|y\|_2\|\partial_1y\|_2\|z\|_2\|\partial_2z\|_2 .
\end{equation}
Apply \eqref{eq:direction-product} with \((y,z)=(w_1,\omega)\)
and \((y,z)=(\omega,w_2)\). Since \(\partial_2w_2=-\partial_1w_1\),
both estimates take the form
\[
 \|w_i\omega\|_{L^2_tL^2}^2
 \le 4\|w\|_{L^\infty_tL^2}\|\partial_1w\|_{L^2_tL^2}
       \|\omega\|_{L^\infty_tL^2}\|\partial_{3-i}\omega\|_{L^2_tL^2},
 \qquad i=1,2 .
\]
Testing by \(\zeta\) on initial subintervals of \([0,N]\), and absorbing
the directional derivatives by Young's inequality, bounds
\(\|\zeta\|_{L^\infty_tL^2}^2+\varepsilon\|\partial_2\zeta\|_{L^2_tL^2}^2\)
by \(C(\|\operatorname{curl}r\|_{L^1_tL^2}^2+
\eta^{-1}\|w_1\omega\|_{L^2_tL^2}^2+
\varepsilon^{-1}\|w_2\omega\|_{L^2_tL^2}^2)\).
By the energy bound for \(u_x\), both \(\|\partial_1\omega\|_{L^2_tL^2}\)
and \(\sqrt\varepsilon\|\partial_2\omega\|_{L^2_tL^2}\) are bounded by
\(C_{\alpha,\eta}\sqrt N R_f\). Since
\(\|\nabla\partial_2w\|_2=\|\partial_2\zeta\|_2\),
\eqref{eq:force-distance} gives
\begin{equation}\label{eq:full-residual}
 \sqrt{\varepsilon}\|\partial_2 w\|_{L^2_tH}
 \le C_{\alpha,\eta}\|\operatorname{curl}r\|_{L^1_tL^2}
       +e^{C_{\alpha,\eta}NR_f^2}\varepsilon^{-1/2}\|r\|_{L^1_tL^2}.
\end{equation}
Increasing the constant in the exponential absorbs the factors
polynomial in \(N,R_f\).

With the same residual \(r=f(s+\cdot)-\mathcal N_\varepsilon v\),
\begin{equation}\label{eq:finite-window-sup}
\begin{aligned}
 \sup_{\|x\|_H\le R_f}J_{\varepsilon,N}(u_x)
 =\sup_{v\in\mathcal P_N}\Big[&J_{\varepsilon,N}(v)
 -\frac{C_{\alpha,\eta}}{\sqrt N}\|\operatorname{curl}r\|_{L^1_tL^2}\\
 &-\frac{e^{C_{\alpha,\eta}NR_f^2}}{\sqrt{N\varepsilon}}\|r\|_{L^1_tL^2}
 \Big]_+ .
\end{aligned}
\end{equation}
Here \([a]_+=\max(a,0)\). Taking \(x=v(0)\) in
\eqref{eq:full-residual} bounds the right-hand side of
\eqref{eq:finite-window-sup} by its left-hand side. For the reverse inequality fix \(x\) and
\(\varepsilon>0\). The solution belongs to \(C_tH\cap L^2_tH^2\)
and the equation gives \(\partial_tu_x\in L^1_tL^2\). Let \(v_m=\Pi_m u_x\).
The product rule, \(H^2\subset L^\infty\) and \(H^1\subset L^4\) give
\(\|\mathbb P((y\cdot\nabla)z)\|_{H^1}\le C\|y\|_{H^2}\|z\|_{H^2}\).
Consequently \(v_m\to u_x\) in \(L^2_tH^2\) and
\[
 \mathcal N_\varepsilon v_m-f(s+\cdot)
 =(\Pi_m-1)f(s+\cdot)+\mathbb P((v_m\cdot\nabla)v_m)
                         -\Pi_m \mathbb P((u_x\cdot\nabla)u_x)\to0
            \quad\text{in }L^1_tH .
\]
For each fixed \(m\), \(v_m\in W^{1,1}(0,N;H^3)\). Time mollification
after reflection at the endpoints, followed by polynomial approximation
of the time derivative in \(C_tH^3\), gives polynomial approximants
in \(W^{1,1}_tH^3\). One may use Bernstein polynomials in \(t/N\),
approximate the coefficients and the initial value in the rational
Schwartz subspace defining \(\mathcal P_N\), and integrate. Multiplication by positive rationals tending to one from below
ensures \(\|v(0)\|_H\le R_f\). A diagonal sequence from \(\mathcal P_N\)
therefore converges in \(L^2_tH^2\) with residual tending to zero
in \(L^1_tH\). This proves \eqref{eq:finite-window-sup}.

\emph{Comparison with transport by the flow at zero vertical viscosity.}
Fix \(I=[s,s+N]\), \(N\in\mathbb N\), \(g\in\Sigma_f\) and
\(\|x\|_H\le R_f\). Put \(u_\gamma=U_{\gamma,g}(\cdot,s)x\),
\(w=u_0-u_\mu\), where \(0<\mu\le1\). Constants \(C_N\)
may depend on \(\alpha,\eta,K,N\). All time norms are taken on \(I\).
The energy bounds \eqref{eq:bound} and \eqref{eq:energy} give
\[
 \|u_0\|_{L^\infty_t H}+\|u_\mu\|_{L^\infty_t H}
 +\|\partial_1u_0\|_{L^2_t H}+\|\partial_1u_\mu\|_{L^2_t H}
 +\sqrt\mu\,\|\partial_2u_\mu\|_{L^2_t H}\le C_N .
\]
The difference equation has horizontal diffusion and source
\(-\mu\partial_2^2 u_\mu\), with \(L^1_tL^2\) norm at most \(C_N\sqrt\mu\).
Pairing with \(w\) and applying \eqref{eq:anisotropic-difference}
as in \eqref{eq:force-distance} gives
\[
 \|w\|_{L^\infty_tL^2}+\|\partial_1w\|_{L^2_tL^2}\le C_N\sqrt\mu .
\]
At the \(H^{-1}\) level the same velocity difference satisfies
\begin{equation}\label{eq:mesh-negative}
 \|w\|_{L^\infty_tH^{-1}}+\|\partial_1w\|_{L^2_tH^{-1}}\le C_N\mu .
\end{equation}
For \eqref{eq:mesh-negative}, test the velocity difference equation with \(Z=(1-\Delta)^{-1}w\).
With summation over \(i,j,k=1,2\), the transport pairing becomes
\begin{align*}
 &((u_0\cdot\nabla)w+(w\cdot\nabla)u_\mu,Z)
 =\int Z_i(\partial_i (u_\mu)_j)Z_j\\
 &\quad+\int\big[-(\partial_k Z_j)(\partial_k (u_0)_i)(\partial_i Z_j)
   +(\partial_k Z_i)(\partial_i (u_\mu)_j)(\partial_k Z_j)
   -(\partial_k Z_i)(\partial_k (u_\mu)_j)(\partial_i Z_j)\big] .
\end{align*}
Here integration by parts uses \(\nabla\cdot Z=\nabla\cdot u_0=0\).
The first integral is bounded by \(C\|\nabla u_\mu\|_2\|Z\|_{H^1}^2\).
In each of the other terms with coefficient \(A=\partial_k v_j\),
\(v=u_0\) or \(u_\mu\), either \(\|\partial_2 A\|_2\le
\|\partial_1\partial_2v\|_2\) (using \(\partial_2v_2=-\partial_1v_1\))
or \(A=\partial_2v_1\). In the latter case at least one derivative of
\(Z\) in the product is horizontal or is \(\partial_2Z_2=-\partial_1Z_1\).
Cauchy--Schwarz and \eqref{eq:direction-product}
therefore bound each term by
\(C(\|\nabla v\|_2\|\partial_1\partial_2v\|_2)^{1/2}
          \|Z\|_{H^1}^{3/2}\|\partial_1 Z\|_{H^1}^{1/2}\).
Since \(\|Z\|_{H^1}=\|w\|_{H^{-1}}\) and
\(\|\partial_2^2 u_\mu\|_{H^{-1}}\le\|\partial_2 u_\mu\|_2\),
Young's inequality and Gronwall's inequality yield \eqref{eq:mesh-negative}.

For the second component of the velocity difference we obtain
\begin{equation}\label{eq:mesh-component}
                 \|w_2\|_{L^\infty_tL^2}\le C_N\mu^{2/3}.
\end{equation}
For \(|\xi_1|\le M\), incompressibility gives
\(|\widehat w_2|\le|\xi_1||\widehat w|/|\xi|\) and hence
\(\|P_M^{\rm h}w_2\|_{L^\infty_tL^2}\le C_N(1+M)\mu\)
by \eqref{eq:mesh-negative}. For the complementary frequencies use
Duhamel's formula for \(w_2\). With
\((\operatorname{div}\mathsf T)_i=\partial_j \mathsf T_{ij}\), the transport tensor
is \(\mathsf T=w\otimes u_0+u_\mu\otimes w\).
For \(\xi\ne0\) write \(e=(-\xi_2,\xi_1)/|\xi|\). The second component
of \(\mathbb P\operatorname{div}\mathsf T\) has Fourier symbol
\(i\xi_1 e_i(\xi_j/|\xi|)\widehat{\mathsf T}_{ij}\).
The factor following \(i\xi_1\) is bounded on \(L^2\). Fourier
Cauchy--Schwarz and interpolation give
\[
 \|v\|_\infty^2\le C\|v\|_H
       (\|v\|_H^2+\|\partial_1v\|_H^2)^{1/2},\qquad
 \int_{\R^2}\frac{d\xi}{(1+|\xi|^2)(1+\xi_1^2)^{1/2}}=\pi^2 .
\]
Thus \(u_0,u_\mu\) are bounded in \(L^4_tL^\infty\) and
\(\|\mathsf T\|_{L^4_tL^2}\le C_N\sqrt\mu\). For \(T_0(t)=e^{-\alpha t}e^{\eta t\partial_1^2}\), Plancherel gives
\[
 \|\partial_1(1-P_M^{\rm h})T_0(t)\|_{L^2\to L^2}
       \le C_\eta t^{-1/2} e^{-\eta M^2t/2}.
\]
The right-hand side has \(L^{4/3}(\R_+)\) norm at most \(C_\eta M^{-1/2}\).
The second component of the viscosity source equals
\(\mu\partial_1\partial_2 (u_\mu)_1\), with \(L^1_tL^2\) norm
at most \(C_N\mu\). Since \(w_2(s)=0\), convolution in time gives
\[
 \|(1-P_M^{\rm h})w_2\|_{L^\infty_tL^2}
       \le C_N(M^{-1/2}\sqrt\mu+\mu).
\]
Choosing \(M=\mu^{-1/3}\) proves \eqref{eq:mesh-component}.

For the drift \(u_0\) let \(z_\gamma\) have the initial vorticity
\(\operatorname{curl}x\) and the same source as the zero-initial-data scalar
\(\vartheta_\gamma\) of \eqref{eq:passive-defect}. Thus, for \(0<\gamma\le1\),
\[
 L_\gamma z_\gamma=\operatorname{curl}g,\qquad z_\gamma(s)=
 \operatorname{curl}x,\qquad
 L_\gamma=\partial_t+u_0\cdot\nabla+\alpha-\eta\partial_1^2-\gamma\partial_2^2 .
\]
Put \(\omega=\operatorname{curl}u_\mu\) and
\(\zeta=z_\mu-\omega\). Then \(L_\mu\zeta=-w\cdot\nabla\omega\)
and \(\zeta(s)=0\). The vorticity and passive scalar energy inequalities give
\(\|\zeta\|_{L^\infty_tL^2}+\|\partial_1\zeta\|_{L^2_tL^2}\le C_N\).
By the mixed Sobolev inequality \eqref{eq:direction-product},
\[
 \int_I\!\!\int |w_i\,\partial_i\omega\,\zeta|
 \le 2\|\partial_i\omega\|_{L^2_tL^2}
    \big(\|w_i\|_{L^\infty_tL^2}\|\partial_2w_i\|_{L^2_tL^2}
         \|\zeta\|_{L^\infty_tL^2}\|\partial_1\zeta\|_{L^2_tL^2}\big)^{1/2}.
\]
For \(i=1\) this is \(O_N(\mu^{1/4})\). For \(i=2\),
\(\|\partial_2\omega\|_{L^2_tL^2}\le C_N\mu^{-1/2}\),
\(\|w_2\|_{L^\infty_tL^2}\le C_N\mu^{2/3}\) by
\eqref{eq:mesh-component}, and
\(\|\partial_2w_2\|_{L^2_tL^2}=\|\partial_1w_1\|_{L^2_tL^2}\le C_N\sqrt\mu\).
The resulting bound is \(O_N(\mu^{1/12})\). Testing by \(\zeta\) now gives
\begin{equation}\label{eq:frozen-error}
 \|\sqrt\mu\,\partial_2(z_\mu-\operatorname{curl}u_\mu)\|_{L^2(I\times\R^2)}
                  \le C_N\mu^{1/24}.
\end{equation}

\emph{Interpolation between two sampled viscosities.}
Fix \(\nu>0\) and use
\(\mathcal H=L^2(I\times\R^2)\) for the subsequent operator norms and
inner products. For \(h\in\mathcal H\) solve
\(L_\nu Z=-\sqrt\nu\,\partial_2 h,\ Z(s)=0\), and set
\(K_\nu h=\sqrt\nu\,\partial_2Z\). This scalar energy solution is
obtained by the construction for \eqref{eq:pass}, approximating \(h\)
in \(\mathcal H\). Pairing with \(Z\) gives
\[
 \operatorname{Re}(h,K_\nu h)-\|K_\nu h\|^2
 =\tfrac12\|Z(s+N)\|_2^2+\alpha\|Z\|^2+\eta\|\partial_1Z\|^2\ge0 .
\]
Hence \(\mathcal C_\nu=1-2K_\nu\) is a contraction on \(\mathcal H\). Write
\(Y_\gamma=\sqrt\gamma\,\partial_2z_\gamma\). For \(r=\gamma/\nu\),
the equation for \(z_\gamma-z_\nu\) has zero initial value and
right-hand side \((\gamma-\nu)\partial_2^2z_\gamma\) under \(L_\nu\).
It follows that
\[
 [1+(r-1)K_\nu]Y_\gamma=\sqrt r\,Y_\nu,\qquad
 Y_\gamma=\sqrt{1-\theta^2}(1-\theta\mathcal C_\nu)^{-1}Y_\nu,\quad
 \theta=(r-1)/(r+1).
\]
The same identities hold for any common scalar source and common
initial value, since both cancel in the difference equation.
Assume \(Y_\nu\ne0\). Set
\[
 m=\frac{\operatorname{Re}(Y_\nu,\mathcal C_\nu^*Y_\nu)}{\|Y_\nu\|^2},
 \qquad
 \sigma=\frac{\|Y_\nu\|^2-\|\mathcal C_\nu^*Y_\nu\|^2}{2\|Y_\nu\|^2}.
\]
Then \(0\le\sigma\le1/2\) and \(m^2\le1-2\sigma\).
Pairing \((1-\theta\mathcal C_\nu)Y_\gamma\) with \(Y_\nu\) gives
\begin{equation}\label{eq:scalar-scale-bound}
\begin{aligned}
 \|Y_\nu\|^2
 &\le \frac{1+(1-2\sigma)\theta^2-2\theta m}{1-\theta^2}\|Y_\gamma\|^2\\
 &=\big[\sigma+(1-\sigma)\cosh(\log r)-m\sinh(\log r)\big]\|Y_\gamma\|^2\\
 &\le \big[\cosh(\log r)-m\sinh(\log r)\big]\|Y_\gamma\|^2 .
\end{aligned}
\end{equation}
For \(0<\mu_-<\nu<\mu_+\) set \(\ell_-=\log(\nu/\mu_-)\) and
\(\ell_+=\log(\mu_+/\nu)\). The smaller of
\(\cosh\ell_-+m\sinh\ell_-\) and \(\cosh\ell_+-m\sinh\ell_+\) is at most
their weighted average with weights \(\sinh\ell_+,\sinh\ell_-\), respectively.
Thus
\[
 \|Y_\nu\|^2\le
 \frac{\sinh(\ell_-+\ell_+)}{\sinh\ell_-+\sinh\ell_+}
           \max_{\gamma=\mu_-,\mu_+}\|Y_\gamma\|^2
 =\frac{\cosh((\ell_-+\ell_+)/2)}{\cosh((\ell_--\ell_+)/2)}
           \max_{\gamma=\mu_-,\mu_+}\|Y_\gamma\|^2 .
\]
The inequality holds also if \(Y_\nu=0\), or at either endpoint by
continuity of the coefficient. Fix \(Q\ge1\) and assume \(\mu_+/\mu_-\le Q\). Apply
\eqref{eq:frozen-error} at \(\nu,\mu_-,\mu_+\) and use
\(\nu\|\partial_2u_\nu\|_2^2\le C\nu\) for the kinetic contribution.
In the notation of \eqref{eq:trial-observable} this yields
\begin{equation}\label{eq:mesh-comparison}
 J_{\nu,N}(u_\nu(s+\cdot))^2\le
 \frac{\cosh((\ell_-+\ell_+)/2)}{\cosh((\ell_--\ell_+)/2)}
    \max_{\gamma=\mu_-,\mu_+} J_{\gamma,N}(u_\gamma(s+\cdot))^2
       + C_{N,Q}\mu_+^{1/24}.
\end{equation}
The coefficient of the maximum is independent of the interval length.

\emph{Passage from aligned intervals to the joint limit.}
If \eqref{eq:mean} holds, for every \(d>0\) it bounds \(J_{\mu_j,N}\)
by \(d\) for every sufficiently large dyadic \(N\) and all sufficiently large
\(j\). Identity \eqref{eq:finite-window-sup} then gives \eqref{eq:force-characterization}.
Conversely, \eqref{eq:force-characterization} and \eqref{eq:finite-window-sup}
give \(J_{\mu_j,N}\le d\) on every
aligned interval \([lN,(l+1)N]\) for \(g=f\) and \(\|x\|_H\le R_f\).
Given \(\delta>0\), for all sufficiently large \(j\) we have
\(\mu_j/\mu_{j+1}\le q_*+\delta\).
For every \(\mu_{j+1}\le\nu\le\mu_j\), \eqref{eq:mesh-comparison} bounds
the mean on an aligned interval by
\(d^2\cosh(\tfrac12\log(q_*+\delta))+o(1)\) as \(\nu\downarrow0\),
uniformly in the block and the initial value, for fixed \(N\).

For a bounded initial set \(B\), \eqref{eq:bound} puts each trajectory
inside the ball of radius \(R_f\) at all times after \(s+n_B\) for some
\(n_B\) independent of \(s,\nu\). Indeed the force convolution is bounded
by \(K/(1-e^{-\alpha})\). On \([s,s+T]\) sum the estimates on the
complete aligned blocks after \(s+n_B\). By \eqref{eq:energy} the
omitted intervals have total dissipation at most \(C_{B,f}(n_B+2N+1)\).
After division by \(T\), the joint upper limit for \(f\) and its
translates is at most \(d^2\cosh(\tfrac12\log(q_*+\delta))\). Letting \(d\downarrow0\)
gives \eqref{eq:mean}. For \eqref{eq:sampling-defect} take any
\(d^2>\mathfrak D_E(f)\). The sampled joint upper limit gives the same
block bound for a sufficiently large \(N\). Taking \(B\) to be the ball
of radius \(R_f\), then \(d^2\downarrow\mathfrak D_E(f)\) and
\(\delta\downarrow0\), gives the upper inequality. Restriction to \(E\)
gives the lower inequality.

To justify passage from translates to the full weak hull with only
\(K<\infty\), fix a viscosity \(\nu>0\), \(I=[0,T]\), an initial value
\(x\in B\), a force \(g\in\Sigma_f\) and a starting time \(s\). Choose translates
\(g_i\) of \(f\) approximating \(g(s+\cdot)\) against the first \(i\)
elements of a countable dense set in \(C(I;L^2)\), with error at most
\(1/i\). The pairings are weakly continuous on \(L^1(I;H)\). Uniform
\(L^1(I;H)\) bounds give convergence against every test in \(C(I;L^2)\),
including tests nonzero at the initial time. The solutions \(u_i\)
from \(x\) are bounded in \(L^\infty_tH\cap L^2_tH^2\) and \(W^{1,1}_t L^2\)
by \eqref{eq:energy}, \eqref{eq:projected} and \(H^2\subset L^\infty\).
The time translation estimate
\[
 \int_0^{T-\tau}\|u_i(t+\tau)-u_i(t)\|_2^2\,dt
 \le 2\tau\|u_i\|_{L^\infty_tL^2}\|\partial_tu_i\|_{L^1_tL^2}
\]
and local Rellich compactness give strong \(L^2_tL^2_{\rm loc}\) convergence
on a subsequence. The quadratic term converges in the weak formulation.
The limit has an \(L^2\) trace at zero by the equation, and the initial
term identifies that trace with \(x\). Uniqueness and weak lower
semicontinuity of the \(L^2_tH\) norm of \(\partial_2u_i\) bound the
dissipation for \(g\) by the supremum for translates, at the same
\(\nu,T\). The lower semicontinuity argument extends \eqref{eq:mean}
and \eqref{eq:sampling-defect} to \(\Sigma_f\).
Section~\ref{sec:examples} proves optimality for bounded ratios and
gives the counterexample for unbounded ratios.

\emph{Recovery of the upper limit from the passive scalar.}
Fix \(N\in\mathbb N\). For \(u_\varepsilon=U_{\varepsilon,g}(\cdot,s)x\)
and the scalar \(\vartheta_\varepsilon\) in \eqref{eq:passive-defect}, set
\[
\begin{aligned}
 A_N&=\limsup_{\substack{\varepsilon\downarrow0\\ \varepsilon\in E}}
 \ \sup_{g,s,x}\left(\frac1N\int_s^{s+N}D_\varepsilon(u_\varepsilon(r))\,dr\right)^{1/2},\\
 B_N&=\limsup_{\substack{\varepsilon\downarrow0\\ \varepsilon\in E}}
 \ \sup_{g,s,x}\left(\frac{\varepsilon}{N}\int_s^{s+N}
             \|\partial_2\vartheta_\varepsilon(r)\|_2^2\,dr\right)^{1/2},
\end{aligned}
\]
where \(g\in\Sigma_f\), \(s\in\R\), and \(\|x\|_H\le R_f\).
By the homogeneous scalar energy inequality,
the difference \(z_\varepsilon-\vartheta_\varepsilon\) satisfies
\[
 \left(\frac{\varepsilon}{N}\int_s^{s+N}
 \|\partial_2(z_\varepsilon-\vartheta_\varepsilon)\|_2^2\,dt\right)^{1/2}
 \le \frac{\|\operatorname{curl}x\|_2}{\sqrt{2N}} .
\]
Together with \eqref{eq:frozen-error} and the kinetic estimate
in \eqref{eq:curlrep}, this gives
\[
                     |A_N-B_N|\le R_f/\sqrt{2N}.
\]
Let \(B_\infty\) be the square root of the right-hand side of
\eqref{eq:passive-defect}. By the definition of the joint upper limit,
\(\limsup_{N\to\infty} A_N\le\sqrt{\mathfrak D_E(f)}\) and
\(\limsup_{N\to\infty} B_N\le B_\infty\).
For the reverse bounds, partition the observation interval into blocks
of length \(N\), starting after both \(u_\varepsilon\) and \(u_0\)
have entered the absorbing ball of radius \(R_f\).
At the left endpoint of each interval,
\(\|u_0\|_H,\|u_\varepsilon\|_H\le R_f\), and
\(\|\vartheta_\varepsilon\|_2\le K/(1-e^{-\alpha})\) by scalar damping.
Replacing the scalar trace there by zero changes the square root of
its mean vertical dissipation by at most \(R_f/\sqrt{2N}\).
For fixed \(N\) the initial and final
pieces contribute \(O_N(T^{-1})\) to the squared means by the energy
inequalities. Summing the block estimates gives
\(\sqrt{\mathfrak D_E(f)}\le A_N\) and \(B_\infty\le B_N+R_f/\sqrt{2N}\).
It follows that \(A_N\to\sqrt{\mathfrak D_E(f)}\) and \(B_N\to B_\infty\).
Since \(|A_N-B_N|\le R_f/\sqrt{2N}\), this proves \eqref{eq:passive-defect}.

\emph{Part \textup{(v)}. Dilation of the viscosity set.}
For \(N\in\mathbb N\) and \(v>0\) define the finite-time upper mean
\[
 d_{E,f,N}(v)=
 \limsup_{\substack{\delta\downarrow0\\\delta\in E}}
 \ \sup_{\substack{g\in\Sigma_f,\ s\in\R\\\|x\|_H\le R_f}}
 \frac1N\int_s^{s+N} D_{v\delta}(U_{v\delta,g}(r,s)x)\,dr .
\]
The block argument for \eqref{eq:passive-defect} gives
\[
 d_{E,f,N}(v)\ge d_{E,f}(v),\qquad
                     \lim_{N\to\infty} d_{E,f,N}(v)=d_{E,f}(v).
\]
For fixed \(v,w>0\) the coefficient in \eqref{eq:scalar-scale-bound}
is at most \(e^{|\log(w/v)|}\). By \eqref{eq:frozen-error} its
finite-interval comparison passes to \(d_{E,f,N}\) and, as \(N\to\infty\), gives
\begin{equation}\label{eq:scale-two-point}
 d_{E,f}(v)\le e^{|\log(w/v)|}d_{E,f}(w).
\end{equation}
Applying \eqref{eq:scale-two-point} in both directions shows that
\(d_{E,f}\) is either identically zero or strictly positive. If
\(d_{E,f}>0\), then
\(|\log d_{E,f}(v)-\log d_{E,f}(w)|\le|\log v-\log w|\). To prove
\eqref{eq:phase-recovery}, choose intervals of integer lengths \(N_n\to\infty\)
and viscosities \(\nu_n\downarrow0\) on which the nonlinear means tend
to \(\mathfrak D_{(0,1]}(f)\). At each fixed \(N_n\) one may choose
\(\nu_n\) arbitrarily small in the definition of
\(d_{(0,1],f,N_n}(1)\), since
\(d_{(0,1],f,N_n}(1)\to\mathfrak D_{(0,1]}(f)\). In particular, one can
arrange that the error in \eqref{eq:frozen-error}
tends to zero uniformly for viscosity ratios in
\([1/(q_*+1),q_*+1]\). Choose \(j_n\) with
\(\mu_{j_n+1}\le\nu_n\le\mu_{j_n}\). Along a subsequence
\(\nu_n/\mu_{j_n+1}\to v\in[1,q_*]\).
The factor in \eqref{eq:scalar-scale-bound} at \(v\mu_{j_n+1}/\nu_n\)
tends to one. Comparison on the same intervals yields
\(\mathfrak D_{(0,1]}(f)\le d_{E,f}(v)\). Restriction of the viscosity set gives the reverse inequality.

Each set in \(\mathcal L_E\) contains zero. Distance functions to closed
sets containing zero are \(1\)-Lipschitz and bounded on compact intervals.
By Arzel\`a--Ascoli each sequence has a locally uniformly convergent
subsequence. Nearest points on bounded intervals show that the limiting
function is the distance to its zero set. A diagonal choice of the base
points in \(E\) shows that \(\mathcal L_E\) is compact in this topology.

\emph{The contribution of damping and horizontal diffusion.}
Let \(L_\gamma z_\gamma=G\) on \(I=[s,s+N]\) with
\(z_\gamma(s)=0\), \(G\in L^1(I;L^2)\). With
\(Y_\gamma=\sqrt\gamma\,\partial_2z_\gamma\) as above, solve
\[
 L_\nu^* W=-\sqrt\nu\,\partial_2Y_\nu,\qquad W(s+N)=0,\qquad
 L_\nu^*=-\partial_t-u_0\cdot\nabla+\alpha-\eta\partial_1^2-\nu\partial_2^2 .
\]
Time reversal gives the same energy estimates as for \(L_\nu\).
Testing against \(Z\) in the definition of \(K_\nu\), against \(z_\nu\)
and against \(W\), respectively, yields
\[
\begin{aligned}
 K_\nu^*Y_\nu&=\sqrt\nu\,\partial_2W,\qquad
 \|Y_\nu\|^2=\int_I(G,W)_{L^2}\,dt,\\
 \|Y_\nu\|^2-\|\mathcal C_\nu^*Y_\nu\|^2
 &=4\big(\operatorname{Re}(Y_\nu,K_\nu^*Y_\nu)-\|K_\nu^*Y_\nu\|^2\big)\\
 &=4\big(\tfrac12\|W(s)\|_2^2+\alpha\|W\|^2+\eta\|\partial_1W\|^2\big).
\end{aligned}
\]
These tests follow by approximation in \(L^1_tL^2_x\) for \(G\) and
in \(L^2_tL^2_x\) for the divergence data, using the scalar energy
inequality. Fourier Cauchy--Schwarz in the pairing with \(G\) gives,
whenever the weighted norm is finite and \(Y_\nu\ne0\),
\begin{equation}\label{eq:weighted-scale}
 2\alpha\|Y_\nu\|^2\le
 \sigma\int_I\|(1-(\eta/\alpha)\partial_1^2)^{-1/2}G\|_2^2\,dt .
\end{equation}

\emph{Passage to the dilation profiles.}
Write \(d=d_{E,f}>0\), fix \(v>0\) and take \(I_n=[s_n,s_n+n]\).
By \(d_{E,f,n}(v)\to d(v)\), we may choose \(s_n,g_n,x_n\) as in
the definition of \(d_{E,f,n}\) and arbitrarily small \(\delta_n\in E\)
such that, with \(\nu_n=v\delta_n\),
\[
 J_{\nu_n,n}\big(U_{\nu_n,g_n}(s_n+\cdot,s_n)x_n\big)^2\longrightarrow d(v).
\]
Use the full drift \(U_{0,g_n}(\cdot,s_n)x_n\), zero scalar initial value
and source \(G_n=(1-P_n^{\rm v})\operatorname{curl}g_n\).
Denote the resulting scalar output by \(Y_{\gamma,n}\).
On \(I_n\), \eqref{eq:prop} holds for this drift with scalar diffusivity
\(\gamma\), since its proof uses only \eqref{eq:drift} and the \(H\)
bound on the drift. The omitted source has
\(\|P_n^{\rm v}\operatorname{curl}g_n\|_{L^1_tL^2_x}\le nK\) and
vertical derivative bounded in the same norm by \(n^2K\).
Duhamel's formula and \eqref{eq:prop} on the \(n\) unit intervals
therefore bound its contribution to \(\|Y_{\gamma,n}\|\) by
\(C_n\sqrt\gamma\). By \eqref{eq:frozen-error}, \eqref{eq:curlrep}
and the homogeneous scalar energy estimate,
\begin{equation}\label{eq:block-transfer}
 \left|J_{\gamma,n}\big(U_{\gamma,g_n}(s_n+\cdot,s_n)x_n\big)
           -\frac{\|Y_{\gamma,n}\|}{\sqrt n}\right|
 \le \frac{R_f}{\sqrt{2n}}+C_n\gamma^{1/24}.
\end{equation}
Choose \(\delta_n\) above so small that \(e^n\nu_n\le1\) and
\(C_n(e^n\nu_n)^{1/24}\le1/n\). The error thus tends to zero
uniformly for \(|\log(\gamma/\nu_n)|\le n\).

Pass to a subsequence with
\(\overline{\log(E/\delta_n)}\to A\in\mathcal L_E\) and
\((m_n,\sigma_n)\to(m,\sigma)\) in \eqref{eq:scalar-scale-bound}
at \(\nu_n\). We have \(m^2\le1-2\sigma\).
Under \eqref{eq:tail-budget}, for fixed \(R\) and \(n\ge R\),
\[
\begin{aligned}
 &\frac1n\int_{I_n}\|(1-(\eta/\alpha)\partial_1^2)^{-1/2}G_n\|_2^2\,dt\\
 &\quad\le\sup_{b\in\R}\frac1n\int_b^{b+n}
 \|(1-(\eta/\alpha)\partial_1^2)^{-1/2}
          (1-P_R^{\rm v})\operatorname{curl}f\|_2^2\,dt .
\end{aligned}
\]
Indeed the integrated squared norm is convex and lower semicontinuous
on \(L^1(I_n;H)\) as a functional of the force, by Fatou's lemma.
Taking the upper limit in \(n\) and then letting \(R\to\infty\)
bounds the upper limit on the left by \(M^2\). Dividing
\eqref{eq:weighted-scale} by \(n\) gives
\[
 2\alpha d(v)\le\sigma M^2,\qquad
 c\,d(v)\le\sigma\le\tfrac12,\qquad c=2\alpha/M^2 .
\]
In the absence of \eqref{eq:tail-budget} set \(c=0\), so that
\(c\,d(v)\le\sigma\) still holds.

For \(t\in A\), choose \(\delta'_n\in E\) with
\(\log(\delta'_n/\delta_n)\to t\). In \eqref{eq:scalar-scale-bound}
take \(\gamma=\lambda\delta'_n\) and use \eqref{eq:block-transfer}.
Since the upper limit at \(\gamma\) is at most \(d(\lambda)\), with
\(r=\log(e^t\lambda/v)\) we obtain
\begin{equation}\label{eq:contact-limit}
\begin{aligned}
 d(v)&\le [\sigma+(1-\sigma)\cosh r-m\sinh r]\,d(\lambda)\\
     &\le [c\,d(v)+(1-c\,d(v))\cosh r-m\sinh r]\,d(\lambda).
\end{aligned}
\end{equation}
Put \(p=d/(1-cd)\) and \(\widetilde m=m/(1-c\,d(v))\).
Then \(p\) is bounded, \(|\widetilde m|\le1\), and
\[
 p(v)\le(\cosh r-\widetilde m\sinh r)\,p(\lambda).
\]
Taking \(t=0\) and letting \(r\to\pm\infty\) excludes
\(\widetilde m=\pm1\). Hence \eqref{eq:grid-contact} holds with
\(a=(1+\widetilde m)v/(2p(v))\), \(b=(1-\widetilde m)/(2vp(v))\).
When \(c>0\) we also have \(p\le1/c\). For \(c=0\) this proves
\eqref{eq:grid-contact} for \(d\) itself.
For uniform limits of profiles, \eqref{eq:scale-two-point} gives positivity
everywhere for a nonzero limit. For fixed
\(v\), take subsequential limits of the centered sets and of the slopes
in \eqref{eq:contact-limit} with \(c=0\).
Every point \(h\) of the limiting set is a limit of points \(h_n\)
in the approximating sets. Passing to the limit in the lower bound for
\(p(\lambda)\) at \(h_n\) gives the same bound at \(h\). Boundedness
again gives \(-1<m<1\) by taking \(h=0\) and letting \(\lambda\)
tend to zero or infinity.

Since \(0\in A\), the affine functions \(a+bx\) in
\eqref{eq:grid-contact} majorize \(x\mapsto\sqrt{x}/p(\sqrt{x})\).
For each \(v>0\) the pair \(a,b\) given by \eqref{eq:grid-contact}
yields equality at \(x=v^2\). Hence \(\sqrt{x}/p(\sqrt{x})\) is the
infimum of these affine majorants and is concave. The converse construction and the assertions for individual
grids are proved in Section~\ref{sec:examples}.

\emph{Part \textup{(vi)}. Viscosity averages with common initial data.}
For fixed \(g,s,x,T\), finite-time convergence in
Theorem~\ref{th:mean} gives continuity of
\(\nu\mapsto\int_s^{s+T}D_\nu(U_{\nu,g}(r,s)x)\,dr\) on \((0,1]\).
The integrand defining \(\mathfrak A_{E,\rho}(f)\) is therefore measurable
in the logarithmic viscosity variable for all sufficiently large \(j\).
The upper bound in \eqref{eq:averaged-sampling} follows from the
definition of \(D=\mathfrak D_{(0,1]}(f)\), since
\(\sup_{|t|\le L}\mu_je^t\to0\). The lower bound is immediate if
\(D=0\). Suppose \(D>0\) and use the intervals in
\eqref{eq:block-transfer} with the full viscosity set \((0,1]\)
and \(v=1\), so that \(\|Y_{\nu_n,n}\|^2/n\to D\).
For every fixed \(r\in\R\), comparison at \(\gamma=e^r\nu_n\)
in \eqref{eq:contact-limit} gives
\[
 1\le \beta+(1-\beta)\cosh r-m\sinh r,\qquad \beta=cD .
\]
The right-hand side has a minimum at \(r=0\), hence \(m=0\).
It follows from \eqref{eq:scalar-scale-bound} and
\eqref{eq:block-transfer} that for each fixed \(R>0\), uniformly in
\(|r|\le R\),
\begin{equation}\label{eq:maximal-block}
 J_{e^r\nu_n,n}\big(U_{e^r\nu_n,g_n}(s_n+\cdot,s_n)x_n\big)^2
 \ge \frac{D}{\beta+(1-\beta)\cosh r}-o(1).
\end{equation}
Here we used \(\sigma\ge\beta\) and \(\cosh r\ge1\).

The function \(F_{\rho,\beta}\) is continuous, positive and tends to
zero at both infinities. Thus \(c_{E,\rho}(\beta)>0\) for bounded
logarithmic gaps, and \(c_{E,\rho}(\beta)=0\) for unbounded gaps by
taking their midpoints. In the former case, fix
\(0<d<c_{E,\rho}(\beta)\). For all large \(n\) choose \(j_n\) with
\[
 F_{\rho,\beta}(\log\nu_n-\log\mu_{j_n})>d .
\]
Then \(|\log(\mu_{j_n}/\nu_n)|\) is bounded and \(j_n\to\infty\).
In \eqref{eq:maximal-block} take \(r=t+\log(\mu_{j_n}/\nu_n)\) and
integrate over \([-L,L]\) against \(\rho\), keeping \(g_n,s_n,x_n\)
fixed. This gives \(\mathfrak A_{E,\rho}(f)\ge Dd\).
Let \(d\uparrow c_{E,\rho}(\beta)\) to obtain
\eqref{eq:averaged-sampling}. For \(\rho=\delta_0\) it gives
\eqref{eq:sharp-mean}. The constructions in Section~\ref{sec:examples}
prove attainment and optimality.
\end{proof}

\begin{proof}[Proof of Theorem~\ref{th:rate}]
Take \(I=[b,b+1]\), \(b=s+a\). The homogeneous term in
\eqref{eq:curlrep} contributes at most \(C_B e^{-\alpha a}\) by
Lemma~\ref{lem:scalar}. To estimate the source integral, use
\([b,b+1]\) and the preceding intervals \([b-j-1,b-j]\), \(j\ge0\),
intersected with \([s,b+1]\). On each preceding interval split the
source at \((1+\xi_2^2)^{1/2}=\delta_j^{-1}\), where
\(\delta_j=\min(1,\sqrt\varepsilon e^{\kappa j})\).
Use \eqref{eq:prop} on the lower frequencies and the \(L^2\) estimate of
Lemma~\ref{lem:scalar} on the higher ones. When \(\delta_j=1\)
apply the \(L^2\) estimate on the whole band. The interval \([b,b+1]\) satisfies
the same estimate with \(j=0\). Minkowski's integral inequality yields
\begin{equation}\label{eq:modrate}
 \left(\int_I D_\varepsilon(u)\right)^{1/2}
 \le C_B\left(e^{-\alpha a}+\sqrt\varepsilon+
         \sum_{j=0}^\infty e^{-\alpha j}\Omega_f(\delta_j)\right).
\end{equation}
For \(g\in\Sigma_f\), weak lower semicontinuity transfers the
unit-interval bounds defining \(\Omega_f\), since the multiplier is
bounded from the velocity space \(H\) to \(L^2\) after applying curl.
Now \(\Omega_f(\delta_j)\le A\varepsilon^{\beta/2}e^{\beta\kappa j}\).
The series converges geometrically when \(\beta\kappa<\alpha\).
If \(\sigma\kappa\ge\alpha\), split the series at
\(j=|\log\varepsilon|/(2\kappa)\). The upper part is bounded by
\(C\varepsilon^{\alpha/(2\kappa)}\). The lower part is bounded by
\(C\varepsilon^{\sigma/2}\sum_{j\le|\log\varepsilon|/(2\kappa)}
 e^{(\sigma\kappa-\alpha)j}\).
For \(\sigma\kappa>\alpha\) the sum is \(O(\varepsilon^{\alpha/(2\kappa)})\)
after multiplication by \(\varepsilon^{\sigma/2}\). At \(\sigma\kappa=\alpha\)
the corresponding bound is \(O(\varepsilon^{\sigma/2}(1+|\log\varepsilon|))\).
In the little-\(o\) assertion divide the sum by
\(\varepsilon^{\sigma/2}\) and use dominated convergence on the
counting measure with majorant \(Ae^{-(\alpha-\sigma\kappa)j}\).
The kinetic contribution \(\sqrt\varepsilon=o(\varepsilon^{\sigma/2})\)
for \(\sigma<1\). Sum the unit-interval bound over
\(0\le j<\lceil T\rceil\) and divide by \(T\) to obtain the second
inequality of \eqref{eq:rates}.

For \eqref{eq:mean-modulus} take \(N=\lceil T\rceil\). In the argument
for \eqref{eq:modrate} keep the integral over each forcing interval
in place of its supremum. For a fixed lag \(j\), the \(N\) observation
intervals give consecutive forcing intervals translated by \(-j-1\).
Truncation at the initial time can only decrease the integrals.
Their normalized \(\ell^2\) norm is at most
\(A(N^{-1/2}+\delta_j^\sigma)\) by \eqref{eq:mean-modulus}.
The same bound holds for the current intervals. Minkowski's inequality
in \(\ell^2\) thus adds at most \(C A N^{-1/2}\sum_{j\ge0}e^{-\alpha j}\)
to the square-root mean bound, in addition to the homogeneous
\(C_BN^{-1/2}\). The series with \(\delta_j^\sigma\) is estimated
as in \eqref{eq:modrate}. For fixed \(N,b,\delta\), the left-hand sum
in \eqref{eq:mean-modulus} is convex and continuous on \(L^1([b,b+N];H)\).
Its bound therefore passes to the weak translation hull.
Section~\ref{sec:examples} uses the forces in \eqref{eq:stationary-packet}
to attain the powers in \eqref{eq:rates} and both terms of the time-mean
estimate under \eqref{eq:mean-modulus}.
\end{proof}

\begin{proof}[Proof of Theorem~\ref{th:primitive}]
\emph{Part \textup{(i)}. Compactness of complete trajectories.}
The bound \eqref{eq:bound} is uniform for \(u_n\) on \([s_n,\infty)\).
Extract weak limits at times \(-m\), \(m\in\mathbb N\), and apply
the convergence in \eqref{eq:weak-traces} on \([-m,m]\). A diagonal subsequence
and uniqueness give a single bounded complete limit \(u\).
Subtract the energy identities on \([-m,t]\) for \(u_n\) and \(u\).
Lemma~\ref{lem:work}, weak convergence of the traces and weak
lower semicontinuity of both weighted derivative terms give
\[
 \limsup_n\|u_n(t)-u(t)\|_H^2
 \le e^{-2\alpha(t+m)}\limsup_n\|u_n(-m)\|_H^2 .
\]
Let \(m\to\infty\) for each fixed \(t\). For \(I=[a,b]\),
\(u_n(a)\to u(a)\) in \(H\), so that \eqref{eq:energy} and
Lemma~\ref{lem:work} give convergence of the sum of the final squared
norm and both weighted dissipation integrals on \(I\).
Weak lower semicontinuity of each term gives convergence of the
weighted derivative norms, hence strong convergence in \(L^2(I;H\times H)\).
Apply \eqref{eq:energy} and Lemma~\ref{lem:work} on \([a,t_n]\)
for \(t_n\to t\) in \(I\).
Weak lower semicontinuity on each interior subinterval and then
monotone convergence give \(\limsup_n\|u_n(t_n)\|_H^2\le\|u(t)\|_H^2\).
By \eqref{eq:weak-traces}, \(u_n(t_n)\rightharpoonup u(t)\) in \(H\).
The matching upper bound for the norms gives
\(u_n(t_n)\to u(t)\) in \(H\) for every \(t_n\to t\) in \(I\),
which proves convergence in \(C(I;H)\) in \eqref{eq:strong}.
The argument following \eqref{eq:proj} gives \eqref{eq:pressure-strong}.
By \eqref{eq:pressure-lip} the map \(v\mapsto(v,\pi[v])\) is Lipschitz
on the common absorbing ball. Thus compactness and upper semicontinuity
of the velocity attractors imply the corresponding assertions for
the velocity and pressure pairs in both parts of the theorem.

The set of bounded complete trajectories at a fixed \(\varepsilon\)
is nonempty for every \(g\in\Sigma_f\), by diagonal extraction on \([-m,m]\) with \(s_n=-n\)
and \(u_{\rm in}^n=0\). The estimate \eqref{eq:bound} with \(s\to-\infty\)
gives a common \(H\) bound for complete trajectories. Thus
\eqref{eq:strong} applied to complete trajectories restricted to
\([-n,\infty)\) gives joint compactness in
\([0,1]\times\Sigma_f\times C_{\rm loc}(\R;H)\).
At each fixed \(\varepsilon\), define
\[
 \mathcal A_\varepsilon=
    \bigcup_{g\in\Sigma_f}\mathcal K_{\varepsilon,g}(0).
\]
Joint compactness of the complete trajectories makes this set compact.
For bounded initial data, \eqref{eq:cov} translates each observation
time to zero. When the elapsed times tend to infinity,
\eqref{eq:strong} gives a subsequence converging in \(H\) to a
time-zero trace of a bounded complete trajectory. Conversely, each such trace satisfies
\(u(0)=U_{\varepsilon,g}(0,-n)u(-n)\) with
\(\sup_n\|u(-n)\|_H<\infty\), so it belongs to every compact uniformly
attracting set. Evaluation at zero in \eqref{eq:strong} gives
\(\operatorname{dist}_H(\mathcal A_{\varepsilon_n},
\mathcal A_{\bar\varepsilon})\to0\) if \(\varepsilon_n\to\bar\varepsilon\).

Evaluation at \(t\) on the compact set of complete trajectories gives
compactness of \(\mathcal K_{\varepsilon,g}(t)\). Every
\(y_n\in\mathcal K_{\varepsilon_n,g_n}(0)\), with
\((\varepsilon_n,g_n)\to(\bar\varepsilon,g)\), has a subsequence converging
to a point of \(\mathcal K_{\bar\varepsilon,g}(0)\).
For each \(n\), choose \(y_n\) maximizing the distance to
\(\mathcal K_{\bar\varepsilon,g}(0)\) over \(\mathcal K_{\varepsilon_n,g_n}(0)\).
Every subsequence then has a further subsequence along which this
distance tends to zero. Hence
\(\operatorname{dist}_H(\mathcal K_{\varepsilon_n,g_n}(0),
                        \mathcal K_{\bar\varepsilon,g}(0))\to0\).
Completeness gives
\(U_{\varepsilon,g}(t,s)\mathcal K_{\varepsilon,g}(s)=
\mathcal K_{\varepsilon,g}(t)\) for \(s\le t\). For each bounded nonempty
\(B\subset H\), each sequence \(s_n\to-\infty\) and each \(x_n\in B\),
\eqref{eq:strong} gives a subsequence with
\(U_{\varepsilon,g}(t,s_n)x_n\to u(t)\in\mathcal K_{\varepsilon,g}(t)\).
Thus \(\operatorname{dist}_H(U_{\varepsilon,g}(t,s)B,
\mathcal K_{\varepsilon,g}(t))\to0\) as \(s\to-\infty\).
For any closed pullback attracting family \(\{\mathcal F(t)\}_{t\in\R}\) and any
\(u\in\mathcal K_{\varepsilon,g}\),
\[
 \inf_{y\in\mathcal F(t)}\|u(t)-y\|_H
 \le \operatorname{dist}_H\bigl(U_{\varepsilon,g}(t,s)u(\R),\mathcal F(t)\bigr)
 \longrightarrow0\qquad(s\to-\infty).
\]
Since \(\mathcal F(t)\) is closed, \(\mathcal K_{\varepsilon,g}(t)\subset\mathcal F(t)\) for every \(t\).
For a steady force, \(\Sigma_f=\{f\}\) and
\eqref{eq:cov} gives \(U_{\varepsilon,f}(t+s,s)=U_{\varepsilon,f}(t,0)\).
Translation of complete trajectories then gives
\(\mathcal K_{\varepsilon,f}(t)=\mathcal K_{\varepsilon,f}(0)=\mathcal A_\varepsilon\).

For \eqref{eq:late}, given \(\varepsilon_n\downarrow0\) and
\(a_n\to\infty\), use \eqref{eq:cov} to move the observation time \(s_n+a_n\) to zero.
The shifted forces \(g_n(\cdot+s_n+a_n)\) have a weakly convergent
subsequence in \(\Sigma_f\). Applying \eqref{eq:strong} with initial times
\(-a_n\) gives the required strong convergence. Every subsequence admits a further
subsequence on which
\[
 \int_0^\ell D_{\varepsilon_n}
       \bigl(U_{\varepsilon_n,g_n(\cdot+s_n+a_n)}(r,-a_n)u_{\rm in}^n\bigr)\,dr\to0.
\]
This proves \eqref{eq:late}. For \eqref{eq:mean}, sum the estimate
with \(\ell=1\) over unit intervals and use the uniform bound from
\eqref{eq:energy} on the initial intervals and the last fractional
interval. To prove \eqref{eq:complete-limit} for observation times
\(b_n\in\R\), take data at \(b_n-n\) and translate \(b_n\) to zero. The uniform complete-trajectory bound
allows the same application of \eqref{eq:strong}, with initial times
\(-n\). The examples in Section~\ref{sec:examples} distinguish
\eqref{eq:attractor-local}, \eqref{eq:primitive} and \eqref{eq:spatial}.

\emph{Part \textup{(ii)}. Compactness of the time integrals.} Suppose a compact uniform attractor \(\mathcal A_\varepsilon\) exists.
Applying \eqref{eq:weak-traces} to zero initial data at times \(-n\)
and extracting diagonally gives a bounded complete trajectory \(u\) for \(f\). Uniform attraction of
its bounded range implies \(u(t)\in\mathcal A_\varepsilon\) for every
\(t\). The map
\[
 v\longmapsto \mathbb P((v\cdot\nabla)v)+\alpha v
                   -\eta\partial_1^2v-\varepsilon\partial_2^2v
\]
is continuous \(H\to H^{-1}\) since \(H^1\subset L^4\).
Its image of \(\mathcal A_\varepsilon\) therefore has compact closed
convex hull in \(H^{-1}\). By \eqref{eq:projected},
\(\int_a^{a+\tau} f(r)\,dr\) lies in the sum of
\(\mathcal A_\varepsilon-\mathcal A_\varepsilon\) and \(\tau\) times this
convex hull. This proves necessity in \eqref{eq:compact-averages} for
\(0\le\varepsilon\le1\).
Let \(I_h(t)=\int_{t-h}^t f(r)\,dr\), using the oriented integral
for \(h<0\). For fixed \(h\), \(\{I_h(t):t\in\R\}\) is bounded in
\(H^1\). Interpolation gives relative compactness in \(L^2\) whenever
the range is relatively compact in \(H^{-1}\). The identity
\(I_{h+k}(t)=I_h(t)+I_k(t-h)\), together with \(I_{-h}(t)=-I_h(t+h)\) and uniform continuity in
\(h\) from \eqref{eq:ui}, shows that the lengths with relatively compact
range form a closed additive subgroup of \(\R\). Two lengths with
irrational ratio generate a dense subgroup.

The bounded \(H^1\) range of \(E_f\) is relatively compact in \(L^2\)
exactly when \eqref{eq:historytight} holds, by local Rellich compactness.
The identities
\[
 E_f(t)=\int_0^\infty e^{-h}I_h(t)\,dh,\qquad
 I_h(t)=E_f(t)-E_f(t-h)+\int_{t-h}^t E_f(r)\,dr
\]
give the equivalence with \eqref{eq:compact-averages}. In the first
identity the integral is uniformly approximable by finite Riemann
sums, since \(I_h(t)\) is uniformly continuous in \(h\) on compact
intervals and \(\|I_h(t)\|_H\le(1+h)K\) for \(h\ge0\).
In the second, the last term lies in \(h\) times the closed convex
hull of the range for \(h>0\). For \(J(t)=\int_{t-1}^t e^{-(t-r)}f(r)\,dr\),
\[
 J(t)=E_f(t)-e^{-1}E_f(t-1),\qquad
 E_f(t)=\sum_{m\ge0}e^{-m}J(t-m),
\]
where the series converges uniformly in \(H\). Thus the ranges of \(E_f\)
and \(J\) are relatively compact in \(L^2\) simultaneously. Since both
are bounded in \(H^1\), spatial tightness in \eqref{eq:historytight}
can be tested on \(J\).

For sufficiency assume \eqref{eq:compact-averages}. Take sequences as
in \eqref{eq:weak-traces}, with \(\varepsilon_n,\bar\varepsilon\ge\varepsilon_*>0\).
In the forcing work, the
contribution from \(|\xi|>N\) is bounded by
\(C_{I,\varepsilon_*}A/N\) on \(\{\|g_n\|_H\le A\}\), by the
\(L^2_tH\) bounds on both derivatives of \(u_n,u\). The complementary time set contributes at most \(C_I\int_{I\cap\{\|g_n\|_H>A\}}\|g_n\|_H\).
Write \(\Pi_N f=q+\partial_tF\), where
\[
 q(t)=\tau^{-1}\Pi_N\int_{t-\tau}^t f,\qquad
 F(t)=\tau^{-1}\Pi_N\int_0^\tau\int_{t-h}^t f(r)\,dr\,dh .
\]
By \eqref{eq:compact-averages}, \(q\) has relatively compact range in
\(H\) since \(\Pi_N:H^{-1}\to H\) is bounded on solenoidal fields. Also
\(\|F\|_{L^\infty H^2}\le C_N\sup_t\int_{t-\tau}^t\|f\|_H\to0\)
as \(\tau\downarrow0\) by \eqref{eq:ui}. The low-frequency decomposition passes to the hull by the compactness
argument of Lemma~\ref{lem:work}. Finite-dimensional approximation of
\(q\) handles its pairing using \eqref{eq:proj}. For the time derivative
let \(\Pi_N g_n=q_n+\partial_tF_n\) denote the corresponding decomposition
on the hull. Integrate by parts in
\(e^{2\alpha r}(F_n(r),u_n(r)-u(r))_H\).
The pairing with \(\partial_t(u_n-u)\) is bounded by
\(C_I\|F_n\|_{L^\infty H^2}\) because
\(\|\partial_t(u_n-u)\|_{L^1(I;L^2)}\le C_{I,\varepsilon_*}\)
by \eqref{eq:projected} and \eqref{eq:energy}. The boundary and weight-derivative
terms obey the same bound. Let
\(\tau\downarrow0\) for fixed \(N,A\), then \(N\to\infty\), and finally
\(A\to\infty\). Subtraction of the weighted energy identities \eqref{eq:energy},
as in part \textup{(i)}, gives \eqref{eq:strong} for
\(\varepsilon_n,\bar\varepsilon\in[\varepsilon_*,1]\).
The argument following \eqref{eq:proj} yields
\eqref{eq:pressure-strong}. The compactness argument in part
\textup{(i)} and \eqref{eq:pressure-lip} now give the asserted upper
semicontinuity of the attractors, their pressure graphs and the kernel
sections on \([\varepsilon_*,1]\).

\emph{Part \textup{(iii)}. The Stokes response.} Write \(v_g(t)=\int_0^\infty T_\varepsilon(r)g(t-r)\,dr\).
For every \(g\in\Sigma_f\) we have \(M_1(\|g\|_H)\le K\)
by weak lower semicontinuity. Since \(\|T_\varepsilon(r)\|_{H\to H}
\le e^{-\alpha r}\), the tails of this integral tend uniformly to zero.
The integral in \eqref{eq:stokes-window} equals
\(v_f(t)-T_\varepsilon(\tau)v_f(t-\tau)\). Conversely, iteration of
this identity expresses \(v_f(t)\) as the sum of the window integrals
at \(t-j\tau\) acted on by \(T_\varepsilon(j\tau)\), \(j\ge0\). The series converges uniformly. Finite sums of compact sets are
compact, so \eqref{eq:stokes-window} is equivalent to relative
compactness of \(v_f(\R)\) in \(H\).
In this case every \(v_g(t)\) belongs to its compact closure.
Indeed the truncated history at fixed \(t\) is a bounded linear map
from \(L^1([t-L,t];H)\) to \(H\), hence weak-to-weak continuous.
The uniform tail bound permits \(L\to\infty\) on the entire hull,
and the compact closure of \(v_f(\R)\) is weakly closed.

To prove necessity of \eqref{eq:stokes-window}, take a bounded complete
solution \(u\) for \(f\) by
pulling back the zero datum with the force fixed, so the compactness
argument preceding \eqref{eq:weak-traces} applies with the fixed
integrable function \(\|f\|_H\). Uniform attraction implies
\(u(\R)\subset\mathcal A_\varepsilon\). The map
\(v\mapsto \mathbb P((v\cdot\nabla)v)\) is continuous from \(H\) to
\(H^{-1/2}\), by \(H^{1/2}\subset L^4\) and
\(\|v\cdot\nabla v\|_{4/3}\le\|v\|_4\|\nabla v\|_2\). Duhamel's formula on complete trajectories gives
\[
 v_f(t)-u(t)=\int_0^\infty T_\varepsilon(r)
 \mathbb P\big((u(t-r)\cdot\nabla)u(t-r)\big)\,dr .
\] The nonlinear image of \(\mathcal A_\varepsilon\) is compact in
\(H^{-1/2}\). Over \(d\le r\le L\) the integral lies in \((L-d)\)
times the closed convex hull in \(H\) of the compact set
\(\{T_\varepsilon(r)\mathbb P((v\cdot\nabla)v): d\le r\le L,\ v\in\mathcal A_\varepsilon\}\). The omitted parts tend uniformly to
zero as \(d\downarrow0,\ L\to\infty\), since
\(\|T_\varepsilon(r)\|_{H^{-1/2}\to H}\le
 C_\varepsilon(1+r^{-3/4})e^{-\alpha r}\). This proves necessity.

Assume \eqref{eq:stokes-window} and write \(w=u-v_g\).
Then \(w\) solves the damped heat equation
with source \(-\mathbb P((u\cdot\nabla)u)\). For \(u_{\rm in}\in B\) bounded and
\(t\ge s+1\), Duhamel's formula on \([t-1,t]\) gives
\[
 \|w(t)\|_{H^{5/4}}
 \le C_{B,\varepsilon}\left(1+\int_0^1 r^{-7/8}\,dr\right).
\]
For spatial tightness take a smooth cutoff \(0\le\chi_R\le1\), zero on
\(|x|<R\), equal to one on \(|x|>2R\), with
\(|\nabla\chi_R|\le C/R\). Subtract the Stokes equation from
\eqref{eq:ns} and test by \(\chi_Rw\). We have
\(\|\pi[u]\|_2\le\|u\|_4^2\), \(\int\chi_R w\cdot\nabla\pi[u]=
-\int\pi[u]w\cdot\nabla\chi_R\), and
\(\int\chi_R(u\cdot\nabla)w\cdot w=-\tfrac12\int(u\cdot\nabla\chi_R)|w|^2\).
The remaining transport term is bounded by
\(\|u\|_4\|w\|_4\|\nabla v_g\|_{L^2(|x|>R)}\).
The pressure and diffusion cutoff terms are bounded by \(C_B/R\) by the
uniform \(H\) bounds on \(u,w\). Consequently,
\[
 \left(\tfrac d{dt}+2\alpha\right)\int\chi_R|w|^2
 \le C_B\left(R^{-1}+
             \sup_{g,t}\|\nabla v_g(t)\|_{L^2(|x|>R)}\right).
\]
The right-hand side tends to zero by compactness of the closure of
\(v_f(\R)\) in \(H\). Integrating establishes uniform \(L^2\) tightness
along every sequence \(t_n-s_n\to\infty\). Rellich compactness on
balls gives a strongly \(L^2\)-convergent subsequence of \(w_n(t_n)\).
Interpolation with the \(H^{5/4}\) bound gives strong convergence in
\(H\). The compact range of \(v_g(t)\) gives the same subsequential
convergence for \(u_n(t_n)\). By \eqref{eq:bound} a fixed \(H\)-ball
absorbs all bounded sets uniformly. Its uniform omega-limit set is
therefore compact, attracts every bounded set and is minimal by its
definition as the set of limits of late states.

It remains to compare positive viscosities under the sole bound \(K<\infty\).
Fix \(\nu>0\) satisfying \eqref{eq:stokes-window} and let
\(v_g^\mu\) denote the complete linear response at \(\mu\).
Fix \(0<\nu_*\le\nu\). In the remainder of the proof, suprema over
\(\mu,g,t\) are taken on \([\nu_*,1]\), \(\Sigma_f\), and \(\R\),
respectively. Put \(Q_N=1-\Pi_N\) with
\(\Pi_N\) the projection onto \(|\xi|\le N\). Compactness gives
\(e_N=\sup_{g,t}\|Q_N v_g^\nu(t)\|_H\to0\).
The projected linear energy balance on any unit interval gives
\[
 \nu \int_a^{a+1}\|\partial_2 Q_N v_g^\nu\|_H^2
              \le e_N^2/2+Ke_N .
\]
The equation for \(v_g^\mu-v_g^\nu\) has source
\((\mu-\nu)\partial_2^2v_g^\nu\). Test its high-frequency projection
in \(H\), absorb one vertical derivative by Young's inequality and
sum unit intervals with the damping weight. This yields
\[
 \sup_{\mu,g,t}\|Q_N(v_g^\mu-v_g^\nu)(t)\|_H^2
 \le C_{\alpha,\nu_*}(e_N^2+Ke_N).
\]
Duhamel's formula gives
\[
 \Pi_N(v_g^\mu-v_g^\nu)(t)
   =(\mu-\nu)\int_0^\infty T_\mu(r)\partial_2^2\Pi_Nv_g^\nu(t-r)\,dr .
\] The range of \((\mu-\nu)\partial_2^2\Pi_Nv_g^\nu\) is relatively
compact in \(H\), uniformly for \(\mu\in[\nu_*,1]\). For bounded times the image of its compact closure
under \(T_\mu(r)\) is jointly compact for \(\mu\in[\nu_*,1]\).
The tail is exponentially small. Thus the responses at all these
viscosities have jointly relatively compact range.

For \(g\in\Sigma_f\), \(s\in\R\), and \(x\in B\), put
\(u_\gamma=U_{\gamma,g}(\cdot,s)x\), \(d=u_\mu-u_\nu\). Testing the velocity difference equation by \(d\)
and using \(\|d\|_4^2\le C\|d\|_2\|\nabla d\|_2\) gives
\[
 (\|d\|_2^2)'\le C_{\eta,\nu_*}\bigl(
  \|\nabla u_\nu\|_2^2\|d\|_2^2+
           |\mu-\nu|^2\|\partial_2u_\nu\|_2^2\bigr).
\]
On each fixed interval of length \(T\ge1\), \eqref{eq:bound} and
Gronwall's inequality give \(\|d(s+T)\|_2\le C_{B,T}|\mu-\nu|\).
The decomposition into linear response and a uniformly \(H^{5/4}\)-bounded
remainder gives
\[
 \sup_{\substack{\nu_*\le\mu\le1,\,g\in\Sigma_f\\s\in\R,\,u_{\rm in}\in B}}\|Q_N u_\mu(s+T)\|_H
 \le\sup_{\mu,g,t}\|Q_N v_g^\mu(t)\|_H+C_B N^{-1/4}\to0 ,
\]
uniformly for \(T\ge1\). Since
\(\|\Pi_N d(s+T)\|_H\le(1+N^2)^{1/2}C_{B,T}|\mu-\nu|\),
first choosing \(N\) and then letting \(\mu\to\nu\) gives convergence
in \(H\) uniformly in \(g,s\) and the initial datum.
Choose \(B\) to be a common bounded absorbing ball from \eqref{eq:bound}.
For each \(T\ge1\), splitting a sequence defining the uniform omega-limit
set at time \(T\) before its endpoint gives
\(\mathcal A_\mu\subset
\overline{\bigcup_{g,s}U_{\mu,g}(s+T,s)B}^{\,H}\). Thus
\[
 \limsup_{\mu\to\nu}\operatorname{dist}_H(\mathcal A_\mu,\mathcal A_\nu)
 \le \sup_{g\in\Sigma_f,\,s\in\R}
 \operatorname{dist}_H(U_{\nu,g}(s+T,s)B,\mathcal A_\nu).
\]
Uniform attraction at viscosity \(\nu\) sends the right-hand side to
zero as \(T\to\infty\).
\end{proof}

\section{Sharpness and examples}\label{sec:examples}

\emph{Sharpness of the pressure estimate \eqref{eq:pressure-average}.}
Take \(v(x)=\psi(|x|^2)(-x_2,x_1)\) with a nonzero real
\(\psi\in C_c^\infty((0,1))\) so small that
\(\|\nabla v\|_\infty<\alpha/2\). Then
\[
 (v\cdot\nabla)v=-\psi(|x|^2)^2x,\qquad
 \pi[v](x)=-\tfrac12\int_{|x|^2}^{\infty}\psi(r)^2\,dr .
\]
Thus \(v\) is stationary at \(\varepsilon=0\) for the compactly
supported force \(f=\alpha v-\eta\partial_1^2v\).
For \(u=U_{\varepsilon,f}(\cdot,0)0\), testing the difference equation
by \(w=u-v\) gives
\[
 \tfrac12\frac d{dt}\|w\|_2^2+\tfrac\alpha2\|w\|_2^2
 \le\varepsilon\|\partial_2^2v\|_2\|w\|_2,\qquad
 \|w(t)\|_2\le e^{-\alpha t/2}\|v\|_2+C_v\varepsilon .
\]
By \eqref{eq:bound} and interpolation,
\[
 \|\pi[u(t)]-\pi[v]\|_2
 \le(\|u(t)\|_4+\|v\|_4)\|w(t)\|_4
 \le C_v(e^{-\alpha t/2}+\varepsilon)^{1/2}.
\]
Pairing \(\partial_2\pi[u(t)]\) with \(\partial_2\pi[v]\) and
integrating by parts in the difference yields
\[
 (\partial_2\pi[u(t)],\partial_2\pi[v])_{L^2}
 \ge\|\partial_2\pi[v]\|_2^2-
     C_v(e^{-\alpha t/2}+\varepsilon)^{1/2}
 \ge\tfrac12\|\partial_2\pi[v]\|_2^2>0
\]
for \(t\ge t_0\) and \(0<\varepsilon\le\varepsilon_0\).
Hence for \(T\ge2t_0\) the left-hand side of
\eqref{eq:pressure-average} with \(s=0\) is at least
\(\varepsilon\|\partial_2\pi[v]\|_2^2/8\).

\emph{Oscillatory velocities and their stability.}
Fix a nonzero real \(\chi\in C_c^\infty(\R^2)\). For a vertical wave
number \(k_n\to\infty\) and a speed \(c_n\in\R\), put
\(\varepsilon_n=k_n^{-2}\). Unless a construction specifies another
sequence, take \(k_n=2^{n^2}\). Define the solenoidal velocity field
\begin{equation}\label{eq:profile}
 v_n(t)=\lambda_0 k_n^{-2}\nabla^\perp
             \bigl(\chi(x)\sin(k_n(x_2-c_nt))\bigr),
 \qquad \nabla^\perp=(\partial_2,-\partial_1),
\end{equation}
with amplitude \(\lambda_0>0\) sufficiently small. If \(h_n(t,x)=\chi(x)\cos(k_n(x_2-c_nt))\),
the product rule and the Riemann--Lebesgue lemma give
\begin{equation}\label{eq:profile-est}
\begin{aligned}
 &\|v_n(t)\|_2\le C\lambda_0/k_n,\qquad
   \|v_n(t)\|_H+\|\nabla v_n(t)\|_\infty\le C\lambda_0,\\
 &\partial_2\operatorname{curl}v_n(t)
       =\lambda_0 k_n h_n(t)+O_{L^2}(\lambda_0),\qquad
   \|h_n(t)\|_2^2=\tfrac12\|\chi\|_2^2+o(1),\\
 &\|(\partial_2\operatorname{curl})^*h_n(t)\|_2\le C k_n^2 .
\end{aligned}
\end{equation}
The error bounds and the \(o(1)\) are uniform in \(t\).
For the nonlinear term the two components and their derivatives obey
\[
 \|\partial_1^i\partial_2^j(v_n)_1\|_\infty\le C_{ij}\lambda_0 k_n^{j-1},
 \qquad
 \|\partial_1^i\partial_2^j(v_n)_2\|_\infty\le C_{ij}\lambda_0 k_n^{j-2}.
\]
They are supported in \(\operatorname{supp}\chi\), so
\begin{equation}\label{eq:nonlin}
 \|\mathbb P((v_n\cdot\nabla)v_n)\|_2\le C\lambda_0^2 k_n^{-2},\qquad
 \|\mathbb P((v_n\cdot\nabla)v_n)\|_{H^1}\le C\lambda_0^2 k_n^{-1}.
\end{equation}

Let \(V_n\) and \(u_{\varepsilon_n}\) solve \eqref{eq:ns} on \([a,b]\)
with the same force and vertical viscosity \(\varepsilon_n\). Suppose that
\[
 \|\nabla V_n\|_{L^\infty_{t,x}}\le\alpha/2,\qquad
 \|\partial_2\operatorname{curl}(V_n-v_n)\|_{L^\infty(a,b;L^2)}\le C
\]
uniformly in \(n\). In the difference of the momentum equations,
transport by \(u_{\varepsilon_n}\) is skew-symmetric in \(L^2\).
Testing by \(u_{\varepsilon_n}-V_n\) and bounding the remaining
trilinear term by \(\|\nabla V_n\|_\infty\|u_{\varepsilon_n}-V_n\|_2^2\) give
\begin{equation}\label{eq:track}
\begin{aligned}
 \tfrac12\frac{d}{dt}\|u_{\varepsilon_n}-V_n\|_2^2+
   \tfrac{\alpha}{2}\|u_{\varepsilon_n}-V_n\|_2^2&\le0,\\
 \|u_{\varepsilon_n}(t)-V_n(t)\|_2
 &\le e^{-\alpha(t-a)/2}\|u_{\varepsilon_n}(a)-V_n(a)\|_2 .
\end{aligned}
\end{equation}
Pairing \(\partial_2\operatorname{curl}u_{\varepsilon_n}\) with \(h_n(t)\)
and applying \eqref{eq:profile-est} gives, for
all sufficiently large \(n\) and almost every \(t\in[a,b]\),
\begin{equation}\label{eq:test}
 k_n^{-1}\big|(\partial_2\operatorname{curl}u_{\varepsilon_n}(t),h_n(t))_{L^2}\big|
 \ge \tfrac14\lambda_0\|\chi\|_2^2
            -C k_n\|u_{\varepsilon_n}(t)-V_n(t)\|_2 .
\end{equation}
If \(C k_n\|u_{\varepsilon_n}(t)-V_n(t)\|_2\le\lambda_0\|\chi\|_2^2/8\),
Cauchy--Schwarz in \eqref{eq:test} and the bound on \(\|h_n\|_2\)
in \eqref{eq:profile-est} imply that
\(\varepsilon_n\|\partial_2\operatorname{curl}u_{\varepsilon_n}\|_2^2\)
is bounded below by a positive constant independent of \(n\).

\emph{Unit-interval dissipation in Theorem~\ref{th:mean}\textup{(i)}.}
Take \(c_n=0\) and define the stationary force by
\begin{equation}\label{eq:stationary-packet}
 f_n=\alpha v_n-\eta\partial_1^2v_n-\varepsilon_n\partial_2^2v_n
                         +\mathbb P((v_n\cdot\nabla)v_n).
\end{equation}
Then \(\|f_n\|_H\le C\lambda_0\) and \(\|f_n\|_2\le C\lambda_0/k_n\).
Boundedness in \(H\) and strong convergence to zero in \(L^2\)
imply \(f_n\rightharpoonup0\) in \(H\). Testing the stationary equation by \(v_n\) in the
\(H^1\) energy balance gives \(\|f_n\|_H\ge\alpha\|v_n\|_H\), and
\(\liminf_n\|v_n\|_H\ge\lambda_0\|\chi\|_2/\sqrt{2}\).

Let \(L>1\) be fixed below, take \(a_n=k_n\) for large \(n\), and
put \(f(t)=\sum_n\beta(t-a_n)f_n\), where
\(\beta\in C_c^\infty((-1,L+1))\) is one on \([0,L]\) and
\(0\le\beta\le1\). The supports are disjoint. The number of supports
that intersect any interval of length \(T\) is \(O(\log(2+T))\),
since successive centers are separated by at least \(k_n/2\).
Thus the uniform long-time mean of \(\|f\|_H\) is zero.
On each interval \([a_n,a_n+1]\) the force equals \(f_n\).
For each finite-dimensional subspace \(V\subset H\), the \(H\)-orthogonal
projection satisfies \(P_V f_n\to0\). Hence
\(\liminf_n\inf_{z\in V}\|f_n-z\|_H=\liminf_n\|f_n\|_H>0\).
This proves failure of \eqref{eq:spatial}.

Take zero initial data. The kinetic energy estimate on the unforced
gap preceding \(a_n-1\) gives
\(\|u_{\varepsilon_n}(a_n-1)\|_2\le C\lambda_0/k_n\), since the gap is
of length at least \(k_n/2\) for large \(n\) and the solutions are
bounded by \(C\lambda_0\) in \(H\). On \([a_n-1,a_n]\),
\(\|f(t)\|_2\le C\lambda_0/k_n\). Hence
\(\|u_{\varepsilon_n}(a_n)-v_n\|_2\le C\lambda_0/k_n\).
With \(V_n=v_n\) in \eqref{eq:track}--\eqref{eq:test}, choose \(L\)
large enough that \(C e^{-\alpha(L-1)/2}\le\|\chi\|_2^2/8\).
In particular,
\begin{equation}\label{eq:sparse-unit}
 \liminf_{n\to\infty}\int_{a_n+L-1}^{a_n+L}
          D_{\varepsilon_n}(u_{\varepsilon_n}(r))\,dr>0 .
\end{equation}
By Theorem~\ref{th:primitive}\textup{(i)}, this force fails \eqref{eq:primitive}.

\emph{Dissipation of spatially dispersed oscillatory forces.}
Let \(k_n\ge2\) tend to infinity, \(d_n=k_n^3\), \(\Omega_n\ge0\)
and \(h>0\).
Let \(\phi\) be real and Schwartz, with \(\|\phi\|_2=1\) and Fourier
support in the unit ball. On the successive intervals \([2^n,2^{n+1}]\)
take smooth cutoffs supported in their interiors, \(0\le\theta_n\le1\) equal to one except on the
two unit end intervals. Define the solenoidal force by Biot--Savart
inversion of
\[
 \operatorname{curl}f(t,x)=
 \sum_n\frac{\sqrt{2h}\,\theta_n(t)}{\sqrt{1+(k_n-d_n^{-1})^{-2}}}
 \operatorname{Re}\!\left(e^{i\Omega_n t+ik_nx_2}d_n^{-1}\phi(x/d_n)\right).
\]
The two Fourier supports on each interval are disjoint and lie in
\(\{|\xi|\ge k_n-d_n^{-1}\}\). The real part in this formula has
squared \(L^2\) norm \(1/2\). Thus \(f\) is smooth and
\[
 \|f(t)\|_H^2\le(1+(k_n-d_n^{-1})^{-2})\|\operatorname{curl}f(t)\|_2^2
        =h\theta_n(t)^2\le h .
\]
The left-hand side of \eqref{eq:tail-budget} is \(h\). Indeed, for
each fixed \(R\), on all sufficiently late plateaus the Fourier
supports lie in \(\{|\xi_2|>R,\ |\xi_1|\le d_n^{-1}\}\).
There the squared norm in \eqref{eq:tail-budget} tends uniformly to
\(h\), and the plateau lengths tend to infinity.
On the \(n\)-th interval,
Fourier inversion gives
\(\|\nabla f\|_\infty+\|\nabla\operatorname{curl}f\|_\infty
\le C(1+k_n)/d_n\).

For \(0<\nu\le1\), write \(v_{\nu,f}(t)=\int_{-\infty}^t
T_\nu(t-r)f(r)\,dr\) for the bounded complete Stokes velocity.
The heat semigroup is contractive, so \(\sup_{\nu,t}\|v_{\nu,f}(t)\|_H<\infty\) and
\[
 m_f(t):=\sup_{0<\nu\le1}
 (\|\nabla v_{\nu,f}(t)\|_\infty+\|\nabla\operatorname{curl}v_{\nu,f}(t)\|_\infty)
 \longrightarrow0\qquad(|t|\to\infty).
\]
Indeed, the Stokes integral and heat semigroup contraction give
\[
 m_f(t)\le\int_{-\infty}^t e^{-\alpha(t-r)}
 \bigl(\|\nabla f(r)\|_\infty+\|\nabla\operatorname{curl}f(r)\|_\infty\bigr)\,dr .
\]
For \(u=U_{\nu,f}(\cdot,s)u_{\rm in}\), \(u_{\rm in}\in B\), put \(e=u-v_{\nu,f}\).
Transport by \(u\) cancels in the velocity and curl energies of \(e\).
The remaining pairings with \(u\cdot\nabla v_{\nu,f}\) and
\(u\cdot\nabla\operatorname{curl}v_{\nu,f}\) are bounded by
\(2\|u\|_2m_f(t)\|e\|_H\). By \eqref{eq:bound} and Young's inequality,
\[
 \int_s^{s+T}D_\nu(e)\,dt\le C_B\left(1+\int_s^{s+T}m_f(t)^2\,dt\right).
\]
Since \(m_f(t)\to0\) as \(|t|\to\infty\), its squared mean over
\([s,s+T]\) tends to zero uniformly in \(s\). Applying the triangle
inequality to \(\sqrt\nu\,\partial_2 u\) and \(\sqrt\nu\,\partial_2 v_{\nu,f}\)
in \(L^2(s,s+T;H)\) gives
\[
 \left|\left(\frac1T\int_s^{s+T}D_\nu(u)\,dt\right)^{1/2}
       -\left(\frac1T\int_s^{s+T}D_\nu(v_{\nu,f})\,dt\right)^{1/2}\right|
 \le\left(\frac1T\int_s^{s+T}D_\nu(e)\,dt\right)^{1/2}=o(1)
\]
uniformly in \(s,\nu\) and \(u(s)\in B\).
For fixed \(\nu,s,T\), weak lower semicontinuity as in
\eqref{eq:weak-traces} transfers the upper bounds from translates to
\(\Sigma_f\). The reference force itself suffices for all lower bounds.

On the \(n\)-th plateau, the time-periodic Stokes response obtained by
extending its uncut forcing to all time has constant dissipation
\[
 \frac{h\nu k_n^2}{(\alpha+\nu k_n^2)^2+\Omega_n^2}+o_n(1).
\]
Indeed the two modes have disjoint spatial Fourier supports.
For the positive mode the exact multiplier on its squared vorticity
forcing is
\(\nu\xi_2^2(1+|\xi|^{-2})/
 [(\alpha+\eta\xi_1^2+\nu\xi_2^2)^2+\Omega_n^2]\).
On \(|\xi-k_ne_2|\le d_n^{-1}\),
\(|\nu(\xi_2^2-k_n^2)|\le C k_n/d_n\) and
\(\eta\xi_1^2\le\eta d_n^{-2}\), uniformly in \(\nu\).
The negative mode gives the same integral, and the total forcing
vorticity on the plateau has squared norm \(h/(1+(k_n-d_n^{-1})^{-2})=h+o_n(1)\).
The error is uniform in
\(\Omega_n\) since the partial derivatives in \((b,y)\) of
\(y/((b+y)^2+\Omega_n^2)\) are bounded by \(2/\alpha^2\) for
\(b\ge\alpha,\ y\ge0\).

Write \(v_\nu^{(n)}\) for the time-periodic Stokes velocity under the uncut
\(n\)-th forcing. On the \(n\)-th plateau \(v_{\nu,f}-v_\nu^{(n)}\) satisfies
the homogeneous Stokes equation and has uniformly bounded initial
\(H\) norm. At distance at least \(L\ge1\) from the left endpoint,
the heat multiplier gives
\(D_\nu(v_{\nu,f}-v_\nu^{(n)})^{1/2}\le C L^{-1/2}e^{-\alpha L}\).
The discarded intervals of length at most \(L+2\) adjacent to the
endpoints have total dissipation \(O((L+2)\log(2+T+L))\) in any time
interval of length \(T\), by uniform unit-interval energy bounds and
the doubling of the endpoints. For fixed \(L\), division by \(T\)
makes this contribution tend to zero as \(T\to\infty\). The same holds
for any fixed finite family of initial plateaus. Taking the joint upper
limit and then letting \(L\to\infty\) removes the error
\(CL^{-1/2}e^{-\alpha L}\).

For the reverse bound take \(g=f\), \(s_n=2^n+2^{n-2}\),
\(T_n=2^{n-1}\) and start every velocity from zero at \(s_n\).
The interval \([s_n,s_n+T_n]\) has distance at least \(2^{n-2}-1\)
from either cutoff interval. The two comparisons, first with
\(v_{\nu,f}\) and then with \(v_\nu^{(n)}\), hold uniformly in
\(0<\nu\le1\), with the same initial time and initial velocity.
Consequently, for every \(E\subset(0,1]\) accumulating at zero,
\begin{equation}\label{eq:dispersed-profile}
 \mathfrak D_E(f)=\limsup_{\substack{n\to\infty\\\nu\downarrow0,\ \nu\in E}}
 \frac{h\nu k_n^2}{(\alpha+\nu k_n^2)^2+\Omega_n^2}.
\end{equation}
The corresponding formula for averages, with the same observation
interval for all \(t\in[-L,L]\), is
\begin{equation}\label{eq:dispersed-average}
 \mathfrak A_{E,\rho}(f)
 =\limsup_{n,j\to\infty}
 \int_{-L}^L\frac{h\mu_je^t k_n^2}
 {(\alpha+\mu_je^t k_n^2)^2+\Omega_n^2}\,d\rho(t).
\end{equation}
Indeed, the errors in the comparison with the periodic response are
uniform in \(\nu\). Integrating before taking the supremum over
plateaus gives the upper bound, and the middle half of the \(n\)-th
plateau gives the lower bound. For each \(g\in\Sigma_f\) a single
sequence of translates converges weakly to \(g\) on every bounded
interval by \eqref{eq:ui}. Lower semicontinuity at each positive
viscosity and Fatou's lemma give the integrated upper bound on the hull.

\emph{Attainment in \eqref{eq:sharp-mean} and \eqref{eq:averaged-sampling}.}
For \(D=0\) take \(f=0\). Fix \(0<D\le M^2/(4\alpha)\) and put
\[
 h=M^2,\qquad a=\frac{h}{2D}-\alpha\ge\alpha,\qquad
 \Omega_n=\sqrt{a^2-\alpha^2},\qquad
 \beta=\frac{\alpha}{a+\alpha}=\frac{2\alpha D}{M^2}.
\]
Choose \(\xi_n\downarrow-\infty\) so that
\(\sup_j F_{\rho,\beta}(\xi_n-\log\mu_j)\to c_{E,\rho}(\beta)\)
and \(k_n^2=ae^{-\xi_n}\ge4\). For every \(\nu>0\),
\[
 \frac{h\nu k_n^2}{(\alpha+\nu k_n^2)^2+\Omega_n^2}
 =\frac{D}{\beta+(1-\beta)\cosh(\log\nu-\xi_n)} .
\]
Taking \(\nu=e^{\xi_n}\) in \eqref{eq:dispersed-profile} and using
\eqref{eq:dispersed-average}, we obtain
\[
 \mathfrak D_{(0,1]}(f)=D,\qquad
 \mathfrak A_{E,\rho}(f)\le D c_{E,\rho}(\beta).
\]
The opposite inequality follows from \eqref{eq:averaged-sampling}.
This includes \(D=M^2/(4\alpha)\), for which \(\Omega_n=0\).
With \(\rho=\delta_0\) we obtain equality in \eqref{eq:sharp-mean}.
For unbounded gaps the sampled average vanishes. For the solution starting
from rest at time zero, write \(u_{\nu_n}=U_{\nu_n,f}(\cdot,0)0\)
with \(\nu_n=e^{\xi_n}\).
The mean of \(D_{\nu_n}(u_{\nu_n}-v_{\nu_n,f})\) on
\([0,2^{n+1}]\) is \(o(1)\), hence also on its subinterval
\([s_n,s_n+T_n]\) of relative length \(1/4\). The mean of
\(D_{\nu_n}(v_{\nu_n,f})\) on that subinterval tends to \(D\).
Nonnegativity thus gives
\[
 \liminf_n\frac1{2^{n+1}}\int_0^{2^{n+1}}
 D_{\nu_n}\big(U_{\nu_n,f}(r,0)0\big)\,dr\ge D/4>0 .
\]

Finally,
\[
 0\le c_{E,\rho}(\beta)-c_{E,\rho}(0)
 \le \sup_z|F_{\rho,\beta}(z)-F_{\rho,0}(z)|
 \le \frac{\beta}{1-\beta}.
\]
Letting \(D\downarrow0\) at fixed \(M>0\) proves optimality of the
constant \(c_{E,\rho}(0)\), in particular of the factor in
\eqref{eq:sampling-defect}. The bound \(M\) can be arbitrarily small.

\emph{Realization of the dilation profiles.}
Fix a bounded continuous \(p>0\) satisfying \eqref{eq:grid-contact}
and \(0<c\le1/\|p\|_\infty\). At each point \(\lambda_i\) of a countable dense
subset of \((0,\infty)\), choose \(A_i,a_i,b_i\) as in \eqref{eq:grid-contact}.
Since \(0\in A_i\), maximizing \(r/(a_i+b_i r^2)\) over \(r>0\)
gives \(2\sqrt{a_i b_i}\ge1/\|p\|_\infty\ge c\).
In \eqref{eq:dispersed-profile} take the squared amplitude \(h=2\alpha/c\)
and temporal frequencies \(\omega_i=(h^2a_ib_i-\alpha^2)^{1/2}\).
The resulting rational profiles are
\[
 F_i(\lambda)=\frac{h^2\lambda b_i}{(\alpha+h\lambda b_i)^2+\omega_i^2}
             =\frac{\lambda}{a_i+b_i\lambda^2+c\lambda}.
\]
Write \(p_c=p/(1+cp)\).
Choose \(i=i(n)\) so that every index recurs infinitely often.
For \(\lambda\in[1/n,n]\), \(F_i(\lambda e^t)\le1/n\) whenever
\(|t|>R_n\), for some \(R_n\) depending on \(n,i\), since \(F_i(r)\to0\) as \(r\downarrow0\) and as \(r\to\infty\). Select the base point \(\delta_n\in E\) along a
sequence defining \(A_i\), small enough that \(k_n^2=hb_i/\delta_n\) gives \(k_n\ge n+2\) and such that
every \(t\in\log(E/\delta_n)\cap[-R_n,R_n]\) has distance at most
\(1/n\) from \(A_i\). Require also \(\delta_n<\min(1/n,\delta_{n-1})\) for \(n\ge2\).
Since \(|dF_i(e^t)/dt|\le F_i(e^t)\le\|p\|_\infty\), \eqref{eq:grid-contact} gives
\[
 \sup_{\delta\in E}F_i(\lambda\delta/\delta_n)
       \le p_c(\lambda)+(1+\|p\|_\infty)/n\qquad (1/n\le\lambda\le n).
\]
Take \(\Omega_n=\omega_{i(n)}\). For each \(\lambda>0\),
\eqref{eq:dispersed-profile} gives
\[
 d_{E,f}(\lambda)=\limsup_{\substack{n\to\infty\\\delta\to0,\ \delta\in E}}
                  F_{i(n)}(\lambda\delta/\delta_n)\le p_c(\lambda).
\] Taking
\(\delta=\delta_n\) along the subsequences \(i(n)=i\) gives equality
at \(\lambda_i\). Continuity of \(d_{E,f}\) and \(p_c\) gives equality
throughout \((0,\infty)\). For \(c=2\alpha/M^2\) the normalization of
the force gives \(\sup_t\|f(t)\|_H\le M\), proving the exact
characterization under \eqref{eq:tail-budget}.
Since \(\|p-p_c\|_\infty\le c\|p\|_\infty^2\), letting \(c\downarrow0\)
gives uniform approximation of \(p\) by the profiles \(d_{E,f}\).

In particular, if \(\{0\}\in\mathcal L_E\), condition \eqref{eq:grid-contact}
is equivalent to concavity of \(G(x)=\sqrt x/p(\sqrt x)\). Supporting
lines \(a+bx\) give the required contacts, and conversely the contacts
give \(G\) as their pointwise infimum. For bounded positive \(p\), each
supporting line satisfies \(2\sqrt{ab}\ge1/\sup p\), with \(a,b>0\).
For \(E=\{\mu_j\}\) with \(\mu_j\downarrow0\), one has
\(\{0\}\in\mathcal L_E\) precisely when both neighboring ratios tend to
infinity along the same subsequence of indices. To see that this is
necessary for concavity alone to suffice,
test \(p(\lambda)=\lambda/(1+\lambda^2)\). An affine majorant of
\(1+x\) touching at an interior point must equal \(1+x\) everywhere.
Then \eqref{eq:grid-contact} at \(v=1\) forces \(A=\{0\}\), since for
\(t\ne0\) its inequality fails at \(\lambda=e^{-t}\). For \(E=\{q_*^{-j}\}\), \(q_*>1\), one has
\(\mathcal L_E=\{(\log q_*)\mathbb Z\}\). Shifting the index by one
gives \(p(q_*\lambda)=p(\lambda)\). Conversely,
this periodicity and concavity imply \eqref{eq:grid-contact}.

\emph{Sampling across unbounded viscosity ratios.}
Suppose \(\mu_j\downarrow0\) and choose \(p_n\uparrow\infty\) with
\(\mu_{p_n}/\mu_{p_n+1}\to\infty\). Use the stationary profiles
\eqref{eq:profile}, \eqref{eq:stationary-packet} with \(c_n=0\) and
\[
 k_n=(\mu_{p_n}\mu_{p_n+1})^{-1/4},\qquad \varepsilon_n=k_n^{-2}.
\]
Then for every sampled index \(j\),
\[
 \max\{k_n\sqrt{\mu_j},(k_n\sqrt{\mu_j})^{-1}\}
             \ge(\mu_{p_n}/\mu_{p_n+1})^{1/4}.
\]
Choose successive starting times \(t_1>4\), \(t_n>4t_{n-1}\)
for \(n\ge2\), with \(t_n\ge n(1+|\log k_n|)+4\).
Multiply \(f_n\) in \eqref{eq:stationary-packet} by a smooth cutoff
supported in \([t_n,2t_n]\), equal to one on
\([t_n+1,2t_n-1]\), and sum the pulses. The force is smooth,
\(\sup_t\|f(t)\|_H\le C\lambda_0\), and \(\lambda_0>0\) can be chosen
arbitrarily small.

For fixed \(0<a<b\), let \(Q_j\) project onto
\(a/\sqrt{\mu_j}<|\xi_2|\le b/\sqrt{\mu_j}\). Then
\[
 \sup_t\|Q_j\operatorname{curl}f(t)\|_2\longrightarrow0 .
\]
Indeed the Fourier amplitudes of the linear terms in
\(\operatorname{curl}f_n\) are translates of fixed Schwartz
functions by \(\pm k_n e_2\), with uniformly bounded coefficients.
For large \(n\) the distance from either center to this band is
at least \(c_{a,b}(k_n+\mu_j^{-1/2})\) for every \(j\), by the
viscosity ratio bound. Each fixed \(n\) contributes a vanishing
high-frequency tail as \(j\to\infty\). The quadratic terms tend to zero
in \(H\) by \eqref{eq:nonlin}. At each time only one pulse contributes.

In \eqref{eq:cornerdef} take \(\varepsilon=\mu_j\), \(G_i=0\) and
\(r_i=P_R^{\rm h}\Delta_i^{\rm v}\operatorname{curl}f\) for the
finitely many bands \(k\le i<l\) used there. These bands are contained
in the band of \(Q_j\) with \(a=\delta/2,\ b=2\Lambda\).
For \(A>\sup_t\|f(t)\|_H\) the term \(\tau_L(A)\) is zero. First
choose \(L\) large, then \(\delta\) small and \(R,\Lambda\) large.
The last sum in \eqref{eq:cornerdef} tends to zero as \(j\to\infty\)
uniformly over translates and observation times \(b_0\ge s+L+1\).
The uniform energy bound on the initial segment and weak lower
semicontinuity as in \eqref{eq:weak-traces} give \eqref{eq:mean}
and \eqref{eq:late} along \(\mu_j\) on the hull. The common bound on
complete trajectories gives \eqref{eq:complete-limit} along the same
sequence.

At \(\varepsilon_n\), with initial time and velocity zero,
\eqref{eq:bound} and \eqref{eq:track} give
\(k_n\|u_{\varepsilon_n}(t)-v_n\|_2
 \le C k_n e^{-\alpha(t_n/2-1)/2}\to0\)
uniformly on \([3t_n/2,2t_n-1]\). By \eqref{eq:test}, the vertical
enstrophy dissipation there is bounded below almost everywhere by
\(c_\chi\lambda_0^2>0\). Thus \eqref{eq:positive} holds for \(T_n=2t_n\).

\hypertarget{ex:translating}{}
\emph{A translating force.}
Fix \(\varepsilon_*\in[0,1]\), \(c\ne0\), and a nonzero solenoidal
\(V\in C_c^\infty(\R^2;\R^2)\). Write \(\tau_y v(x)=v(x-y)\).
Set \(f(t)=\tau_{ct e_1}\Phi\), where
\[
 \Phi=-c\partial_1V+\alpha V-\eta\partial_1^2V-\varepsilon_*\partial_2^2V
             +\mathbb P((V\cdot\nabla)V).
\]
All vertical frequency tails of \(\operatorname{curl}f\) have the same
norm as those of \(\operatorname{curl}\Phi\), so \eqref{eq:shell} holds
with \(M_1\). At viscosity \(\varepsilon_*\) the exact solution from
\(V\) is \(\tau_{ct e_1}V\). As \(t\to\infty\) it converges weakly to zero
in \(H\), while its norm equals \(\|V\|_H>0\). A compact set attracting
this orbit would give a strongly convergent subsequence. Moreover
\((\Phi,V)_{L^2}=\alpha\|V\|_2^2+\eta\|\partial_1V\|_2^2+
\varepsilon_*\|\partial_2V\|_2^2>0\).
Thus \(\Phi\ne0\) and \(\|P_W f(t)\|_H\to0\) for every finite-dimensional
subspace \(W\subset H\), proving that \eqref{eq:meanforce} fails.

\hypertarget{ex:kinetic}{}
\emph{The time-decay condition in Theorem~\ref{th:mean}\textup{(iii)}.}
Choose real Schwartz functions \(\phi_n\) with \(\|\phi_n\|_2=1\)
supported in Fourier space in \(\{|\xi_1|\le1,\
2^n<|\xi_2|<2^{n+1}\}\). Let \(\theta_n\) be a smooth cutoff supported
in \([2^n,2^{n+1}]\), identically one except on two unit ramps with
uniformly bounded derivatives. Prescribe
\[
 G(t)=\sum_{n\ge2}2^{-n}\theta_n(t)\sin(2^nt)\phi_n,\qquad
 \operatorname{curl}f=\partial_tG .
\]
Recover \(f\) by solenoidal Biot--Savart inversion. On the \(n\)-th
interval \(\|f\|_H+\|\partial_2G\|_2\le C\) and
\(\|f\|_2+\|G\|_2+\|\partial_1G\|_2\le C2^{-n}\). Thus
\eqref{eq:kinetic} holds with \(q_\omega=0\). On the middle half of the same
interval the \(n\)-th time-smoothed band \eqref{eq:filtered} differs in
\(L^2_x\) from
\(e^{-1}\cos(2^nt)(1-\partial_1^2)^{-1/2}\phi_n\) by \(o(1)\)
uniformly in \(t\). The error is bounded by a constant times the
Gaussian mass at distances at least \(2^{n-2}-1\), on time scale
\(2^{-n}\). The spatial factor has norm at least \(1/\sqrt{2}\).
Averaging over the middle half gives a positive lower bound independent
of \(n\). The interval length tends to infinity. Thus \eqref{eq:shell} fails
even with \(M_\infty\).

\hypertarget{ex:localprimitive}{}
\emph{The local primitive condition in Theorem~\ref{th:mean}\textup{(ii)}.}
Fix a nonzero solenoidal Schwartz force \(f_*\) supported in
\(\{|\xi|\le1\}\) in Fourier space. For \(n\ge2\) put \(k_n=2^n\),
choose any \(1\le\omega_n=o(k_n)\) with \(\omega_n\to\infty\),
and take \(d_n=k_n^2\). Let \(\phi_n\) be the \(L^2\)-normalization of
\(d_n^{-1}\phi(x/d_n)\cos(3k_nx_2/2)\), where \(\phi\) is a nonzero
real Schwartz function with Fourier support in the unit ball.
The two shifted Fourier supports are disjoint. Thus
\(\Delta_n^{\rm v}\phi_n=\phi_n\), \(|\xi_1|\le d_n^{-1}\) on its support,
and \(\|\partial_2\phi_n\|_\infty\le C k_n/d_n\).
With the unit-ramp cutoffs \(\theta_n\) supported in
\([2^n,2^{n+1}]\) and equal to one on \([2^n+1,2^{n+1}-1]\), prescribe
\[
 \operatorname{curl}(f-f_*)=\partial_t\sum_{n\ge2}G_n,\qquad
 G_n(t)=\omega_n^{-1}\theta_n(t)\sin(\omega_nt)\phi_n .
\]
Solenoidal Biot--Savart inversion gives a smooth force bounded in \(H\).
For fixed \(R>0\), \(P_R^{\rm h}G_n=G_n\) for large \(n\).
By construction,
\(\|G_n\|_{L^\infty_t L^2_x}\le\omega_n^{-1}\) and
\(\|\partial_2G_n\|_{L^\infty_t L^2_{\rm uloc}}\le Ck_n/(\omega_n d_n)\).
This proves \eqref{eq:localprimitive} with \(r_j=0\) for large \(j\).
The supports of \(f_*\) and \(f-f_*\) are disjoint in Fourier space,
so \(\|f(t)\|_2\ge\|f_*\|_2>0\) and \eqref{eq:kinetic} fails.
On the middle half of \([2^n,2^{n+1}]\), the \(n\)-th time-smoothed
band \eqref{eq:filtered} differs in \(L^2\), uniformly in \(t\), by
\(o(1)\) from
\(e^{-(\omega_n/k_n)^2}\cos(\omega_nt)(1-\partial_1^2)^{-1/2}\phi_n\),
by the Gaussian tail bound. The spatial factor has norm tending to one,
and the average of \(|\cos(\omega_nt)|\) over this interval tends to
\(2/\pi\). Thus \eqref{eq:shell} fails even with \(M_\infty\).

Let \(F\) be the solenoidal Biot--Savart velocity with
\(\operatorname{curl}F=\sum_{n\ge n_0}G_n\). Its \(H\) norm is bounded by
\(C\sup_{n\ge n_0}\omega_n^{-1}\), and its curl satisfies the local
derivative bound \(C\sup_{n\ge n_0}k_n/(\omega_nd_n)\).
For fixed \(R>0\), choose \(n_0\) large enough that \(d_n^{-1}\le R\)
for all \(n\ge n_0\). Then \(P_R^{\rm h}F=F\).
The range of \(P_R^{\rm h}f-\partial_tF\) lies in a bounded subset
of the span of \(P_R^{\rm h}f_*\) and the Biot--Savart velocities
associated with \(P_R^{\rm h}\phi_n\), \(n<n_0\).
This proves \eqref{eq:attractor-local}.
To test \eqref{eq:primitive}, fix \(R=1\) and a unit interval in the
\(n\)-th plateau. Pair \(\Delta_n^{\rm v}\operatorname{curl}P_1^{\rm h} f\) with
\(\phi_n\cos(\omega_n t)\) and integrate. The result tends to \(1/2\).
For any \(q\) satisfying \eqref{eq:spatial},
\(M_1(\|\Delta_n^{\rm v}\operatorname{curl}q\|_2)\to0\) by finite-dimensional
approximation. If \(P_1^{\rm h}f=q+\partial_t\widetilde F\) with
\(\widetilde F\in L^\infty(\R;H^2)\), integration by parts in time
bounds the contribution of \(\partial_t\widetilde F\) by
\(C(1+\omega_n)k_n^{-1}\|\widetilde F\|_{L^\infty H^2}\to0\).
This contradiction proves failure of \eqref{eq:primitive}.

\emph{Sharp mean bounds with isolated rough intervals.}
In \eqref{eq:stationary-packet} choose \(k_{n+1}=k_n^6\), \(k_1\ge4\).
Translate the same fixed cutoff \(\beta\) to \(a_n=k_n\). On \([k_n^4,2k_n^4]\) add a second force equal on
\([k_n^4+1,2k_n^4-1]\) to
\[
 \alpha V-\eta\partial_1^2 V+\mathbb P((V\cdot\nabla)V),
\]
with smooth unit ramps. Choose a nonzero solenoidal
\(V\in C_c^\infty(\R^2;\R^2)\) and \(\lambda_0\) sufficiently small
that \(\|\nabla V\|_\infty<\alpha/2\) and \(\kappa<\alpha\) in
Theorem~\ref{th:rate}. The second forcing contributes at most
\(C N\delta^2\) to \eqref{eq:mean-modulus}. Each pulse at \(a_n\) contributes at
most \(C\min(1,\delta k_n)^2\), since
\(\|f_n\|_H+k_n^{-1}\|f_n\|_{H^2}\le C\). The sum over \(k_n\le\delta^{-1}\) is \(O(1)\). Consecutive centers with
\(k_n>\delta^{-1}\) are separated by at least \(c\delta^{-2}\).
The contribution from the remaining indices is therefore \(O(1+N\delta^2)\), proving
\eqref{eq:mean-modulus} with \(\sigma=1\).

Take initial time and datum zero throughout. The unforced gap before
\(a_n-1\) has length at least \(k_n/2\) for all sufficiently large
\(n\), since \(2k_{n-1}^4=o(k_n)\). The unforced kinetic energy bound on this gap and \eqref{eq:track} on
the interval of stationary forcing again give \eqref{eq:sparse-unit}. Thus, with \(T_n=k_n+L\), the mean is at least
\(c/T_n\) for some \(c>0\) and all sufficiently large \(n\), while \(\varepsilon_n=k_n^{-2}=o(T_n^{-1})\).
On the second plateau the difference from \(V\) obeys the
\(L^2\) estimate \eqref{eq:track} with additional source
\(\varepsilon_n\partial_2^2V\). In particular,
\[
 \|u(t)-V\|_2\le C_B e^{-\alpha(t-k_n^4-1)/2}
                         +2\varepsilon_n\|\partial_2^2V\|_2/\alpha .
\]
Since \(V\ne0\) is compactly supported, \(\|\partial_2 V\|_2>0\).
Integration by parts gives
\[
 \|\partial_2u\|_2\|\partial_2V\|_2
 \ge \|\partial_2V\|_2^2-\|u-V\|_2\|\partial_2^2V\|_2 .
\]
Thus \(D_{\varepsilon_n}(u)\ge c_V\varepsilon_n\) after a fixed waiting
time, for all sufficiently large \(n\).
Since the second plateau occupies a positive fraction of
\([0,2k_n^4]\), its mean is at least \(c'_V\varepsilon_n\), while
\((2k_n^4)^{-1}=o(\varepsilon_n)\).

\emph{Optimality of the rate in Theorem~\ref{th:rate}.}
Fix \(0<\sigma\le1\). In \eqref{eq:profile} set \(c_n=0\) and replace
\(\lambda_0\) by \(\lambda_0 k_n^{-\sigma}\). For the stationary force
\(b_n\) given by \eqref{eq:stationary-packet}, one has
\[
 \|b_n\|_2\le C\lambda_0 k_n^{-1-\sigma},\quad
 \|b_n\|_H\le C\lambda_0 k_n^{-\sigma},\quad
 \|b_n\|_{H^2}\le C\lambda_0 k_n^{1-\sigma},\quad
 \|b_n\|_{H^{1+\sigma}}\le C\lambda_0 .
\]
Applying two spatial derivatives to \eqref{eq:stationary-packet} gives
the \(H^2\) bound by the component estimates preceding \eqref{eq:nonlin}.
Interpolation between \(H^1\) and \(H^2\) gives the \(H^{1+\sigma}\) bound.
Use smooth time cutoffs with unit ramps supported in \([k_n^4,2k_n^4]\),
equal to one on \([k_n^4+1,2k_n^4-1]\). On these intervals use the
forces \(b_n\), multiplied by their cutoffs, and set \(f=0\) elsewhere.
Thus \(f\in C_0(\R;H)\), \(K\le C\lambda_0\) and
\(\Omega_f(\delta)\le C\lambda_0\delta^\sigma\).
For the solution from zero, \eqref{eq:bound} and \eqref{eq:track}
give \(\|u-v_n\|_2\le C\lambda_0 e^{-\alpha(t-k_n^4-1)/2}\) on the plateau.
For \(t\ge k_n^4+1+[2(2+\sigma)/\alpha]\log k_n\),
\(k_n\|u-v_n\|_2=o(\lambda_0 k_n^{-\sigma})\). Applying \eqref{eq:test}
with amplitude \(\lambda_0 k_n^{-\sigma}\) gives
\[
 D_{\varepsilon_n}(u)\ge c\lambda_0^2\varepsilon_n^\sigma
       \qquad (3k_n^4/2\le t\le 2k_n^4-1)
\]
almost everywhere for large \(n\). In \eqref{eq:rates}, take
\(a=3k_n^4/2\) and \(T=2k_n^4\). Then \(e^{-2\alpha a}\) and
\(T^{-1}\) are both \(o(\varepsilon_n^\sigma)\).

\emph{The counterexample in Theorem~\ref{th:primitive}\textup{(ii)}.}
Use \eqref{eq:profile} with \(c_n=0\), \(k_n=2^{n^2}\) and
\(\|\nabla v_n\|_\infty\le\alpha/2\). On \([2^n,2^{n+1}]\), \(n\ge2\), set
\[
 f(t)=\theta_n(t)
 \bigl(\alpha v_n-\eta\partial_1^2v_n+\mathbb P((v_n\cdot\nabla)v_n)\bigr),
\]
where \(\theta_n\) is smooth, supported in the interior of the interval,
and equals one on \([2^n+1,2^{n+1}-1]\), with \(0\le\theta_n\le1\).
Set \(f=0\) elsewhere. By \eqref{eq:profile}--\eqref{eq:nonlin},
\(\|f(t)\|_2\le C\lambda_0/k_n\) and \(\|f(t)\|_H\le C\lambda_0\)
on the \(n\)-th interval. Choose \(\lambda_0>0\) so that \(C\lambda_0\le r_0\). Interpolation and
\(\sum_n2^n k_n^{\sigma-1}<\infty\) give \eqref{eq:small}.
For \(0\le\sigma<1\), \(f(\cdot+h_j)\to0\) locally uniformly in
\(H^\sigma\) if \(|h_j|\to\infty\), and \(f(\cdot+h_j)\to f(\cdot+h)\)
in that topology if \(h_j\to h\). Moreover,
\(a\mapsto\int_a^{a+\tau} f(r)\,dr\) belongs to \(C_0(\R;L^2)\)
for every \(\tau>0\), which implies \eqref{eq:compact-averages}.

On \([2^n+1,2^{n+1}-1]\), \(v_n\) solves the stationary equation at
zero vertical viscosity. For \(u_\nu(t)=U_{\nu,f}(t,0)0\),
testing the difference equation by \(u_\nu-v_n\) as in \eqref{eq:track}
gives
\[
 \frac{d}{dt}\|u_\nu-v_n\|_2+\frac{\alpha}{2}\|u_\nu-v_n\|_2
 \le \nu\|\partial_2^2v_n\|_2\le C\nu\lambda_0 k_n .
\]
One obtains the norm inequality by regularizing the norm at zero.
By \eqref{eq:bound} the norm at the left endpoint is at most \(C\lambda_0\).
Consequently, for \(0\le\nu\le1\) and \(3\cdot2^{n-1}\le t\le2^{n+1}-1\),
\begin{equation}\label{eq:stationary-comparison}
 k_n\|u_\nu(t)-v_n\|_2
 \le C\lambda_0\bigl(k_n e^{-\alpha(2^{n-1}-1)/2}+\nu k_n^2\bigr).
\end{equation}
Choose \(\delta\in(0,1)\) so that the contribution of \(C\delta\lambda_0\)
in \eqref{eq:test} is less than \(\lambda_0\|\chi\|_2^2/8\), and take \(\nu_n=\delta k_n^{-2}\).
The pairing estimate \eqref{eq:test} applies at viscosity \(\nu_n\)
by \eqref{eq:profile-est} and spatial integration by parts.
Combining it with \eqref{eq:stationary-comparison} gives
\[
 \nu_n\|\partial_2\operatorname{curl}u_{\nu_n}(t)\|_2^2
 \ge c\delta\lambda_0^2
\]
almost everywhere on this interval for all large \(n\).
Its length divided by \(2^{n+1}\) tends to \(1/4\), giving
\eqref{eq:positive} along the pairs \((\nu_n,2^{n+1})\).
At \(\nu=0\), \eqref{eq:stationary-comparison} gives
\(k_n\|u_0(t_n)-v_n\|_2\to0\), \(t_n=3\cdot2^{n-1}\).
Thus \(u_0(t_n)\to0\) in \(L^2\), whereas
\[
 (\operatorname{curl}u_0(t_n),\operatorname{curl}v_n)_{L^2}
 =\|\operatorname{curl}v_n\|_2^2
   +O\!\left(k_n\lambda_0\|u_0(t_n)-v_n\|_2\right)
 \longrightarrow \lambda_0^2\|\chi\|_2^2/2
\]
by \eqref{eq:profile}. Since \(\|\operatorname{curl}v_n\|_2\) is bounded,
\((u_0(t_n))\) has no strongly convergent subsequence in \(H\).

For later use, let \(f\) satisfy \eqref{eq:small} and
\(u_\varepsilon=U_{\varepsilon,f}(\cdot,0)0\). For fixed
\(0<\varepsilon\le1\), Cauchy--Schwarz and Young's inequality give
\[
 2|(f,u_\varepsilon)_H|
 =2|(f,(1-\Delta)u_\varepsilon)_{L^2}|
 \le \alpha\|u_\varepsilon\|_H^2
 +\eta\|\partial_1u_\varepsilon\|_H^2+D_\varepsilon(u_\varepsilon)
 +C_{\alpha,\eta,\varepsilon}\|f\|_2^2 .
\]
Thus the differential form of \eqref{eq:energy} gives
\begin{equation}\label{eq:fixed-viscosity-decay}
 \frac{d}{dt}\|u_\varepsilon\|_H^2+\alpha\|u_\varepsilon\|_H^2
       +D_\varepsilon(u_\varepsilon)\le C_{\alpha,\eta,\varepsilon}\|f\|_2^2 .
\end{equation}
By \eqref{eq:small}, \(\|f\|_2^2\in L^1(0,\infty)\).
Integration gives \(\int_0^\infty D_\varepsilon(u_\varepsilon)\,dr<\infty\),
and the convolution of \(\|f\|_2^2\) with
\(e^{-\alpha t}\mathbf1_{\{t\ge0\}}\) tends to zero as \(t\to\infty\).
Consequently \(u_\varepsilon(t)\to0\) in \(H\). For fixed \(T>0\) the
finite-time assertion of Theorem~\ref{th:mean} gives
\(\int_0^T D_\varepsilon(u_\varepsilon)\,dr\to0\) as
\(\varepsilon\downarrow0\). These bounds prove \eqref{eq:iterated-zero}
for every \(f\) satisfying \eqref{eq:small}.

For the force constructed from the stationary fields \(v_n\),
\(f=0\) on \((-\infty,0]\). Extending \(u_0\) by zero on this half-line
gives a bounded complete trajectory. For bounded \(B\subset H\), \eqref{eq:bound} gives
\(\sup_{x\in B}\|U_{0,f}(t,s)x\|_H
\le e^{-\alpha(t-s)}\sup_{x\in B}\|x\|_H\) for \(s\le t\le0\).
For \(t>0\), first apply this estimate at zero and then use continuity of
\(U_{0,f}(t,0)\) at zero in \(H\) from Theorem~\ref{th:mean}.
By the process identity,
\[
 \lim_{s\to-\infty}\sup_{x\in B}
       \|U_{0,f}(t,s)x-u_0(t)\|_H=0 .
\]
The family \(\{\{u_0(t)\}\}_{t\in\R}\) is invariant. Every closed pullback-attracting
family contains \(u_0(t)\) in its section at \(t\), since
\(U_{0,f}(t,s)0=u_0(t)\) for \(s<\min(0,t)\). This proves minimality.

\emph{Compactness at one averaging length.}
Fix \(\tau>0\) and a nonzero solenoidal \(\phi\in C_c^\infty(\R^2;\R^2)\).
For \(y(t)=(1+t^2)^{1/4}\), let
\(f(t,x)=\sin(2\pi t/\tau)\phi(x-y(t)e_1)\).
Since \(y'(t)\to0\) at both infinities, translation continuity gives
\[
 \left\|\int_t^{t+\tau} f(r)\,dr\right\|_H
 \le\tau\sup_{0\le h\le\tau}
 \|\phi(\cdot-y(t+h)e_1)-\phi(\cdot-y(t)e_1)\|_H\longrightarrow0 .
\]
Hence the range for length \(\tau\) is relatively compact. For
\(t_n=n\tau\) the integral on \([t_n,t_n+\tau/2]\) differs in \(H\)
from \((\tau/\pi)\phi(\cdot-y(t_n)e_1)\) by \(o(1)\).
As \(y(t_n)\to\infty\), the translates of \(\phi\) converge weakly
to zero in \(H^{-1}\) and have constant positive norm. Thus
\eqref{eq:compact-averages} holds at length \(\tau\) and fails at
length \(\tau/2\).

\emph{Rapidly oscillating forcing for Theorem~\ref{th:primitive}.}
Take \(c_n=0\) in \eqref{eq:profile} and set
\(\phi_n=v_n/\|v_n\|_H\) for large \(n\). Then
\(\|\phi_n\|_H=1\) and \(\phi_n\rightharpoonup0\) in \(H\).
Fix \(\beta_0\in C_c^\infty((0,3))\) equal to one on \([1,2]\),
and let \(\omega_n\) be positive integer multiples of \(2\pi\)
with \(\omega_n\ge 2^n(1+\|\phi_n\|_{H^2})\). Define \(f=\partial_t F\) by
\[
 F(t)=\sum_n\omega_n^{-1}\beta_0(t-4n)\sin(\omega_n(t-4n))\phi_n .
\]
The disjoint supports give \(\sup_t\|f(t)\|_H<\infty\).
Split \(F=F_{<N}+F_{\ge N}\) at \(n=N\).
In \eqref{eq:primitive} take \(q=P_R^{\rm h}\partial_tF_{<N}\)
and use \(P_R^{\rm h}F_{\ge N}\) as the primitive.
The range of \(q\) is bounded and finite-dimensional, and
\(\|P_R^{\rm h}F_{\ge N}\|_{L^\infty H^2}\le 2^{-N}\|\beta_0\|_\infty\). On \([4n+1,4n+2]\),
\[
 \int_{4n+1}^{4n+2}\|(1-P_V)f(t)\|_H\,dt
       =\tfrac{2}{\pi}\|(1-P_V)\phi_n\|_H\longrightarrow\tfrac{2}{\pi}
\]
for every finite-dimensional subspace \(V\subset H\). This gives failure of
\eqref{eq:spatial} and a lower bound \(1/(2\pi)\) in the
long-time upper mean in \eqref{eq:meanforce}.

\begin{proof}[Proof of Theorem~\ref{th:sharp}]
We first prove part \textup{(ii)}, using the traveling fields in
\eqref{eq:profile}. The resulting force formula is also used in
parts \textup{(i)} and \textup{(iii)}.
Let \(U_*\in C_c^\infty(\R^2;\R^2)\) be solenoidal and equal to \(e_2\)
on a neighborhood of \(\operatorname{supp}\chi\). For example, take
\(U_*=\nabla^\perp(-x_1\zeta)\), with a smooth compactly supported
\(\zeta\) equal to one on that neighborhood. Given \(c_n\), set
\(U_n=c_n U_*\) and \(V_n=U_n+v_n(t)\)
with \(v_n\) from \eqref{eq:profile}. Define \(f_n(t)\) by substituting
\(V_n(t)\) in \eqref{eq:ns} at viscosity \(\varepsilon_n\). Since
\(v_n\cdot\nabla U_n=0\) and \(U_n\cdot\nabla v_n=c_n\partial_2v_n\),
\begin{align}
 f_n&=\alpha U_n-\eta\partial_1^2U_n-\varepsilon_n\partial_2^2U_n
       +\mathbb P((U_n\cdot\nabla)U_n)
       +L_n+\mathbb P((v_n\cdot\nabla)v_n),\label{eq:travel-force}\\
 L_n&=(\partial_t+c_n\partial_2)v_n+\alpha v_n
                    -\eta\partial_1^2v_n-\varepsilon_n\partial_2^2v_n.
 \notag
\end{align}
On the stream function the operator \(\partial_t+c_n\partial_2\) differentiates the cutoff
in \eqref{eq:profile} and annihilates its oscillatory factor.
The coefficients of \(\sin(c_n k_nt)\) and \(\cos(c_n k_nt)\) in \(L_n\)
have \(L^2\) norm \(O(\lambda_0/k_n)\) and \(H^j\) norm
\(O(\lambda_0 k_n^{j-1})\) for \(j=1,2\).
For part \textup{(ii)}, take \(c_n=\gamma2^{-2n}\), \(\gamma>0\), and
let \(W_n\) be the zero-mean periodic time primitive of \(L_n\).
Division by the temporal frequency \(c_n k_n\) and Sobolev interpolation give
\begin{equation}\label{eq:Wn}
 \sup_t\|W_n(t)\|_{H^\sigma}\le C_\sigma\lambda_0 c_n^{-1}k_n^{\sigma-2}
   \longrightarrow0 \qquad(0\le \sigma<2).
\end{equation}
Decrease \(\lambda_0,\gamma>0\) so that \(\|f_n\|_{L^\infty H}\le r_0\)
and \(\|\nabla V_n\|_{L^\infty_{t,x}}\le\alpha/2\), using
\eqref{eq:profile-est}, \eqref{eq:nonlin} and \eqref{eq:travel-force}.

\emph{Part \textup{(ii)}. Regularity of the time primitive.}
Under \eqref{eq:radial-weight},
\(1+r^2\le C_m m(r)\), so Theorem~\ref{th:primitive} applies with
primitive bound \(C_m d\). Otherwise choose \(k\to\infty\) with
\(m(2k)/k^2\to0\). At speed \(c_n=\gamma2^{-2n}\) and carrier \(k\)
let \(W_n,Z_n\) be the single-frequency primitives of \(L_n,v_n\),
respectively. Uniformly in time, for each \(N>0\),
\[
 c_n(\|W_n\|_{H_m}+\|Z_n\|_{H_m})
 \le C m(2k)k^{-2}+C_{J,N}k^{-N}.
\]
On \(|\xi|\le2k\) both \(L^2\) norms are bounded by \(C c_n^{-1}k^{-2}\).
On \(|\xi|>2k\), the Fourier transforms of \(c_nW_n,c_nZ_n\) are finite
sums of translates by \(\pm k e_2\) of fixed Schwartz functions with
bounded coefficients, and \(|\xi\mp k e_2|\ge|\xi|/2\).
In this construction replace the original carriers by increasing
\(k_n\ge2^{n^2}\) so that
\(\sup_t(\|W_n\|_{H_m}+\|Z_n\|_{H_m})\le2^{-n}\).
Both primitives also satisfy \eqref{eq:Wn}.

On \(I_n=[2^n,2^{n+1}]\), \(n\ge3\), choose smooth cutoffs
\(0\le b_n,\theta_n\le1\) supported in \(I_n\), with \(b_n=1\)
on \(\operatorname{supp}\theta_n\) and \(\theta_n=1\) on
\([2^n+2,2^{n+1}-2]\). Use fixed unit ramps, so their first two
derivatives are uniformly bounded. The force \(p_n\) for the prescribed velocity \(V=b_n U_n+\theta_n v_n\) at viscosity \(k_n^{-2}\) is
\begin{align*}
 p_n={}&b_n' U_n+b_n(\alpha-\eta\partial_1^2-\varepsilon_n\partial_2^2)U_n
      +b_n^2\mathbb P((U_n\cdot\nabla)U_n)\\
     &+\theta_n L_n+\theta_n'v_n+\theta_n^2\mathbb P((v_n\cdot\nabla)v_n),\\
 \theta_n L_n+\theta_n'v_n={}&
 \partial_t(\theta_nW_n+\theta_n'Z_n)-\theta_n'W_n-\theta_n''Z_n .
\end{align*}
For any \(y_n\in\R^2\), the force
\(f=\sum_n\tau_{y_n}p_n\) satisfies \eqref{eq:small}, since
\(\sup_{I_n}\|p_n\|_{H^\sigma}\le C_\sigma(c_n+k_n^{\sigma-1})\)
for \(0\le\sigma<1\) and \(\sup_n\|p_n\|_{L^\infty H}\le C(\gamma+\lambda_0)\)
by \eqref{eq:profile-est}, \eqref{eq:nonlin} and \eqref{eq:travel-force}.
Decrease \(\lambda_0,\gamma\) further so that \(C(\gamma+\lambda_0)\le r_0\).
The difference
\(f-\partial_t\sum_n\tau_{y_n}(\theta_nW_n+\theta_n'Z_n)\)
belongs to \(C_0(\R;H)\) by \eqref{eq:nonlin} and \eqref{eq:Wn} with \(\sigma=1\).
Translations preserve the primitive bounds. Apply \(P_R^{\rm h}\) and
include the \(C_0(\R;H)\) residual and sufficiently many initial
differentiated pulses in \(q\). The remaining primitive is arbitrarily
small in \(H_m\) and in each \(H^\sigma\), \(\sigma<2\), giving
\eqref{eq:primitive}.

Choose \(y_n\) inductively. At \(\varepsilon_n=k_n^{-2}\), let \(w\)
be the solution from zero forced only by the pulses with index \(j<n\). It is unforced on \(I_n\). For the solution \(u\) including the \(n\)-th
pulse at \(y\), the difference \(e=u-w-\tau_y V\) is zero at \(2^n\)
by uniqueness. The \(L^2\) contraction of the Leray projection gives
\[
 \|\mathbb P((w\cdot\nabla)\tau_yV+(\tau_yV\cdot\nabla)w)\|_2
 \le C_n\|w\|_{H^1(B_{R_0}+y)},
\]
where a fixed ball \(B_{R_0}\) contains the supports of \(U_*\) and \(\chi\).
Testing the difference equation by \(e\), use
\(\|\nabla w\|_2\|e\|_4^2\le
 \tfrac12\min(\eta,\varepsilon_n)\|\nabla e\|_2^2+
 C_n\|\nabla w\|_2^2\|e\|_2^2\) and
\(\|\nabla V\|_\infty\|e\|_2^2\). Gronwall's inequality yields
\[
 \|e\|_{C(I_n;L^2)}\le C_n\sup_{I_n}\|w\|_{H^1(B_{R_0}+y)}
 \longrightarrow0\qquad (|y|\to\infty).
\]
Here \(w(I_n)\) is compact in \(H^1\), and the constants are independent
of \(y\). On the plateau \(V=U_n+v_n\), with \(U_n\) constant on
\(\operatorname{supp}\chi\). Testing against \(\tau_y h_n\) as in
\eqref{eq:profile-est} gives
\[
 k_n^{-1}|(\partial_2\operatorname{curl}u,\tau_y h_n)|
 \ge c\lambda_0-C k_n
       \bigl(\|e\|_{C(I_n;L^2)}+\sup_{I_n}\|w\|_{L^2(B_{R_0}+y)}\bigr).
\]
Take \(y=y_n\) so that the right-hand side exceeds \(c\lambda_0/2\).
By uniqueness, this solution agrees on \(I_n\) with the solution for
the full force \(f\).
The plateau has length \(2^n-4\), hence \eqref{eq:positive} holds with
\(T_n=2^{n+1}\).

Taking \(m\equiv1\) gives the assertion for all \(0\le\sigma<2\)
with a single force. This force satisfies \eqref{eq:small}, so
\eqref{eq:fixed-viscosity-decay} and the finite-time convergence in
Theorem~\ref{th:mean} give \eqref{eq:iterated-zero}.

Finally fix \(\delta>0\) and a smooth compactly supported cutoff
\(\chi_0\) equal to one on the unit square. For each spatial translate,
multiplication by the cutoff is bounded on \(H^{-\delta}\), with a
translation-independent bound. Thus
\[
 \sup_y\|\chi_0(\cdot-y)\partial_2\operatorname{curl}F\|_{H^{-\delta}}
       \le C_\delta\|F\|_{H^{\max(1,2-\delta)}}.
\]
The supremum on the left is the \(H^{-\delta}_{\rm uloc}\) norm of
\(\partial_2\operatorname{curl}F\) associated with \(\chi_0\).
Horizontal projection is bounded in the global Sobolev norm on the
right. Taking \(\sigma=\max(1,2-\delta)<2\) gives \eqref{eq:attractor-local}
with \(H^{-\delta}_{\rm uloc}\) in place of \(L^2_{\rm uloc}\) for the
force constructed above, whereas \eqref{eq:positive} holds.

\emph{Part \textup{(i)}. Admissible time kernels.}
Set \(\phi_j=(1-\partial_1^2)^{-1/2}
\Delta_j^{\rm v}\operatorname{curl}f\), so \(M_1((\|\phi_j\|_2)_{j\ge0})\le K\).
If \(2^j\ell_j\to0\), then \(\|\Gamma-\Gamma*\varphi_{2^j\ell_j}\|_1\to0\) by
translation continuity and dominated convergence. In the second case
of \eqref{eq:kernel-threshold}, for each \(d>0\) and \(r>0\)
Wiener's Tauberian theorem \cite{Wiener} gives a finite linear
combination of point masses \(\beta\) such that
\(\|\Gamma-\beta*\varphi_r\|_1<d\). The same \(\beta\) works in a neighborhood
of \(r\), by continuity of dilations in \(L^1\). Near zero use
\(\beta=\Gamma(t)\,dt\). A finite covering of \([0,L+1]\) gives measures
\(\beta_j\) of uniformly bounded total variation with
\(\|\Gamma-\beta_j*\varphi_{2^j\ell_j}\|_1<d\) for all large \(j\).
When \(2^j\ell_j\to0\), one may take \(\beta_j=\Gamma(t)\,dt\)
for all sufficiently large \(j\).
Dilating by \(2^{-j}\), applying the triangle inequality and integrating
over translates of an interval gives, for all sufficiently large \(J\),
\[
 M\bigl((\|\Gamma_{2^{-j}}*\phi_j\|_2)_{j\ge J}\bigr)
 \le dK+\sup_j\|\beta_j\|_{\rm TV}
       M\bigl((\|\varphi_{\ell_j}*\phi_j\|_2)_{j\ge J}\bigr).
\]
First let \(J\to\infty\), then \(d\downarrow0\), and apply
Theorem~\ref{th:mean}\textup{(i)}. At \(\ell_j=2^{-j}\) take the normalized
indicators \(b_1,b_2\) of two centered intervals with irrational
length ratio. Their Fourier transforms have no common nonzero real
zero. The kernel \((b_1*b_1+b_2*b_2)/2\) has strictly positive Fourier
transform. If both individual averages vanish in the sense of
\eqref{eq:shell}, Fubini's theorem gives \eqref{eq:shell} for
 \((b_1*b_1+b_2*b_2)/2\) at scale \(2^{-j}\).

Suppose \eqref{eq:kernel-threshold} fails. Choose \(j_n\uparrow\infty\)
so that \(2^{j_n}\ell_{j_n}\to L\), and put \(k_n=3\cdot2^{j_n-1}\).
There exists \(c\ne0\) with
\(\widehat\varphi(c k_n\ell_{j_n})\to0\). For \(L=\infty\) this follows
from the Riemann--Lebesgue lemma. For finite \(L>0\) take
\(c=2\zeta_0/(3L)\), where \(\widehat\varphi(\zeta_0)=0\).
Real-valuedness gives the same limit at \(-c k_n\ell_{j_n}\).
Use \eqref{eq:profile} with \(c_n=c\) and \(\varepsilon_n=k_n^{-2}\).
Take a compactly supported smooth solenoidal \(U\) equal to \(ce_2\)
near \(\operatorname{supp}\chi\), with \(\|\nabla U\|_\infty<\alpha/4\).
Such a field is obtained by dilating a fixed solenoidal field equal to
\(ce_2\) near the origin. With \(\lambda_0\) sufficiently small,
\(\|\nabla(U+v_n)\|_\infty\le\alpha/2\).
Let \(f_n\) be the force defined by \eqref{eq:travel-force} with \(U_n=U\),
and put \(f=\sum_n\theta_n f_n\). Use disjoint smooth cutoffs
\(0\le\theta_n\le1\), equal to one on \([a_n,b_n]\), supported in
\([a_n-d_n,b_n+d_n]\), with \(\|\theta_n'\|_\infty\le C/d_n\).
First choose \(d_n\ge n(1+\ell_{j_n})\), then arrange the intervals in order
with \(a_n>d_n\) and \(b_n\ge 2a_n+(8/\alpha)\log k_n+2\).
The component bounds for \eqref{eq:travel-force} imply
\(\sup_t\|f(t)\|_H<\infty\).

The base-field terms in \eqref{eq:travel-force} lie in a bounded
subset of a fixed finite-dimensional subspace of \(H\). The quadratic terms in \(v_n\) tend
to zero in \(H\) by \eqref{eq:nonlin} and any finite sum of the cutoff quadratic terms has compact
range. Their projected curls thus vanish uniformly as \(j\to\infty\).
The two temporal coefficients of \(\operatorname{curl}L_n\) at
frequencies \(\pm ck_n\) are spatial translates in Fourier space,
centered at \(\mp k_ne_2\), of fixed Schwartz profiles with uniformly
bounded coefficients. In particular, for either coefficient \(A_n\),
\[
 \|A_n\|_2\le C,\qquad
 \|\Delta_j^{\rm v} A_n\|_2\le C_N(1+k_n+2^j)^{-N}
                 \quad(j\ne j_n,\ N\ge1).
\]
Indeed the distance in vertical frequency from the center to any such
band is at least \((k_n+2^j)/8\). At each time at most one cutoff is
active, so the contribution of all off-band coefficients tends to zero
in \(L^\infty_tL^2_x\), also after temporal convolution.
On band \(j_n\), for \(\omega=\pm c k_n\),
\[
 \|\varphi_{\ell_{j_n}}*(\theta_n e^{i\omega\cdot})\|_\infty
 \le |\widehat\varphi(\ell_{j_n}\omega)|
    +\int_\R |\varphi(v)|\min\{2,C \ell_{j_n}|v|/d_n\}\,dv\longrightarrow0 .
\]
Since \(d_n\ge n(1+\ell_{j_n})\), these estimates give
\eqref{eq:shell} with \(M=M_1\) and time kernel \(\varphi_{\ell_j}\). For \(u_{\varepsilon_n}=U_{\varepsilon_n,f}(\cdot,0)0\), \eqref{eq:bound} controls
\(\|u_{\varepsilon_n}(a_n)-U-v_n(a_n)\|_2\) independently of \(n\).
On the plateau \(U+v_n\) solves \eqref{eq:ns} at \(\varepsilon_n\).
Equations \eqref{eq:track} and \eqref{eq:test} give
\(D_{\varepsilon_n}(u_{\varepsilon_n})\ge c_0>0\) almost everywhere
on \([b_n/2,b_n]\) for large \(n\), proving failure of \eqref{eq:mean}.

\emph{Part \textup{(iii)}. Addition of a stationary force.}
With the field \(U_*\) in \eqref{eq:travel-force}, fix \(c\ne0\) and put
\[
 U=cU_*,\qquad h=\alpha U-\eta\partial_1^2U+\mathbb P((U\cdot\nabla)U).
\]
The stationary force \(h\) belongs to \(H^m\) for every \(m\ge0\)
and satisfies \eqref{eq:spatial}. In \eqref{eq:profile} take
\(c_n=c,\ j_n=n^2,\ k_n=3\cdot2^{j_n-1},\ \varepsilon_n=k_n^{-2}\). On
\([2^n,2^{n+1}]\), \(n\ge3\), choose smooth cutoffs \(0\le\theta_n\le1\)
supported in that interval, equal to one on \([2^n+1,2^{n+1}-1]\),
with uniformly bounded first derivatives. With \(L_n\) defined by
\eqref{eq:travel-force}, set
\[
 f(t)=\sum_{n\ge3}\theta_n(t)
       [L_n(t)+\mathbb P((v_n\cdot\nabla)v_n)(t)-\varepsilon_n\partial_2^2 U].
\]
The component estimates for \eqref{eq:profile} give
\(\|h\|_H+\|f\|_{L^\infty H}\le C(|c|+c^2+\lambda_0(1+|c|)+\lambda_0^2)\).
Choose \(|c|,\lambda_0>0\) sufficiently small that this bound is at most
\(r_0\) and \(\sup_n\|\nabla(U+v_n)\|_\infty\le\alpha/2\).

Let \(W_n\) be the zero-mean periodic time primitive of \(L_n\) at
frequency \(|c|k_n\). Horizontal derivatives act only on the envelope in \eqref{eq:profile}.
Differentiating the oscillatory factor once in \(x_2\) introduces a
factor \(k_n\).
Dividing the coefficients of \(e^{\pm i c k_n t}\) in \(L_n\) by \(\pm i c k_n\) gives
\[
 \|\operatorname{curl}W_n\|_2+\|\partial_1\operatorname{curl}W_n\|_2
       \le C_c\lambda_0 k_n^{-1},\qquad
 \|\partial_2\operatorname{curl}W_n\|_2\le C_c\lambda_0 .
\]
Take \(G=\sum_n\theta_n\operatorname{curl}W_n\). On the \(n\)-th interval
the scalar residual \(q_\omega=\operatorname{curl}f-\partial_tG\)
satisfies, by \eqref{eq:nonlin},
\[
 \|q_\omega\|_2
 \le C\lambda_0^2 k_n^{-1}
       +\varepsilon_n\|\partial_2^2\operatorname{curl}U\|_2
       + C_c\lambda_0 k_n^{-1},\qquad
 \|f\|_2\le C_c(\lambda_0 k_n^{-1}+\varepsilon_n).
\]
These estimates give \eqref{eq:kinetic}. Thus \(f\) and \(h\) each
satisfy \eqref{eq:mean}, \eqref{eq:late} and \eqref{eq:complete-limit}.

For the force \(h+f\) take \(u_n=U_{\varepsilon_n,h+f}(\cdot,0)0\).
By \eqref{eq:travel-force}, \(U+v_n\) is an exact solution at
\(\varepsilon_n\) on \([2^n+1,2^{n+1}-1]\). The uniform \(H\) bound
\eqref{eq:bound} and the difference estimate \eqref{eq:track} give
\[
 k_n\|u_n(t)-U-v_n(t)\|_2
 \le C k_n e^{-\alpha(t-2^n-1)/2}=o(1),
 \qquad 3\cdot2^{n-1}\le t\le2^{n+1}-1 .
\]
The convergence is uniform on these intervals since \(\log k_n=O(n^2)\).
Estimate \eqref{eq:test} now gives
\(\varepsilon_n\|\partial_2\operatorname{curl}u_n(t)\|_2^2
\ge c_\chi\lambda_0^2\) there for almost every \(t\) and all sufficiently
large \(n\). Integration up to \(T_n=2^{n+1}\) yields \eqref{eq:positive}
with \(f\) replaced by \(h+f\).

\emph{Spatial Fourier phase and nonlinear dissipation.}
Define a componentwise multiplier \(\mathcal U\) by the symbol
\[
 \exp\!\left(i\,\operatorname{sgn}(\xi_2)n^2\xi_1^2\right)
 \quad\text{on }2^{j_n}<|\xi_2|\le2^{j_n+1},
 \qquad 1\quad\text{elsewhere}.
\]
Its modulus is one and its values at \(\xi,-\xi\) are conjugate.
It acts isometrically on every \(H^p\), preserves real solenoidal
fields, and commutes with time derivatives. Thus \(g_2=\mathcal U g_1\)
for \(g_1=f+h\) is smooth. Unitarity gives \eqref{eq:equal-spectra}.
Since \(\mathcal U\) commutes with \(T_\varepsilon(t)\) and \(\partial_2\),
the Stokes velocities issued from zero at \(s\) satisfy
\[
 D_\varepsilon\!\left(\int_s^t T_\varepsilon(t-r)g_2(r)\,dr\right)
 =D_\varepsilon\!\left(\mathcal U\int_s^t T_\varepsilon(t-r)g_1(r)\,dr\right)
 =D_\varepsilon\!\left(\int_s^t T_\varepsilon(t-r)g_1(r)\,dr\right).
\]

For the periodic primitive \(W_n\) used in part \textup{(iii)},
\(\sup_t\|W_n(t)\|_H\le C/k_n\).
For every \(R>0\),
\[
 \sup_t\|\partial_2\operatorname{curl} P_R^{\rm h}\mathcal U
                   \Delta_{j_n}^{\rm v} W_n(t)\|_\infty\le C/n .
\]
Indeed the Fourier transform of \(\partial_2\operatorname{curl}W_n(t)\)
is a finite sum of translates by \(\pm k_ne_2\) of fixed Schwartz
functions with uniformly bounded coefficients. This follows by
differentiating \eqref{eq:profile} in \eqref{eq:travel-force} and
dividing the two temporal coefficients by \(\pm i c k_n\).
For any such Fourier amplitude \(a\), inversion in \(\xi_1\) on
\([-R,R]\) against \(e^{ix_1\xi_1\pm i n^2\xi_1^2}\) gives the bound
\(C n^{-1}(\|a(\cdot,\xi_2)\|_\infty+
\|\partial_{\xi_1}a(\cdot,\xi_2)\|_1)\), by the uniform bound on
incomplete Fresnel integrals and integration by parts. Integration
over either half of the vertical band gives the stated estimate,
uniformly in \(R,n,t\).

In \eqref{eq:attractor-local} take
\(F=P_R^{\rm h}\mathcal U\sum_{n\ge N}\theta_n\Delta_{j_n}^{\rm v}W_n\).
Disjoint time supports give \(\|F\|_{L^\infty H}\le C/k_N\) and
\(\|\partial_2\operatorname{curl}F\|_{L^\infty_t L^2_{\rm uloc}}\le C/N\).
The residual \(P_R^{\rm h} g_2-\partial_tF\) has relatively compact
range in \(H\). Indeed the terms involving only \(U\) are in a
bounded finite-dimensional set. The quadratic terms in \(v_n\)
tend to zero in \(H\) by \eqref{eq:nonlin}, as do the cutoff
derivative terms involving \(W_n\). Finally,
\(\sup_t\|(1-\Delta_{j_n}^{\rm v})L_n(t)\|_H\to0\) by the
Schwartz decay away from \(\pm k_ne_2\). Each finite family of
these terms has relatively compact range, and \(P_R^{\rm h}\mathcal U\)
is bounded on \(H\). A bounded relatively compact range has uniformly small distance to a finite-dimensional ball. The residual therefore satisfies \eqref{eq:spatial}.
Let \(N\to\infty\) and apply Theorem~\ref{th:primitive}\textup{(i)}.
For the low-frequency agreement in Theorem~\ref{th:sharp}\textup{(iii)},
discard all pulses with \(2^{j_n}\le M\) and
set the multiplier to one on their bands. All lower bounds along the
remaining sequence persist, and \(P_M^{\rm v}g_1=P_M^{\rm v}g_2\).
\end{proof}

\newpage
\hypertarget{ex:fixed-datum}{}
\emph{Sharpness for comparison at a fixed initial value.}
Let \(a(\varepsilon)\ge0\) with
\(\liminf_{\varepsilon\downarrow0}\sqrt{\varepsilon}\,a(\varepsilon)=0\).
Choose \(k\to\infty\), \(\varepsilon=k^{-2}\), with
\(a(k^{-2})/k\to0\), and put \(c=[k(1+a(k^{-2}))]^{-1/2}\).
Then \(c\to0,\ kc\to\infty\) and \(a(k^{-2})c\to0\).
Use the packet \(v\) in \eqref{eq:profile} with carrier \(k\), speed
\(c\), and fixed \(\lambda_0>0\). Use the field \(U_*\) defined before
\eqref{eq:travel-force}. Choose a nonzero real
\(\theta\in C_c^\infty((1/3,1))\), and \(b\in C_c^\infty((0,1))\)
equal to one near \(\operatorname{supp}\theta\). On \([0,1]\) set
\[
 V=bcU_*+\theta v,\qquad F=\theta L+\theta'v,\qquad
 L=(\partial_t+c\partial_2)v+
           (\alpha-\eta\partial_1^2-\varepsilon\partial_2^2)v .
\]
Since \(U_*=e_2\) near \(\operatorname{supp}\chi\),
\eqref{eq:travel-force} gives
\[
 \mathcal N_\varepsilon V-F
 =c[b'U_*+b(\alpha-\eta\partial_1^2-\varepsilon\partial_2^2)U_*]
   +b^2c^2\mathbb P((U_*\cdot\nabla)U_*)+\theta^2\mathbb P((v\cdot\nabla)v).
\]
By \eqref{eq:nonlin},
\(\|\mathcal N_\varepsilon V-F\|_{L^\infty_tL^2_x}=O(c+k^{-2})\) and
\(\|\operatorname{curl}(\mathcal N_\varepsilon V-F)\|_{L^\infty_tL^2_x}
=O(c+k^{-1})\).
Both \(F\) and \(\mathcal N_\varepsilon V\) are uniformly bounded
in \(L^\infty_tH\). By \eqref{eq:profile-est},
\[
 J_{\varepsilon,1}(V)^2
 \longrightarrow \tfrac12\lambda_0^2\|\chi\|_2^2\int_0^1\theta^2\,dt>0 .
\]

Let \(u=U_{\varepsilon,F}(\cdot,0)0\). To estimate its dissipation,
take the zero-mean periodic time primitives \(W,Y\) of \(L,v\),
respectively, and put \(Z=\theta W+\theta'Y\).
The operator \(\partial_t+c\partial_2\) differentiates only the
envelope, and the harmonic primitives divide by \(ck\). For
\(p=2,\infty\) and \(i,j\ge0\), the product rule gives
\[
 \|\partial_1^i\partial_2^j(W,Y)\|_{L^\infty_t L^p_x}
 \le C_{ij}\,k^{j-2}/c .
\]
With \(r=\mathcal N_\varepsilon Z-F\) we have
\(r=\theta'W+\theta''Y+
(\alpha-\eta\partial_1^2-\varepsilon\partial_2^2)Z+
\mathbb P((Z\cdot\nabla)Z)\).
The derivative bounds on \(W,Y\) and \(kc\ge1\) imply
\[
 \|r\|_{L^\infty_tL^2_x}\le C/(k^2c),\qquad
 \|\operatorname{curl}r\|_{L^\infty_tL^2_x}
       +\|\nabla Z\|_{L^\infty_{t,x}}\le C/(kc),\qquad
 \|\nabla\operatorname{curl}Z\|_{L^\infty_{t,x}}\le C/c .
\]
For \(e=u-Z\), the \(L^2\) difference estimate with \(e(0)=0\)
gives \(\sup_t\|e(t)\|_2\le C/(k^2c)\).
The vorticity difference \(\operatorname{curl}e\) satisfies the
scalar transport--diffusion equation with drift
\(u\) and source \(-\operatorname{curl}r-e\cdot\nabla\operatorname{curl}Z\).
The \(L^1_tL^2_x\) norm of this source is at most
\(C[(kc)^{-1}+(kc)^{-2}]\). The scalar energy inequality and
\(\|\partial_2e\|_2\le\|\operatorname{curl}e\|_2\) give
\[
 J_{\varepsilon,1}(e)
 \le \sqrt{\varepsilon}\,\|\operatorname{curl}e\|_{L^\infty_tL^2_x}
   +\sqrt{\varepsilon}\,\|\partial_2\operatorname{curl}e\|_{L^2_{t,x}}
 \le C[(kc)^{-1}+(kc)^{-2}].
\]
The derivative bounds on \(W,Y\) give \(J_{\varepsilon,1}(Z)\le C/(kc)\).
Thus \(J_{\varepsilon,1}(u)\le J_{\varepsilon,1}(Z)+J_{\varepsilon,1}(e)\to0\).
For the trial field \(V\), one has \(V(0)=0\) and
\[
 \|\operatorname{curl}(\mathcal N_\varepsilon V-F)\|_{L^1_tL^2_x}
 +a(\varepsilon)\|\mathcal N_\varepsilon V-F\|_{L^1_tL^2_x}\to0 .
\]
Thus \(a(\varepsilon)\) cannot replace \(\varepsilon^{-1/2}\)
in \eqref{eq:full-residual}, even on \([0,1]\) with fixed zero datum.

\section*{Acknowledgments}
{\raggedright This work was sponsored by the Natural Science Foundation of Chongqing,
China (CSTB2026NSCQ-GPX1057) and the Talent Program of Chongqing Normal
University (BWQB2023008).\par}

\section*{Data availability}
No datasets were generated or analysed during the current study.

\end{document}